\documentclass[11pt,reqno]{amsart}
\usepackage[a4paper,margin=27mm]{geometry}
\usepackage{amsmath,amssymb,mathtools,mathrsfs}
\usepackage{enumitem,booktabs,array}
\usepackage{tikz-cd}
\usetikzlibrary{decorations.pathreplacing}
\IfFileExists{lmodern.sty}{\usepackage{lmodern}\usepackage{microtype}}{}
\usepackage[starttoc]{rerunfilecheck}
\usepackage[colorlinks=true,linkcolor=blue,citecolor=blue,urlcolor=blue]{hyperref}
\usepackage{bookmark}

\numberwithin{equation}{section}

\theoremstyle{plain}
\newtheorem{theorem}{Theorem}[section]
\newtheorem{lemma}[theorem]{Lemma}
\newtheorem{proposition}[theorem]{Proposition}
\newtheorem{corollary}[theorem]{Corollary}
\newtheorem{conjecture}[theorem]{Conjecture}
\newtheorem{fact}[theorem]{Fact}
\theoremstyle{definition}
\newtheorem{definition}[theorem]{Definition}
\theoremstyle{remark}
\newtheorem*{idea}{Idea of the proof}

\newcommand{\C}{\mathbb C}\newcommand{\Z}{\mathbb Z}
\newcommand{\Q}{\mathbb Q}\newcommand{\A}{\mathbb A}
\newcommand{\PP}{\mathbb P}
\newcommand{\GL}{\mathrm{GL}}\newcommand{\SL}{\mathrm{SL}}

\DeclareMathOperator{\Spec}{Spec}\DeclareMathOperator{\Proj}{Proj}
\DeclareMathOperator{\Hom}{Hom}\DeclareMathOperator{\End}{End}
\DeclareMathOperator{\tr}{tr}\DeclareMathOperator{\gr}{gr}
\DeclareMathOperator{\Ext}{Ext}

\makeatletter
\renewcommand{\l@part}{\@tocline{-1}{6pt plus1pt}{0pt}{}{\bfseries}}
\renewcommand{\part}{\@startsection{part}{0}{\z@}
  {1.4\linespacing plus .3\linespacing}{.5\linespacing}
  {\normalfont\large\bfseries\centering}}
\makeatother
\hypersetup{bookmarksdepth=2}
\hypersetup{pdftitle={A counterexample to the Oblomkov--Rasmussen--Shende conjecture},pdfauthor={Tao Su},
 pdfkeywords={Plane curve singularities, Hilbert schemes of points, Khovanov-Rozansky homology, algebraic knots, weight polynomials}}

\newcommand{\OO}{\mathcal O}
\newcommand{\FT}{\mathrm{FT}}
\newcommand{\wt}{\mathrm w}
\newcommand{\RHom}{\operatorname{RHom}}
\newcommand{\Tr}{\operatorname{Tr}}
\newcommand{\HH}{\operatorname{HH}}
\newcommand{\HY}{\operatorname{HY}}
\newcommand{\Hilb}{\operatorname{Hilb}}
\newcommand{\thick}{\operatorname{thick}}
\newcommand{\sgn}{\operatorname{sgn}}
\newcommand{\D}{\mathcal D}
\newcommand{\T}{\mathcal T}
\newcommand{\LL}{\mathcal L}
\newcommand{\LT}{\mathbin{\otimes^{\mathbf L}}}
\newcommand{\m}{\mathfrak m}
\newcommand{\Gr}{\operatorname{Gr}}
\newcommand{\Tor}{\operatorname{Tor}}
\newcommand{\ii}{\mathrm i}

\begin{document}
\title[A counterexample to the ORS conjecture]{A counterexample to the\\Oblomkov--Rasmussen--Shende conjecture}
\author{Tao Su}
\address{Beijing Institute of Mathematical Sciences and Applications, Beijing, China}
\email{sutao@bimsa.cn}
\date{}
\subjclass[2020]{Primary 14H20, 57K18; Secondary 14C05, 14C30, 20F36}
\keywords{Plane curve singularities, Hilbert schemes of points, Khovanov--Rozansky homology, algebraic knots, weight polynomials}

\begin{abstract}
We disprove the conjecture of Oblomkov, Rasmussen and Shende
relating Khovanov--Rozansky homology to the weight polynomials of
nested punctual Hilbert schemes. For the plane branch
$x=u^{32}$, $y=u^{56}+u^{115}$, the link coefficient in Hochschild
degree zero at $t=1$ exceeds the predicted coefficient by at least
$58\,140$ in every colength $r\ge2118$.

Cutting the braid along eight strands gives a derived intersection
on a product of Hilbert schemes of points. Its expected dimension
is $31$. A component of dimension $32$ yields, by duality, at least
$29\,070$ odd classes in the reduced bottom row. Each contributes
two to the discrepancy. These classes also disprove the KhR-vs-Quot
conjecture of Kivinen and Trinh for this branch.
\end{abstract}
\maketitle
\enlargethispage{2pt}
{\small\tableofcontents}
\section{Introduction}\label{I-sec:intro}

Let $K$ be the link of a reduced plane curve singularity $(C,0)$.
Its HOMFLY--PT polynomial is, after normalization, the graded Euler
characteristic of Khovanov--Rozansky homology
\cite[Theorems~1--2 and (7)]{KR08}. It also counts nested ideals
in the local ring of $C$ by Euler characteristic, as conjectured by
Oblomkov and Shende \cite[Conjectures~2 and~$2'$]{OS12} and proved
by Maulik \cite[Theorem~1.1]{Mau16}. Oblomkov, Rasmussen and Shende
\cite[Conjecture~2, p.~647]{ORS18} proposed a lift of this equality to graded
dimensions on the link side and weight polynomials on the geometric side.

For a branch with two Puiseux pairs the lift already fails in
Hochschild degree zero. At large colength the geometric coefficient
is the weight polynomial of a compactified Jacobian and has only even
powers of $t$. On the link side an odd class contributes $-1$ at
$t=-1$ and $1$ at $t=1$. The Euler characteristic identity thus
turns a lower bound for odd homology into a discrepancy at $t=1$.

We work over $\C$ and use complex coefficients unless specified.

\subsection{The ORS conjecture}
Let $R=\widehat\OO_{C,0}$ be the completed local ring, $\m$ its maximal
ideal and $\mu$ the Milnor number. For $r,j\ge0$ consider the space of
nested ideals
\begin{equation}\label{I-eq:F}
 F_{r,j}=\{\,\m I\subseteq I'\subseteq I\subseteq R
 \mid \dim_\C R/I=r,\ \dim_\C I/I'=j\,\}.
\end{equation}
Let $\wt$ denote the weight polynomial (Definition~\ref{I-def:wt})
and $\overline{\mathcal P}_K$ the unreduced Khovanov--Rozansky
series in the variables $(v,s,t)=(a,q,t)$ of \cite[pp.~646--647, 651]{ORS18}
(Section~\ref{I-sub:grading}).\footnote{We use the incidence
condition of \cite[pp.~2--3, Conjecture~2]{OS12}. In the notation of
\cite[p.~646]{ORS18} the last ideal in the chain should read $\m I$
in place of $\m J$, as the Grassmannian fibers on p.~647 show.}

\begin{conjecture}[ORS {\cite[Conjecture~2, p.~647]{ORS18}}; see also {\cite[Conjecture~7.2, (75)]{Mig20}}]
\label{I-conj:ors}
For every reduced plane curve singularity $C$ with link $K$,
\begin{equation}\label{I-eq:ors}
 \overline{\mathcal P}_K(v,s,t)
 \ \stackrel{?}{=}\ (v/s)^{\mu-1}
 \sum_{r,j\ge0}s^{2r}v^{2j}t^{j^2}\wt(F_{r,j};t).
\end{equation}
\end{conjecture}

The specialization $t=-1$ is Maulik's theorem.
For torus branches $y^n=x^m$ with $\gcd(m,n)=1$, the case $n=2$
follows from \cite[Corollary~15 and pp.~670--671]{ORS18}
and \cite[pp.~15--16]{Kho07}. Kivinen and Trinh proved the case
$n=3$ \cite[\S1.6, Theorem~6]{KT25}.
For general coprime $m,n$, Kivinen states the result in
\cite[Theorem~1.1, Corollary~2.3 and p.~7, n.~2]{Kiv26},
using \cite[Theorem~5(i)]{KT25}. His footnote points out a gap
in the cited argument for the parabolic Macdonald formula.
We do not use this case.

\subsection{The two bottom rows}\label{I-sec:quantities}
Divide \eqref{I-eq:ors} by $(v/s)^{\mu-1}$. The constant term in $v$
compares Hochschild degree zero with $F_{r,0}=\Hilb^r_0(C)$. We call
these the \emph{bottom rows}. For $b$ branches and $Q=s^2$ put
\begin{align}
 N_H(Q,t)&=(1-Q)^b\sum_{r\ge0}Q^r\wt(\Hilb^r_0(C);t),
           \label{I-eq:hilb}\\
 N_K(Q,t)&=(1-Q)^b s^{\mu-1}
    [v^{\mu-1}]\overline{\mathcal P}_K(v,s,t).
           \label{I-eq:kr}
\end{align}
For a knot, removing the free polynomial variable gives the
\emph{reduced bottom row}. It has Poincar\'e series $N_K$
(Section~\ref{I-sub:grading}) and finite dimension
(Section~\ref{I-sec:primer}). Write $D_0,D_1$ for its even and odd
dimensions in the cochain grading. At $t=1$ the difference of the
numerators is
$\Delta_C(Q)=N_K(Q,1)-N_H(Q,1)$.

\subsection{Main theorem}\label{I-sec:main-results}
Write $\delta$ for the colength of the local ring in its normalization.
\begin{theorem}[A counterexample with two Puiseux pairs]\label{I-th:fixed32}
Let $C_*$ be the branch
\begin{equation}\label{I-eq:fixed32}
                x=u^{32},\qquad y=u^{56}+u^{115}.
\end{equation}
It has two Puiseux pairs and $\delta=1059$. Its reduced bottom
row has odd part of dimension $D_1\ge 29\,070$, and
\[
 [Q^r]\frac{\Delta_{C_*}(Q)}{1-Q}=2D_1\ge 58\,140
                      \qquad (r\ge2118).
\]
Thus $C_*$ is a counterexample to Conjecture~\ref{I-conj:ors}.
\end{theorem}
The factor $\binom{20}{4}$ counts degree-sixteen monomials in the
five coefficients of a binary quartic. The factor six comes from
a quotient bundle on the Grassmannian of cubic pencils.

Kivinen and Trinh relate their KhR-vs-Quot conjecture to ORS through
their parabolic Hilb-vs-Quot conjecture
\cite[\S1.4, Conjectures~2 and~4, (3.2) and Corollary~3.5]{KT25}.
The odd classes themselves rule out the link comparison.

\begin{corollary}\label{I-cor:quot}
The KhR-vs-Quot conjecture \cite[Conjecture~4]{KT25} fails for $C_*$.
\end{corollary}
\begin{proof}
Let $\mathcal Q_r$ parametrize the colength-$r$ submodules of
$\C[[u]]$ over the local ring of $C_*$. An equation $f$ for $C_*$
is the product of $y-(\zeta u)^{56}-(\zeta u)^{115}$ over
$\zeta^{32}=1$, with $x=u^{32}$.

Use $\chi(Z,T)=\wt(Z;-T)$ as in \cite[\S3.3]{KT25}. Read
$\overline X_f(a,q,U)$ in \cite[Appendix~A.4]{KT25} over
$\Z[a,U^{\pm1/2}]((q^{1/2}))$. With $q^{1/2}=s$, $U^{1/2}=T$ and
$t=T/s$, the change of variables \cite[(1.4)]{KT25} reads
\[
 \overline{\mathcal P}_K(v,s,t)
   =(v/s)^{2\delta-1}\overline X_f(v^2t,q,T^2).
\]
Since $\mu=2\delta$, the bottom row gives
\[
 (1-q)\overline X_f(0,q,T^2)=N_K(q,T/s)
    =\sum_{p,i}d_{p,i}\,q^{(p+i)/2}T^{-i},
\]
where $d_{p,i}$ counts reduced classes of internal degree $p$ and
cochain degree $i$ as in \eqref{I-eq:reduced-bottom}.
The internal degrees are even by the crossing
model of Section~\ref{I-sec:twist-grading}. By Theorem~\ref{I-th:fixed32}
we have $d_{p,i}>0$ for some odd $i$. Thus a nonintegral
power of $q$ occurs, with no cancellation.

On the Quot side the constant hook is $s_{(32)}=h_{32}$. It selects
the unflagged series \cite[\S1.4, Proposition~3.1 and Corollary~3.5]{KT25}.
Thus Conjecture~4 would identify the displayed sum with
$(1-q)\sum_{r\ge0}q^r\chi(\mathcal Q_r,T)$, which has only integral
powers of $q$.
\end{proof}
The proof is independent of the geometric Hilb-vs-Quot conjecture.

\subsection{The braid}\label{I-sub:braid32}
Write $C_m=\sigma_1\cdots\sigma_{m-1}$, $\FT_m=C_m^m$, and
$S(m,b)$ for $C_m$ with each wire replaced by $b$ parallel wires
in a fixed frame. Write $\sqcup$ for juxtaposition. The link of $C_*$ is
the closure of the braid
\begin{equation}\label{I-eq:fixed-braid}
     \FT_{32} S(4,8)^3
      \bigl(1_{24}\sqcup\FT_8^3 C_8^{59}\bigr).
\end{equation}
As $x$ goes once around zero, the $32$ points form four clusters
of eight since $\gcd(32,56)=8$. Their centers make $56/32=7/4$
turns. Removing $\FT_{32}$ leaves the parallel braid $S(4,8)^3$
and subtracts one turn from each offset $u^{115}$. A cluster returns
after four circuits, with residual rotation
$4(115/32-1)=3+59/8$ turns. Conjugating the internal braids onto
one block gives \eqref{I-eq:fixed-braid}. The writhe $w$ of this braid is the
order of the discriminant, and Lemma~\ref{I-lem:disc} gives
\[
 w=32\cdot31+9\cdot8^2+3\cdot8\cdot7+59\cdot7=2149,\qquad
 \mu=w-31=2118 .
\]

\subsection{Reduction to odd homology}\label{I-sub:notation}
\begin{proposition}\label{I-prop:odd32}
For the link of $C_*$ one has $D_1\ge 6\binom{20}{4}=29\,070$.
\end{proposition}
\begin{proof}[Deduction of Theorem~\ref{I-th:fixed32}]
The successive greatest common divisors $32,8,1$ give two Puiseux
pairs and $\delta=\mu/2=1059$. Proposition~\ref{I-prop:even} and
Lemma~\ref{I-lem:cutdegree} bound both $Q$-degrees by $\mu$, so
for $r\ge\mu$ the coefficient below is $\Delta_{C_*}(1)$.
Evenness and Fact~\ref{I-fact:os} give
$N_H(1,1)=N_H(1,-1)=N_K(1,-1)$. Thus
\begin{equation}\label{I-eq:oddtest}
 [Q^r]\frac{\Delta_{C_*}(Q)}{1-Q}
   =N_K(1,1)-N_K(1,-1)=(D_0+D_1)-(D_0-D_1)=2D_1 .
\end{equation}
Proposition~\ref{I-prop:odd32} gives the bound. The case $r=2118$
contradicts \eqref{I-eq:ors} in the coefficient of $v^{2117}s^{2119}$ at
$t=1$.
\end{proof}

\subsection{Strategy of the proof}\label{I-sec:strategy}
\begin{figure}[ht]
\centering
\begin{tikzpicture}[x=1cm,y=.62cm,>=stealth,scale=0.6]
 \foreach \y in {0,1,2,3} \draw[line width=2.2pt,black!45] (-.9,\y)--(10.9,\y);
 \draw[fill=white] (0,-.45) rectangle (2,3.45);
 \node at (1,1.5) {$\FT_{32}$};
 \draw[fill=white] (2.8,-.45) rectangle (5,3.45);
 \node at (3.9,1.5) {$S(4,8)^3$};
 \draw[fill=white] (5.8,-.7) rectangle (7.2,.7);
 \node at (6.5,0) {$\FT_8^3$};
 \draw[fill=white] (8.6,-.7) rectangle (10.2,.7);
 \node at (9.4,0) {$C_8^{59}$};
 \draw[dashed,thick] (7.9,-.95)--(7.9,.95);
 \node[above,font=\footnotesize] at (7.9,.95) {cut};
 \draw[decorate,decoration={brace,mirror,amplitude=5pt}] (0,-1.05)--(7.6,-1.05)
   node[midway,below=6pt,font=\footnotesize] {outer braid on $32$ strands};
 \draw[decorate,decoration={brace,mirror,amplitude=5pt}] (8.2,-1.05)--(10.6,-1.05)
   node[midway,below=6pt,font=\footnotesize] {inner braid};
\end{tikzpicture}
\caption{The braid \eqref{I-eq:fixed-braid} before closing. Each thick line
stands for eight parallel strands.}\label{I-fig:cut}
\end{figure}
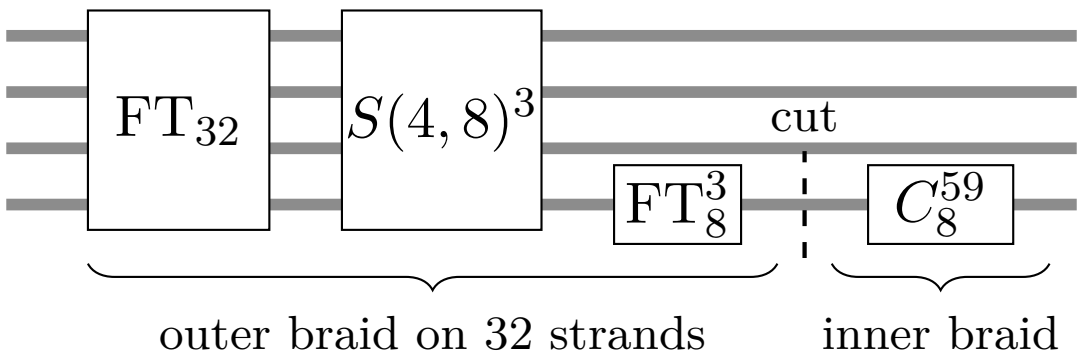

Cut \eqref{I-eq:fixed-braid} just before $C_8^{59}$, as in
Figure~\ref{I-fig:cut}. This separates an outer braid on $32$ strands from an
inner braid on eight strands. Put $H_n=\Hilb^n(\A^2)$.

\paragraph{Step 1. The cut.}
Sections~\ref{I-sec:twist-ring}--\ref{I-sec:det-tests} express insertion
as a derived tensor product. A full twist acts by the determinant
line bundle.

\paragraph{Step 2. The two factors.}
After sufficiently many twists, torus-link homologies give the
sections of both factors. Sections~\ref{I-sec:fixed-braid}
and~\ref{I-sec:twoinputs32} identify these sections and their
multiplication maps with those of the sheaves in
Appendix~\ref{I-sec:symbol32}, using generation from
Appendix~\ref{I-app:finite}. Lemma~\ref{I-lem:vanish32} brings us
back to the exponents $7=3+4$ and $59=3+7\cdot8$.

On $P=H_{32}\times H_8$ write $M_U,M_T$ for the two determinant lines.
The resulting Cohen--Macaulay sheaves $\mathcal B_3$ on $P$ and
$C_{8,3}$ on $H_8$ give the complex
\[
 \mathcal K=(\mathcal B_3\otimes M_U)\LT_{\OO_P}
            (C_{8,3}\otimes M_T^7),
\]
where $C_{8,3}$ is pulled back to $P$.
By Lemma~\ref{I-lem:survive32} the even and odd dimensions are
\[
 D_0=\dim\mathbb H^0(P,\mathcal K),\qquad
 D_1=\dim\mathbb H^{-1}(P,\mathcal K).
\]

\paragraph{Step 3. An excess intersection.}
The outer braid imposes that $U$ be a limit of eight length-four
jets with centers recorded by $T$. The inner braid makes $T$
punctual at the origin. The expected dimension is $80-40-9=31$.
The collision of the jets gives a component of dimension $28+4=32$
(Appendix~\ref{I-sec:collision32} and Proposition~\ref{I-prop:X32}).
Generically $U$ has coprime initial equations of degrees four
and eight, and a pencil of cubics determines $T$.

\paragraph{Step 4. Duality.}
Section~\ref{I-sec:fixed-proof} identifies the dual of the odd
part with a cohomology group in degree $32$. Only components of
dimension $32$ can contribute. On the component above, degree-sixteen
polynomials in the initial quartic of $U$ give $\binom{20}{4}=4845$
independent classes. The cubic pencils give six copies of this space
(Appendix~\ref{I-app:geometry32}).

\begin{figure}[ht]
\centering
\begin{tikzpicture}[>=stealth,every node/.style={draw,rounded corners=2pt,
  align=center,font=\footnotesize,inner sep=4pt,minimum height=9mm}]
 \node (tr) at (0,0) {\S\S\ref{I-sec:twist-ring}--\ref{I-sec:det-tests}\\insertion as\\tensor product};
 \node (fb) at (3.6,0) {\S\ref{I-sec:fixed-braid}\\sheaf of\\the outer braid};
 \node (tw) at (7.2,0) {\S\ref{I-sec:twoinputs32}\\identification of\\both factors};
 \node (od) at (10.8,0) {\S\ref{I-sec:fixed-proof}\\odd classes};
 \node (B) at (0,1.8) {App.~\ref{I-app:hai}\\Haiman's theorems};
 \node (C) at (3.6,1.8) {App.~\ref{I-sec:symbol32}\\ordered symbols};
 \node (F) at (7.2,1.8) {App.~\ref{I-app:finite}\\generation};
 \node (D) at (10.8,1.8) {App.~\ref{I-sec:vanish32}\\vanishing};
 \node (AE) at (10.8,-1.7) {Apps.~\ref{I-sec:collision32}, \ref{I-app:geometry32}\\geometry of collisions};
 \node (th) at (7.2,-1.7) {Theorem~\ref{I-th:fixed32}};
 \node (bk) at (3.6,-1.7) {\S\ref{I-sec:background}\\geometric side};
 \draw[->] (tr)--(fb); \draw[->] (fb)--(tw); \draw[->] (tw)--(od);
 \draw[->] (B)--(tr); \draw[->] (C)--(tw); \draw[->] (F)--(tw);
 \draw[->] (D)--(od); \draw[->] (AE)--(od); \draw[->] (od)--(th); \draw[->] (bk)--(th);
\end{tikzpicture}
\caption{The main dependencies. Appendix~\ref{I-app:hai} is also used in
Appendices~\ref{I-sec:vanish32} and~\ref{I-app:finite}, and
Appendices~\ref{I-sec:symbol32} and~\ref{I-app:finite} are also used in
Section~\ref{I-sec:fixed-proof} and Appendix~\ref{I-app:geometry32}.}\label{I-fig:leitfaden}
\end{figure}
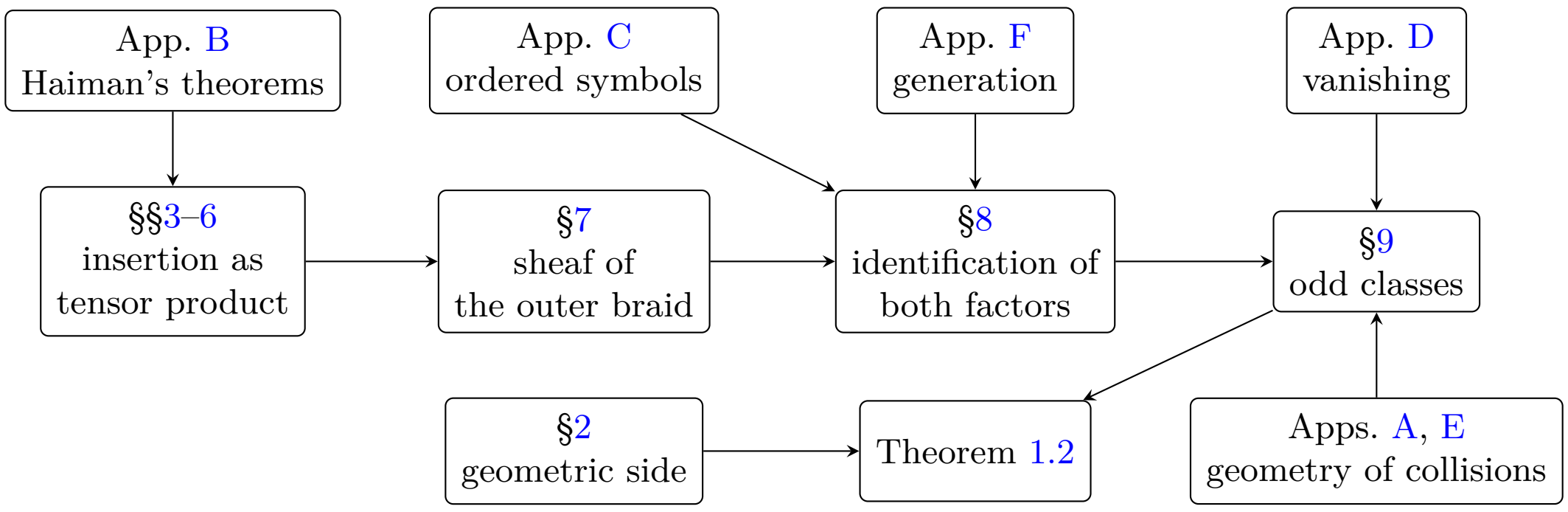

The geometric argument for the odd classes is in
Section~\ref{I-sec:fixed-proof} and Appendices~\ref{I-sec:collision32}
and~\ref{I-app:geometry32}. Figure~\ref{I-fig:leitfaden} summarizes
the dependencies.

\paragraph{Finite calculations.}
The only computer-assisted step is the row reduction over
$\mathbf F_{1009}$ in Lemma~\ref{I-lem:finite}.
Appendix~\ref{I-app:finite} specifies the matrices and the elimination
procedure for both rank tables.

\subsection{Notation}\label{I-sec:notation}
Table~\ref{I-tab:notation} records the main conventions and local
changes of notation.

\begin{table}[ht]
\centering\small
\renewcommand{\arraystretch}{1.08}
\begin{tabular}{@{}>{\raggedright\arraybackslash}p{.27\textwidth}
                >{\raggedright\arraybackslash}p{.67\textwidth}@{}}
\toprule
Symbol & Meaning \\
\midrule
$Q=s^2$, $L=t^2$, $z=v^2t$ & grading variables of the link series
  (Section~\ref{I-sub:grading})\\
$X=Q$, $Y=Q^{-1}t^{-2}$ & weights of the two plane coordinates
  (Section~\ref{I-sec:det-tests})\\
$b$ & number of branches (Sections~\ref{I-sec:intro}
  and~\ref{I-sec:background}); number of returning strands or labels
  (from Section~\ref{I-sec:fixed-braid} on)\\
$R$, $S$ & local ring of $C$ and its normalization
  (Section~\ref{I-sec:background}); $R=R_g$ in
  Section~\ref{I-sec:generators-unit} and $S=\C W$ in
  Section~\ref{I-sec:trace-koszul}\\
$R_r$, $S_r$ & $\C[x_1,\ldots,x_r]$ and
  $\C[x_1,\ldots,x_r,y_1,\ldots,y_r]$\\
$C_m$, $\FT_m$, $S(m,b)$ & Coxeter braid, full twist and $b$-cable of $C_m$
  (Section~\ref{I-sub:braid32})\\
$F(\beta)$, $\HH^0$, $\HY^0$ & Rouquier complex, termwise centralizer
  and cohomology of the deformed centralizer
  (Section~\ref{I-sec:twist-grading})\\
$J_r$, $\mathcal R_r$ & ideal of alternants and its Rees algebra
  (Section~\ref{I-sec:twist-ring-maps})\\
$\Tr$, $\T$, $\T_0$ & derived horizontal trace, its perfect hull and the
  part generated by the cut $K$ (Section~\ref{I-sec:trace-transfer})\\
$E_s$, $A_s$, $B_s$, $W_s$ & algebras of
  Section~\ref{I-sec:trace-koszul} in rank $s$, and $W_s=\mathfrak S_s$\\
$H_n$, $Z_n$, $V_n$, $M_n$, $P_n$ & Hilbert scheme of $n$ points on
  $\A^2$, its punctual fiber, tautological bundle, $\det V_n$ and
  Procesi bundle; also $\LL=\det V$\\
$P$, $M_U$, $M_T$ & $P=H_{32}\times H_8$ and the determinant bundles of its factors
  (Sections~\ref{I-sec:strategy} and~\ref{I-sec:fixed-proof}); in
  Section~\ref{I-sec:det-tests} and Appendices~\ref{I-app:hai}
  and~\ref{I-sec:vanish32}, $P$ is the Procesi bundle\\
$\mathcal R_{e,d;b}$, $\mathcal G_{e,d;b}$ & sheaf of the braid
  (Section~\ref{I-sec:fixed-braid}) and ordered symbol
  (Appendix~\ref{I-sec:symbol32})\\
$C_{e,d}$ & $\mathcal G_{e,d;1}$ without its free plane of translations
  (Section~\ref{I-subsec:onecenter32})\\
$W(4,8)$, $Z(32,8)$ & closure of the space of eight jets with their
  centers, and its punctual fiber (Section~\ref{I-sec:fixed-proof})\\
\bottomrule
\end{tabular}
\caption{Notation used in more than one section.}\label{I-tab:notation}
\end{table}

\section{The bottom row and its stable coefficient}\label{I-sec:background}

We compare the two rows at $t=-1$ and compute the stable
geometric coefficient for $C_*$.

\subsection{Discriminant and conductor}\label{I-sec:local}\label{I-sec:which}
Let $S=\prod_{\alpha=1}^b\C[[u_\alpha]]$ be the normalization of
$R=\C[[x,y]]/(f)$. Put $\delta=\dim_\C S/R$, so
the Milnor formula reads
$\mu=\dim_\C\C[[x,y]]/(f_x,f_y)=2\delta-b+1$
\cite[Theorem~10.5, p.~85]{Mil68}. A direct derivation is given after
Lemma~\ref{I-lem:disc}.

We call $x=0$ a \emph{proper axis} if it contains no branch. In that case
choose the parameters so that $x=u_\alpha^{n_\alpha}$, put
$n=\sum n_\alpha$, and take $f$ monic of degree $n$ in $y$. The roots of
$f$ over a small positively oriented $x$-circle form a braid $\beta$ whose
closure is $K$. Indeed, on each parametrizing disk the function
$|x|^2+\lambda|y|^2$ increases radially for $0\le\lambda\le1$. Its small
level sets therefore give an isotopy from the link to the closed braid on
the side of a bidisk, after capping and rounding the levels away from the
link. If the branches are given by formal series, we truncate them
equivariantly beyond all contact orders and beyond $x$-order $\ell+1$.
This changes neither the braid nor the equation modulo $x^{\ell+1}$, hence
preserves \eqref{I-eq:F} for $r\le\ell$, since
$x^{\ell+1}\in\m I\subseteq I'$. A difference of
two roots of order $h$ turns with positive speed $h+o(1)$. A generic
diagram of $\beta$ is therefore positive, and its writhe $w_\beta$ is the
order of the discriminant of $f$. Indeed, a positive half twist gives
one turn of the squared product of the root differences.

\begin{lemma}\label{I-lem:disc}
For any proper axis, $w_\beta=2\delta+n-b$. The conductor
$\mathfrak c=\{a\in S:aS\subset R\}$ has colength $2\delta$ in $S$.
\end{lemma}
\begin{proof}
Let ${}^*$ denote the dual for the trace pairing over $\C[[x]]$.
Lagrange interpolation gives
$\operatorname{Tr}(g/f_y)=[y^{n-1}]g$ for $\deg_y g<n$. The pairing
$(g,h)\mapsto\operatorname{Tr}(gh/f_y)$ on $R$ is therefore perfect, as
one sees from the power basis and the reversed power basis.
Thus $R^*=f_y^{-1}R$, while
$S^*=\prod_\alpha u_\alpha^{1-n_\alpha}\C[[u_\alpha]]$.
The successive quotients in $R\subset S\subset S^*\subset R^*$ have
lengths $\delta$, $n-b$ and $\delta$. Their sum is the order of the
discriminant, which proves the first claim. By duality $aS\subset R$ if and
only if $a/f_y\in S^*$. Hence $\mathfrak c=f_y S^*$, which has colength
$\delta$ in $R=f_yR^*$ and therefore colength $2\delta$ in $S$.
\end{proof}

For the Milnor formula let $\rho$ range over the $n-1$ Puiseux
roots of $f_y$, with multiplicities. Computing the determinant of
multiplication by $g$ modulo $f_y$, we find that the intersection
multiplicity $I(g,f_y)$ equals $\sum_\rho\operatorname{ord}_x g(x,\rho)$.
Since $f$ is reduced, each $f(x,\rho)$ has finite positive order. Its
derivative with respect to $x$ is $f_x(x,\rho)$, because $f_y(x,\rho)=0$,
and this has order one less. Thus
\[
 \mu=I(f_x,f_y)=I(f,f_y)-(n-1)=w_\beta-n+1=2\delta-b+1 .
\]
For $n=1$ both sums are empty. The same computation applies to
a unit multiple $g$ of $f$. Indeed, $g_y$ still has Weierstrass
degree $n-1$ and $(g,g_y)=(f,f_y)$, so $I(g,g_y)$ is unchanged.

\subsection{Weight polynomials and nested ideals}\label{I-sec:wt}
\begin{definition}\label{I-def:wt}
With Deligne's weight filtration \cite[Propositions~8.2.2, 8.2.10 and 8.3.9]{Del74}
on the underlying reduced variety, put
\[
 \wt(Z;t)=E_c(Z;-t,-t)
 =\sum_{i,d}(-1)^{i+d} t^d\dim\Gr_d^W H_c^i(Z;\Q),
\]
where $E_c$ is the Hodge--Deligne polynomial.
\end{definition}
Here cohomology with compact supports is the relative cohomology of a
compactification and its boundary. The exact sequence of a pair shows that
$\wt$ is additive on locally closed decompositions, and the K\"unneth
isomorphism shows that it is multiplicative on products. Moreover
$\wt(Z;-1)=\chi_c(Z)$.

Since $\m^{r+1}\subseteq I'$, the space \eqref{I-eq:F} is a closed
incidence variety in finite Grassmannians. Its fiber over $I$ parametrizes
the quotients of $I/\m I$ of dimension $j$. We call $j$ the \emph{mark}.
For a transverse axis
$g(I)=\dim I/\m I\le\dim I/xI=\operatorname{mult} C$.

\subsection{The three gradings}\label{I-sub:grading}
We use the ORS normalization of \cite[Appendix~A.2--A.3, (A.1)--(A.3)]{KT25}.
The original triply graded matrix factorization theory is the \emph{middle}
theory in Rasmussen's terminology. For a knot, up to grading shifts,
one passes from the reduced to the middle theory by adjoining a
polynomial variable, then to the unreduced theory by adjoining an
exterior generator
\cite[Lemma~2.12, Definitions~2.13--2.14, \S2.10 and Proposition~3.13]{Ras15}.
Khovanov's comparison with the reduced theory uses Hochschild homology
\cite[Theorem~1 and its proof]{Kho07}. The self-dual Koszul resolution
of the diagonal converts it to Hochschild cohomology, reversing the
Hochschild index up to the volume shift. We retain both common factors.
For $R_n=\C[x_1,\ldots,x_n]$, $\deg x_i=2$, we apply
$\HH^j=\Ext^j_{R_n\otimes R_n}(R_n,-)$ termwise to the Rouquier
complex before taking cohomology. For the moment the identity term
at a positive crossing has internal and cochain degrees $(-1,1)$,
as in \cite[(2.1a)]{GH22}.
We call the actions of $x_i$ \emph{dots}. Thus $\HH^0$ consists
of elements on which the left and right dots agree. In the series
$\overline{\mathrm{hhh}}_\beta$ the three exponents are Hochschild,
internal and cochain degrees $(j,p_0,i_0)$, respectively. We have
\[
 \overline{\mathcal P}_K(v,s,t)=v^{w_\beta-n}s^nt^{w_\beta}
 \overline{\mathrm{hhh}}_\beta(v^2s^2t,s,t^{-1}).
\]
Moving that term to $(0,0)$ as in Section~\ref{I-sec:twist-grading}
and absorbing the Hochschild shift gives
\begin{equation}\label{I-eq:pi}
 p=p_0+w_\beta+2j,\qquad i=i_0-w_\beta,\qquad
 Q=s^2,\quad L=t^2,\quad z=v^2t .
\end{equation}
Since $w_\beta-n=\mu-1$, removing $(v/s)^{\mu-1}$ leaves
$z^j Q^{p/2}t^{-i}$. Write $K_{C,j}/(1-Q)^b$ for the coefficient
of $z^j$. As $z^jL^{\binom j2}=v^{2j}t^{j^2}$, ORS predicts
$K_{C,j}=W_{C,j}$ with
\begin{equation}\label{I-eq:W}
 W_{C,j}(Q,t)=(1-Q)^b L^{\binom j2}
 \sum_{\ell\ge0}Q^\ell\wt(F_{\ell,j};t).
\end{equation}
For knots the common dot and its exterior generator give
$(1+z)/(1-Q)$ after normalization
\cite[(A.1)--(A.3), Remark~A.2 and Example~A.3]{KT25}.
Thus, writing $\mathcal P_{\rm red}$ for the reduced series,
$K_{C,0}=N_K=s^\mu[v^\mu]\mathcal P_{\rm red}$.

\begin{fact}[Euler specialization]\label{I-fact:os}
At $t=-1$ we have $W_{C,j}(Q,-1)=K_{C,j}(Q,-1)$ for all $j\ge0$.
\end{fact}
\begin{proof}
This is Maulik's theorem \cite[Theorem~1.1]{Mau16}, and we only have to
check that the normalizations agree. Write $P=(v/s)^{w_\beta-n}E$
for the link specialization, so $E$ counts classes by
$(-1)^i(-v^2)^js^p$. With the crossings of Section~\ref{I-sec:twist-grading},
$E_+=E_0-E_{B_i'}$ and $E_-=E_0-s^{-2}E_{B_i'}$, where $0$
denotes the oriented smoothing. Hence
\[
 vP_- -v^{-1}P_+=(s-s^{-1})P_0,\qquad
 P_{\rm unknot}=(v-v^{-1})/(s-s^{-1}).
\]
Over an ideal with $g$ generators the Grassmannian fibers give
$\sum_j(-v^2)^j\binom gj=(1-v^2)^g$. This is the factor in the unreduced formula
\cite[Conjectures~2 and~$2'$]{OS12}, since multiplying the reduced formula by
$P_{\rm unknot}$ restores the last factor $1-v^2$. It remains to remove the
common prefactor and compare the coefficients of $v^{2j}$.
\end{proof}
\subsection{Stabilization on the geometric side}\label{I-app:even}
\begin{proposition}\label{I-prop:even}
For $C_*$ we have $\deg_Q N_H(Q,t)\le 2\delta$ and $N_H(1,t)\in\Z[t^2]$.
\end{proposition}
\begin{idea}
For $r\ge2\delta$ the reduced varieties underlying
$\Hilb^r_0(C_*)$ are all isomorphic to a single variety $J$ of lattices.
It maps by a proper bijection to the compactified Jacobian of a rational
curve whose only singularity is $C_*$. We count the points of $J$ over
finite fields by an orbital integral. The count is a polynomial $P$ in the size of the field, and
Katz's theorem gives $\wt(J;t)=P(t^2)$.
\end{idea}
\begin{proof}
\emph{Reduction to one variety.}
Following Pfister and Steenbrink \cite[\S2, Theorem~3, p.~105]{PS92},
put $c=2\delta$ and let $J$ parametrize $R$-submodules of colength
$\delta$ in $S=\C[[u]]$. For any fractional $R$-lattice $M$ of
order $a=\min_{0\ne f\in M}\operatorname{ord}_u f$, put
$[S:M]=\dim(S/u^mM)-m$ for $m$ sufficiently large. Since
$u^a\epsilon R\subseteq M\subseteq u^aS$ for a unit $\epsilon$,
Lemma~\ref{I-lem:disc} gives
\[
 a\le [S:M]\le a+\delta,\qquad u^{a+c}S\subseteq M .
\]
An ideal $I$ of colength $r\ge c$ has index $r+\delta$, so
$I\subseteq u^rS\subseteq R$. Thus $I\mapsto u^{-r}I$ identifies
$\Hilb^r_0(C_*)$ with $J$ on reductions, with inverse $M\mapsto u^rM$.
Both maps are linear on the ambient truncations. Hence
$\deg_Q N_H\le c$ and $N_H(1,t)=\wt(J;t)$.

\emph{The compactified Jacobian.}
Replace $\C[u]$ on $\PP^1$ by the preimage of $R/u^cS$ modulo $u^c$.
The resulting rational curve $Y$ is finite over $\PP^1$ via $u^c$
and has just the singularity $C_*$. The kernel of the universal
rank-$\delta$ quotient of the normalization sheaf at this point
is flat over $J$ and gives $J\to\overline{\mathrm{Pic}}^{\,0}(Y)$
as in \cite[(3.6) and Proposition~3.7]{Bea99}.
A rank-one torsion-free sheaf of degree zero is trivial off the
point, uniquely up to scalar. Its lattice has index
$1-\chi(\OO_Y)=\delta$, hence lies in $S$ by the index bound.
This proves bijectivity. The map is proper, hence a homeomorphism
in the classical topology, inducing an isomorphism of mixed Hodge
structures.

\emph{A model over finite fields.}
For the point count compare \cite[\S7.2, Corollary~7.14]{KT26}.
The index bound realizes $J$ as the variety of $c$-planes in
$\C[u]/u^{c+\delta}$ stable under $u^{32}$ and $u^{56}+u^{115}$.
Use these equations over $\Z[1/N]$ for sufficiently divisible $N$.
For a finite field $k$ of characteristic $p\nmid N$, lift to
characteristic zero by the Eisenstein extensions
\[
 O=W(k)[x]/(x^{100}-p),\qquad B=O[u]/(u^{32}-x)
\]
of the Witt ring. Since $p=u^{3200}$ and $c+\delta=3177$,
$B/u^{c+\delta}B=k[u]/u^{c+\delta}$ with $O$-length equal
to $k$-dimension.

\emph{Lattices and orbital integrals.}
Put $F=\operatorname{Frac}O$, $E=\operatorname{Frac}B$ and
$\gamma=u^{56}+u^{115}$. Its $32$ conjugates are distinct,
so $F(\gamma)=E$ is totally and tamely ramified. There are
$112$ pairs within clusters and $384$ other pairs. Their
valuations give discriminant exponent
$2(112\cdot115/32+384\cdot7/4)=2149$ for $O[\gamma]$, against
$31$ for $B$. The trace-dual argument of Lemma~\ref{I-lem:disc}
over $O$ gives index $\delta$ and conductor $u^cB$ for $O[\gamma]$.

Multiplication by $u$ increases the index by one. Each $u^\Z$-orbit
of $\gamma$-stable $O$-lattices has a unique representative $L$
of index $\delta$ in $B$. The same index bound gives
$u^{c+\delta}B\subseteq L\subseteq B$. These representatives form
$J(k)$ since $O$ acts on the truncation through $k$ and $u^{32}$.

Put $T=E^\times$, $T_0=B^\times$ and $K=\GL_{32}(O)$.
Give $T_0$ and $K$ volume one as in \cite[Definition~2.1]{KT26}.
The element $1+\gamma$ has unit determinant, so it fixes precisely
the $\gamma$-stable lattices. This is the group version of the
orbital integral in \cite[Remark~5.8]{KT26}.
Each contributing double coset $TgK$ has quotient volume
\[
  \operatorname{vol}(T\cap gKg^{-1})^{-1}
       =[T_0:T\cap gKg^{-1}]
\]
since a lattice stabilizer has valuation zero. As $T=u^\Z\times T_0$,
the index also counts the $u^\Z$-orbits in $TgK/K$.
Thus $\#J(k)=I_{1+\gamma}(\mathbf1_K)$.

\emph{Polynomiality.}
Write $q=\#k$. The two valuations $115/32$ and $7/4$ give Newton pairs
$(8,59),(4,7)$ and $\Xi=(2149-31)/2=1059$ in the spherical
formula of \cite[Definitions~1.4 and~5.12, Remark~5.13 and
Corollary~5.47]{KT26}. We need only that the count is a fixed
Laurent polynomial in $q$ over $\Z$. This follows directly
from Waldspurger's recursion
\cite[Propositions~III.4, VII.2 and VII.5, Lemma~V.12 and \S VII.7]{Wal91}
with trivial twisting character. Write
$1+\gamma=1+u^{56}(1+u^{59})$ and use the intermediate field $F(u^8)$.
The two steps have $(n,n',d,e)=(32,8,7,4)$ and $(8,1,59,8)$,
both with residue degree one.

For $\lambda'\vdash n'=n/e$ the coefficient $x_n(d\lambda',q)$
uses the boxes of $d\lambda'$
\cite[\S\S I.10--I.11 and V.12, pp.~855--856, 878 and~883]{Wal91}.
We read Definition~5.16 of
\cite[Definition~5.16, Propositions~5.17--5.18 and
Lemmas~5.19--5.20]{KT26} accordingly, as in the proof of
Lemma~5.19 there. For a part $l$ the truncation in I.11 selects
terms
\[
 q^{\sum_{j=0}^{dl-1}(j-(dl-1)/2)a_j}
       \prod_{j=0}^{dl-1} h_{a_j},
 \qquad a_j\ge0,\qquad \sum_j a_j=el ,
\]
where $h_i$ is the complete symmetric function. The sum condition
is equality of partial slopes at the part boundaries. Since $e$
is even, the exponents are integral, as is the exponent $n(dn'-1)/2$
of the common factor in the proof of V.12 (see the correction
to VII.5 on p.~42 of Kivinen and Tsai). Starting with $1$ in
rank one, both steps therefore give Laurent polynomials for the
Steinberg germs, since changes between the elementary and complete
bases are integral.

In the expansion of \cite[Definitions~2.14, 2.18 and
Theorem~2.20]{KT26}, based on
\cite[Proposition~2.4 and Remark~(c)]{Wal89}, only the germ
for $(1^{32})$ contributes. Indeed, compact truncation fixes
$\mathbf1_K$ since all eigenvalues on $K$ are units. Its trace
on a parabolic induction is the dimension of the $K$-invariants,
the product of the spherical dimensions of the Steinberg factors
by Iwasawa decomposition. Each factor is one in rank one and
zero in higher rank, where the only invariant functions on the
flag variety are constants and disappear in the Steinberg quotient
by exactness of compact invariants.

Thus $\#J(k)=P(q)$ for one $P\in\Z[q]$. Indeed, if its lowest
exponent were $-a<0$, the nonzero constant term of $q^aP(q)$
would be divisible by arbitrarily large $q$. Katz's theorem
\cite[Theorem~1(3)]{Kat08} gives $E_c(J;z_1,z_2)=P(z_1z_2)$,
hence $\wt(J;t)=P(t^2)$. This uses no purity assertion.
\end{proof}

\section{Full twists and the Hilbert scheme of points}\label{I-sec:twist-ring}

Maps from the identity braid to powers of the deformed full twist
form a Rees algebra whose $\Proj$ is the isospectral Hilbert scheme
(Proposition~\ref{I-prop:twist-ring}). We fix the gradings and bound
the $Q$-degree of the reduced bottom row (Lemma~\ref{I-lem:cutdegree})
and the dimension of the punctual Hilbert scheme for a given
number of Jordan blocks (Lemma~\ref{I-lem:fourchart}).

\subsection{Crossings and cuts}\label{I-sec:twist-grading}
On $r$ wires let $R_r=\C[x_1,\ldots,x_r]$, $\deg x_i=2$, and
$B_i'=R_r\otimes_{R_r^{s_i}}R_r$, $s_i=(i,i+1)$. We use the even
Soergel category generated by $\mathbf1=R_r,B_i'$ under tensor,
finite sums, even shifts and summands
\cite[Bemerkung~5.12, Lemma~5.13, Satz~6.14(4)]{Soe07}.
Shifts $(a),[a]$ lower internal and cochain degrees by $a$.
Only cochain degree controls signs, including $d_{[1]}=-d$.
Tensor in word order to form $F(\beta)$ from the following Rouquier
complexes, with $R_r$ in degree zero.
\[
 F(\sigma_i)=[B_i'\xrightarrow{\rm mult}R_r],\qquad
 F(\sigma_i^{-1})=[R_r\xrightarrow{\eta_i}B_i'(2)],\qquad
 \eta_i(1)=x_i\otimes1-1\otimes x_{i+1}.
\]
The braid and inverse relations hold up to homotopy
\cite[Proposition~3.2, Lemma~3.3]{Rou04}. For the deformation of
\cite[Definition~2.7, \S3 and (4.1)]{GH22}, carry parameters $y_i$
of bidegree $(-2,2)$ along the strands from right to left.
At each crossing add the reverse map ($\eta_i$ or multiplication)
times $y_{i+1}-y_i$, in the local order on the right.
The new differential $\Delta$ and endpoint permutation $w$ satisfy
\[
 \Delta^2=\sum_i(x_{w(i)}^{\rm left}-x_i^{\rm right})y_i .
\]
Indeed, $\eta_i(1)$ is central, both composites multiply by
$x_i^{\rm left}-x_{i+1}^{\rm right}$ and intermediate dots cancel.
For right-hand parameters the curvature thus fixes the sign as in
\cite[(4.1)]{GH22}, opposite to that in (2.2) and (2.7) there.

For invertible complexes with equal deformation curvature,
an ordinary equivalence lifts uniquely up to homotopy
\cite[Proposition~2.20]{GH22}. Indeed, lift the maps, inverses and
homotopies successively in parameter degree. In degree $a>0$ equality
of the squares makes the defect a cocycle of cochain degree $1-2a$
for maps and $-2a$ for homotopies. It is exact since invertibility
and the given equivalence reduce the ordinary Hom cohomology to
$\End(\mathbf1)$ in degree zero. Boundedness ends the induction.

On closure identify parameters along each component. The curvature
vanishes on the termwise centralizers $\HH^0$. Write $\HY^0$ for
their cohomology with differential $\Delta$.

\paragraph{Cutting dots.}\label{I-sec:primer}
To \emph{cut} a dot $f$, tensor with the two-term complex $K(f)$
of multiplication by $f$, ending in degree zero with its source
shifted for homogeneity. Put $K_r=\bigotimes_i K(x_i)$.
Before closure, differentiating the curvature gives the graded commutator
\[
 [\Delta,\partial_{y_i}\Delta]=x_{w(i)}^{\rm left}-x_i^{\rm right}.
\]
Thus the endpoint dots of each strand are homotopic. On a knot
we may cut any dot or, equivalently, the mean $\bar x=r^{-1}\sum_i x_i$.
The crossing maps use only differences, so $\bar x$ is a free variable.
The \emph{mean cut} removes it. At $\mathbf y=0$ this gives the
reduced bottom row, finite-dimensional since it is finitely generated
over the dots and they all act by zero. Writing $d_{p,i}$ for its
dimension in bidegree $(p,i)$, Section~\ref{I-sub:grading} gives
\begin{equation}\label{I-eq:reduced-bottom}
 N_K(Q,t)=\sum_{p,i}d_{p,i}Q^{p/2}t^{-i} .
\end{equation}

\subsection{The ring of maps from the identity}\label{I-sec:twist-ring-maps}
Let $J_r\subset S_r=\C[\mathbf x,\mathbf y]$ be generated by alternants
$\det(x_i^{p_j}y_i^{q_j})$ for simultaneous permutations.
A \emph{slot} for inserting full twists is a consecutive block of wires at a
specified position.

\begin{proposition}[Full twists, Hochschild degree zero]\label{I-prop:twist-ring}
For the deformed positive full twist $F$, tensor product identifies
$\bigoplus_{a\ge0}H\Hom(\mathbf1,F^a)$ with the Rees algebra
$\mathcal R_r=\bigoplus_{a\ge0}J_r^a$. Add $(M,-M)$ to polynomial
bidegrees in power $a$, where $M=r(r-1)a$. Reduction modulo
$(\mathbf y)$ gives the ordinary map cohomology.
\end{proposition}
\begin{idea}
Changing crossings of the full twist splits it into the identity after the
differences $y_i-y_j$ are inverted. This embeds the maps
$\mathbf1\to F^a$ in the polynomial ring $S_r$. The image can be computed
where only one difference $y_i-y_j$ vanishes, and there the problem reduces
to two strands. Freeness over the parameters lets us extend the answer over
the remaining locus of codimension two.
\end{idea}
\begin{proof}
For a pure braid, bimodule maps from the unit over the deformation
parameters form the termwise centralizer. We prove the splitting
description of \cite[Proposition~6.11, Theorem~6.16 and Corollary~6.17]{GH22}
in degree zero, tracking the diagonal powers.

\emph{Freeness and specialization.}
The ordinary bottom row of a positive torus link is even in cochain
degree \cite[Corollary~1.4 and Theorem~1.6]{HM19}. Both the
binary-word braid there and $C_r^d$ have writhe minus width $rd-r-d$.
For $F^a$ the parameter filtration therefore degenerates on its
first page, the ordinary cohomology tensored with $\C[\mathbf y]$.
The filtration is finite in each cochain degree, so lifting a
homogeneous basis gives freeness and the asserted specialization.

\emph{The splitting map.}
Use the factorization of $\FT_r$ into the ordered product of
$A_{ij}=w_{ij}\sigma_i^2w_{ij}^{-1}$, first by increasing $j$,
then by increasing $i<j$, where
$w_{ij}=\sigma_{j-1}\cdots\sigma_{i+1}$
\cite[Definition~5.1 and Example~5.2]{GH22}.
In $\sigma_i^2$ change the right crossing to a negative one
and cancel the pair. The change acts by the identity
$B_i'\to B_i'(2)$ and by $y_{i+1}-y_i$ on $R_r$
\cite[(4.1)--(4.3) and Proposition~4.3]{GH22}.
It has bidegree $(-2,2)$ and becomes invertible away from this
diagonal. Conjugate and tensor, using the same splitting for
every full twist. The map into $S_r$ has degree $(-M,M)$, is
multiplicative by interchange and is injective by freeness
since it is an isomorphism for distinct parameters.

\emph{Two strands.}
For the calculation in \cite[Proposition~5.3]{GH22} put
$\alpha=(x_1-x_2)/2$, $p=\alpha_L-\alpha_R$, $c=\alpha_L+\alpha_R$,
$d=2\alpha$ and $e=y_2-y_1$. In $B'=B_1'$ we have $pc=0$.
The ordinary complex of $k$ positive crossings reduces to
$R_2$ in degree zero and $B'(-2(j-1))$ in degree $-j$,
$1\le j\le k$. The maps towards degree zero alternate between
$p$ for even $j$ and $c$ for odd $j>1$, ending with multiplication
$B'\to R_2$.

Indeed, tensor on the right by one crossing. In each old row
$-j<0$ the horizontal map $(-1)^j(1\otimes\mathrm{mult}):B'B'\to B'$
splits by signed insertion of a middle unit. Keep its kernel
$(\alpha_{\rm mid}-\alpha_R)B'$ and row zero. The quotient is
contractible by the finite row filtration with its termwise
splittings. On the kernel $\alpha_{\rm mid}$ acts as $-\alpha_R$,
interchanging $p$ and $c$. The first kernel maps to the retained
$B'$ by $p$, proving the induction.

For $k=2a$ add $-e$ times the identity from degree $-(2i-1)$
to $-2i$, $1\le i\le a$. The square is $-ep$, the required
curvature, so the lifting argument applies. Since the centralizer
of $B'$ is $R_2 c$, the even terms have generators $g_0=1$
and $g_i=c$ in degree $-2i$. The odd terms map injectively to
the relations $d g_{i-1}-e g_i$. Hence
$g_i\mapsto d^i e^{a-i}$ identifies the cohomology with $(d,e)^a$
shifted by $(2a,-2a)$. Indeed, reduction modulo $d$ and cancellation
of $d$ give all syzygies inductively. The splitting on this ideal
is a rational multiplier, regular in codimension one since $(d,e)$
has height two. It is a nonzero polynomial of bidegree $(0,0)$,
hence a scalar.

\emph{Extension.}
Assume $a>0$ and $r>1$, the other cases being immediate.
On the open set where only $y_i=y_j$ is allowed, all factors
except $A_{ij}$ split by equivalences. Cancelling the conjugating
braids in $A_{ij}^a$ leaves the two-strand calculation with identity
spectators. This relabels parameters and, by the strand homotopies,
dots. Thus the image there is $I_{ij}^a$ for
$I_{ij}=(x_i-x_j,y_i-y_j)$.

Globally the image lies in every $I_{ij}^a$, since these powers
are primary and the inverted differences lie outside $I_{ij}$.
Conversely an element of their intersection has unique, hence
compatible, preimages on the indicated opens. The complement of their union
in parameter space has codimension at least two. The preimages
therefore extend coordinate by coordinate in a free $\C[\mathbf y]$-basis.
Only finitely many coordinates occur since the cover is finite.
Thus the image is
\[
 \bigcap_{i<j}I_{ij}^a=J_r^a
\]
by \cite[Corollary~3.8.3, (47)]{Hai01}. The same argument proves
the last equality directly. Block alternation and polygraph
freeness in Appendix~\ref{I-app:hai} make $J_r^a$ a direct summand
of a free module, so the extension step applies. Locally,
$J_r\subseteq I_{ij}$ contains $y_i-y_j$ by the Vandermonde.
Modulo this difference the alternant with columns $1,y,\ldots,y^{r-2},x$
is $x_i-x_j$ times a unit by row subtraction, giving equality.
\end{proof}

\paragraph{Conventions in the parity argument.}
For the binary-word recursion proving torus-link parity
\cite[Corollary~1.4, \S3.3]{HM19}, we specify the induction
and projector conventions. In \cite[Lemma~3.4, Theorem~3.5]{HM19}
order pairs lexicographically by total length, minus total ones
and total inversions. Cases 1--3 shorten the pair. Case 4 gains
ones or moves both final zeros to the front, removing $2j$
inversions for $j>0$ ones in each word. In Case 0 the long exact
sequence for the even dot cone makes the dot surjective on odd
cohomology and injective on even cohomology. The odd part vanishes
by the lower internal bound.
Use the reduced projectors of \cite[\S1.7, Propositions~2.18 and
4.13, Lemma~4.10 and Corollary~4.14]{EH19}. In the notation of
\cite[\S2.3.1, Remark~2.11, (2.5c)]{HM19}, each positive crossing
in \cite[(4.6)]{EH19} carries an extra $TQ^{-1}$. Removing this
shift on $2j$ crossings gives $t^{-j}$, where $t=T^2Q^{-2}$
in these references. We use this recursion only for $j>0$.
Reversing the strand order preserves the projectors by
\cite[Propositions~4.39--4.40, (4.13)]{Hog18} and the freedom
to place the reducing dot at either end.
By \cite[(4.7)]{EH19}, the residual projector in
\cite[(2.5b) and Lemmas~3.6--3.8]{HM19} must be retained, so the
right side of (2.5b) is $(t^j+a)\HH(X\widehat K_j)$.
In their Lemmas~3.7--3.8 equal totals require $|v|=|w|+1$ for
$(v0,w1)$ and $|w|=|v|+1$ for $(v1,w0)$. Slide blocks by
\cite[Theorem~3.33, (3.32)]{EH24}.

\begin{lemma}\label{I-lem:graphbasis}
The centralizer of a product of $l$ bimodules $B_i'$ is graded free
over the left dots on generators of $Q$-degree at most $l$.
\end{lemma}
\begin{proof}
Extension to $\C$ and adjoining the common dot are flat and
commute with bimodule Hom by finite presentation.
By the Hom formula \cite[Theorem~5.15]{Soe07},
\cite[\S\S3.2, 3.5, Theorems~3.5--3.6]{EW14}, the centralizer
is free with graded rank the bar of the identity coefficient in
the product of $v\underline H_i$. Degree $j$ counts as $v^{-j}$
\cite[\S3.5]{EW14}, so substitute $v=s^{-1}$ \emph{after} the bar
inverts $v$. The rank by internal degree is thus the identity
coefficient in the product of $s(H_i+s)$ with
$H_i^2=1+(s^{-1}-s)H_i$. Each factor takes $H_w$ to $sH_{ws_i}$
plus $s^2H_w$ at an ascent or $H_w$ at a descent. The degree
rises by at most two, or one in $Q$.
\end{proof}

\begin{lemma}\label{I-lem:cutdegree}
For a positive knot braid of writhe $w$ on $n$ strands,
$\deg_Q N_K(Q,t)\le w-n+1$.
\end{lemma}
\begin{proof}
By Lemma~\ref{I-lem:graphbasis}, cutting all dots computes the
termwise quotient, of $Q$-degree at most $w$. Change Koszul
coordinates to the mean and $n-1$ differences. After the mean
cut each difference acts null-homotopically, even after other cuts
by polynomial linearity of the homotopies. Its cone therefore
splits off a copy of the preceding complex shifted up by one in $Q$.
Taking this summand at every step gives $\deg_Q N_K+n-1\le w$.
\end{proof}

\paragraph{The punctual bound.}
Restricting from $\PP^2$, $H_r=\Hilb^r(\A^2)$ is smooth irreducible
of dimension $2r$ \cite[Proposition~2.3, Theorem~2.4]{Fog68},
with projective Hilbert--Chow map recording the support cycle. The
isospectral scheme $X_r=(H_r\times_{S^r\A^2}(\A^2)^r)_{\rm red}$
is $\Proj\mathcal R_r$ \cite[Propositions~3.2.3, 3.4.2]{Hai01}.

\begin{lemma}\label{I-lem:fourchart}
Pairs of commuting nilpotent $r\times r$ matrices with $b$ Jordan blocks
in the first matrix vary in dimension at most $r^2-b$, or $r-b$
on the punctual Hilbert scheme. Any closed subset of the latter
of dimension at least $r-1$ contains every curvilinear scheme.
\end{lemma}
\begin{proof}
Fix a Jordan type with $m_d$ blocks of size $d$ and centralizer
dimension $c$. The first matrix varies in dimension $r^2-c$.
For the second, project the centralizer algebra onto
$\prod_d\operatorname{Mat}_{m_d}$ by taking constant terms
between equal blocks. This is a surjective homomorphism since
a composite through a different size has zero constant term.
The nilpotent cone in $\operatorname{Mat}_m$ has codimension $m$,
so the second matrix varies in dimension at most $c-\sum m_d=c-b$.
Adding a cyclic vector and dividing by changes of basis adds $r-r^2$.

For $b=1$ the chart $y=\sum_{1\le j<r}a_jx^j$ modulo $x^r$
is an affine space of dimension $r-1$. Its complement has
smaller dimension, so any closed subset of dimension at least
$r-1$ contains the chart. Varying the linear coordinates covers
all curvilinear schemes.
\end{proof}

\section{Insertion in a horizontal trace}\label{I-sec:trace-transfer}
At the cut in \eqref{I-eq:fixed-braid} the inner braid gives an
object and the outer braid a functor. We call the strands at the cut
\emph{returning} since each returns after passing through the
other three bundles. One parameter must deform all four passages
through $S(4,8)^3$. This requires insertion on morphisms
(Section~\ref{I-sec:insertion-signs}). We then show that the trace
of the identity generates (Section~\ref{I-sec:generators-unit})
and extend the bottom row to the trace category
(Section~\ref{I-sec:bottom-functor}).

On $g$ strands write $\Tr$ for the derived horizontal trace
\cite[Definition~6.16]{GHW22} and $\T$ for its perfect hull
(shifts, finite triangular complexes and homotopy retracts).
Take traces termwise. Set $O=\Tr(\mathbf1)$, $K=\Tr(K_g)$
and $\T_0=\thick(K)$.

\subsection{Insertion by truncation}\label{I-sec:insertion-signs}
Morphisms are sums of tubes. A \emph{tube} $X\to X'$ consists
of a path of bimodule labels and a coefficient
\[
 U_0\xleftarrow{a_1}\cdots\xleftarrow{a_l}U_l,\qquad
 f:XU_0\longrightarrow\phi(U_l)X'.
\]
Take $\phi=1$ for $\Tr$ and a block permutation on tuples for
the twisted trace $\Tr_\phi$. Juxtaposition means tensor product,
componentwise on tuples. The normalized bar $[a_1|\cdots|a_l]f$
has degree $|f|-l$ and vanishes if any $a_i$ is an identity.
Even the empty bar carries a label $U_0$.

The faces alternate starting with $+$. Interior faces compose
neighbors and the end faces are $f(1\otimes a_1)$ and
$(\phi(a_l)\otimes1)f$. Differentiating $f$ has sign $(-1)^l$.
To apply a tube of length $k$ and coefficient $g$ second, paste
to $(1\otimes g)(f\otimes1)$ and sum signed shuffles of the
paths, first path first. Moving the first bar past the second tube
contributes $(-1)^{l(|g|-k)}$. This agrees with composition and
differentiation in twisted complexes with graded multiplicity spaces
on the right. A second matrix entry of complex degree $c$ contributes
$(-1)^{lc}$ in addition to the bar sign $(-1)^{lk}$.

\paragraph{From slides to a functor.}
Let $i$ juxtapose equal blocks and $Z=F(\beta)$ braid them,
allowing full twists on all wires. If $w$ sends right blocks
to left blocks, put $\phi=w^{-1}$. The slides
$Zi\phi(U)\simeq i(U)Z$ are natural and multiplicative up to
homotopy and permute dots without signs
\cite[Corollary~3.29, Theorem~3.33, Remark~3.34, (3.32)]{EH24}.
We use the balanced, reflection-faithful type~A realization.
The diagrammatic slides pass to bimodules after idempotent completion
by \cite[Theorem~6.28]{EW16}, as recalled in \cite[\S7.1]{GHW22}.
For the corrected hypotheses see \cite[Remark~1.1 and
\S\S5.1--5.3]{EW23}. Here the simple divided differences take
$x_i$ to $1$, and the longest divided difference in an adjacent
pair takes $x_i^2x_{i+1}$ to $1$. For a commuting pair use
$x_i x_j$. All rank-two parabolics act faithfully.

For strictness \cite[Remark~6.17]{GHW22} use words in labels,
multiplying adjacent tuples componentwise and omitting units.
Take Hom after evaluation. Interchange on pure tensors makes $i$
strict. It is fully faithful since finite presentation identifies
Hom on juxtaposed tuples with the tensor product of the block Hom
spaces. Evaluation isomorphisms recover the ordinary bars up to
homotopy.

To use the slides without choosing coherent representatives,
keep the objects and paths of $\Tr_\phi$ but take coefficients in
\[
 \tau_{\le0}\Hom(Zi(XU_0),i(U_l)Zi(X')) .
\]
Faces and pasting preserve negative degrees and degree-zero cycles.
The resulting differential graded (dg) category $\mathcal C_\beta$
gives dg functors
\[
 \Tr_\phi \ \xleftarrow{\ p\ }\ \mathcal C_\beta
             \ \xrightarrow{\ q\ }\ \operatorname{Tw}(\Tr) ,
 \qquad p(X)=X,\quad q(X)=Zi(X).
\]
Here $\operatorname{Tw}$ denotes finite twisted complexes.
The functor $q$ applies $i$ to paths and reads coefficients as
matrices on the terms of $Z$. To define $p$, slide $i(U_l)$
past $Z$ and cancel $Z$ in cohomology. By full faithfulness
of $i$ this leaves $\Hom(XU_0,\phi(U_l)X')[0]$. Projection to
this cohomology respects the end faces by naturality and pasting
by multiplicativity of the slides. Filtering by length and taking
the exact union shows that $p$ is a surjective quasi-isomorphism
on morphisms.

Ordinary maps $f$ lift by $1_Z\otimes i(f)$ on the empty unit
path. Lift differentials this way to extend to bounded complexes.
Filtering by the difference of term indices keeps $p$ surjective
with acyclic kernel. We may thus compose insertions by pullback
along $p$ on these objects and pass to perfect hulls, inverting
$p$ up to quasi-equivalence. A single full twist gives a functor
$T$ with $T\Tr(X)=\Tr(F(\FT_g)X)$.

\paragraph{Cyclic blocks.}
For $m$ blocks of $b$ wires we obtain
\begin{equation}\label{I-eq:insert}
 E_{m,b,h}\Tr(X)\simeq
 \Tr\big(F(\FT_{mb}^h S(m,b))(1_{(m-1)b}\sqcup X)\big).
\end{equation}
First send $\Tr$ on one block to $\Tr_\phi$ on $m$-tuples,
placing $X$ in the returning block and units elsewhere. Order
the blocks from this one along $w^{-1}$, so $\phi$ moves the
last to the front. For each subdivision $0=j_0\le\cdots\le j_m=l$
of a tube path put $U'=(U_{j_1},\ldots,U_{j_{m-1}})$. Sum the
signed shuffles of the $m$ pieces over all subdivisions. Each
tuple path runs from $(U_0,U')$ to $(U',U_l)$ in bar order,
with coefficient $f\sqcup1_{U'}$ after rotation of the latter.

At each seam move the deleted arrow from the end of one piece
to the beginning of the next. The two faces coincide by the unit
there. Their shuffle signs differ by $(-1)^{l-1}$ and their face
signs by $(-1)^l$, so they cancel. The remaining faces give the
original differential. Subdividing a shuffle is equivalent, with
signs, to shuffling the subdivisions. The construction works for
every coprime power of $S(m,b)$.

\paragraph{Lifting a dot.}
Give wire $j$ of each block the same parameter $v_j$, so the
deformed differential is $d_Z+\sum v_jh_j$. The unit-label bar
$[x_j]$ subdivides to $[x_j^\Sigma]$ for
$x_j^\Sigma=\sum_\lambda x_{\lambda,j}$. Its lift is
\[
 [x_j^\Sigma]\,1+[\,]\,(h_j\otimes1).
\]
Indeed, $p$ kills $h_j$ in degree $-1$, and
$dh_j=(x_j^\Sigma)^{\rm left}-(x_j^\Sigma)^{\rm right}$ on $Z$
cancels the contribution of $Z$ to the bar boundary. This leaves
$x_j^{\rm right}-x_j^{\rm left}$ on the occupied block.
The lifts anticommute by the shuffle signs and absence of quadratic
terms in the curvature. They supercommute with ordinary maps by
the tensor signs. Each insertion thus adds its deformation and
passes on the bar.

\subsection{Generators and the unit}\label{I-sec:generators-unit}
Put $R=R_g$, $W=\mathfrak S_g$, $B_i=B_i'$. With all internal
degrees allowed, odd shifts give homogeneous isomorphisms,
so adjoining them preserves Hochschild chains up to quasi-isomorphism.
By \cite[Theorems~5.19 and~7.6, Propositions~6.20, 7.3 and~7.9,
Remark~7.8]{GHW22},
\begin{equation}\label{I-eq:unit}
 H\End(O)=(R\otimes\bigwedge(\theta_i))\rtimes W,\qquad
 \theta_i=[x_i],\qquad s_i=1-[B_i].
\end{equation}
The identity tube $[B_i]$ has label $B_i$, so $s_i$ is the
alternating sum for the positive crossing. Composition reverses
labels, hence $w$ uses a positive lift of $w^{-1}$. Dot homotopies
permute $R$ and the Connes differential gives the same rule for bars.

To see generation by reduced positive lifts, induct on word length.
In the complex of a reduced word for $w$, each proper subword
term has generic graphs indexed by products of fewer than
$\ell(w)$ simple reflections. Thus every
indecomposable summand has smaller length, even for a nonreduced
subword. Cones isolate the full Bott--Samelson term, which contains
the indecomposable for $w$ up to shift
\cite[Satz~6.14(1)--(2) and proof]{Soe07}.

For semiorthogonality, consider maps from a reduced positive lift
of $v$ to one of $w$. By \cite[Corollary~3.10 and (22)]{LW14}
we may replace the source by its shifted graph bimodule. Each
target term is left free, with generic graph labels given by
subexpressions of the reduced word for $w$. Thus Hom is acyclic
unless $v\le w$. Every nonconstant cyclic word in the Hochschild
bar complex of the lifts has a forbidden step. The length filtration
therefore makes the quotient by constant-label words acyclic.
Each constant label contributes the Hochschild homology of $R$
by invertibility.

\paragraph{Why the unit generates.}
In the ordinary trace $\Tr_0=H^0\Tr$ on bimodules
\cite[Remark~6.18]{GHW22}, sliding projections and homogeneous
shift isomorphisms around the seam reduces tube labels to finitely
many indecomposables up to shift \cite[\S3.5]{EW14}. Hom is thus
finite-dimensional in each degree. Taking degree zero and splitting
idempotents gives a Krull--Schmidt category, so its rational split
Grothendieck group modulo shifts is free on the shift orbits of
indecomposables.

By rotation \cite[Lemma~6.21]{GHW22} and categorification at
$s=1$ \cite[Theorem~3.5]{EW14}, trace induces a linear map
from the cocenter $\Q W/[\Q W,\Q W]$ to this group. Here the
generic graph character sends the bimodule $B_i$ to $1+s_i$.
Equation~\eqref{I-eq:unit} concerns the operator on $O$.

The sums $\sum_{w\in W_\lambda}w$ over Young subgroups,
$\lambda\vdash g$, form a basis of the cocenter. Indeed, the
cycle types in $W_\lambda$ refine $\lambda$ and include $\lambda$,
giving triangularity in the conjugacy-class basis. By generic
graph ranks these sums represent $U=R\otimes_{R^{W_\lambda}}R$.
The extension $R^{W_\lambda}\subset R$ is Frobenius with trace
$\partial$ the longest divided difference \cite[Example~8.3]{GHW22}.
Insert middle units to map $U$ into the unshifted Bott--Samelson
bimodule for a reduced word of the longest element. Its successive
traces restrict to $T(a\otimes b)=a\partial(b)$, so the pairing
$T(uv)$ on $U$ is perfect. Orthogonal projection splits the map
as a bimodule map by associativity of the pairing.

Here is the retract calculation of \cite[Lemma~8.7]{GHW22}
in the form we need. For homogeneous dual bases $b_i,c_i$ use
$U$-labeled tubes $u_i:O\to\Tr(U)$ and $v_i:\Tr(U)\to O$
with coefficients
\[
 a\otimes b\longmapsto a\otimes b_i\otimes b,\qquad
 a\otimes z\otimes b\longmapsto a\partial(c_i z)\otimes b .
\]
In $u_i v_i$ split the label $U^2$ by its middle basis $b_j$
and slide the projections $\partial(c_j\,{-})$ around the seam.
For each $j$, summing over $i$ restores the identity on $U^2$
by $\sum_i b_i\partial(c_i z)=z$. Thus $\sum_i u_i v_i$ is
$|W_\lambda|$ times the rotation with label $U$, invertible by
\cite[Lemma~6.21]{GHW22}. Hence $\Tr(U)$ is a retract of a sum
of shifts of $O$. Comparing coefficients in the split group
shows that every indecomposable of a bimodule trace occurs in
a shift of $O$. Thus $O$ generates $\T$.

\subsection{The bottom-row functor}\label{I-sec:bottom-functor}
Project to $\Tr_0$ on bimodules \cite[Lemma~6.19]{GHW22}.
Our functor $F_0$ takes $\Tr(M)$ to $\HH^0(M)$. For a tube
$f:XU\to UX'$ let $U^\vee$ be the graded dual over the right
copy of $R$. The label is finite projective on both sides. Apply
$\HH^0$ to
\[
 X\longrightarrow XUU^\vee
 \xrightarrow{f\otimes1} UX'U^\vee,\qquad
 X'U^\vee U\longrightarrow X',
\]
using coevaluation and evaluation. Between them rotate $U$
from first to last by cyclicity.

Indeed, diagonal Koszul duality identifies $\HH^0(M)$ with
$\Tor_g^{R\otimes R}(R,M)$ up to the coordinate volume shift.
Resolve both seams of a closed product by Koszul complexes.
Flatness on both sides lets us augment either seam first.
Comparing the two augmentations gives the natural rotation,
and resolving three seams proves compatibility with successive
rotations. Moving a label map to its dual gives the seam relation,
and $(UV)^\vee=V^\vee U^\vee$ gives composition. Thus $F_0$ extends
termwise to complexes and by retracts to $\T$.

\begin{lemma}\label{I-lem:origin-q}
Objects with nilpotent positive elementary symmetric dots belong
to $\T_0$. This includes braids cut on each component and knots
with a mean cut. In particular $T$ preserves $\T_0$.
\end{lemma}
\begin{proof}
Symmetric dots commute strictly with all labels, so cutting by
their powers is functorial. An object retracts from its cut by
any power acting null-homotopically. The other dots in the
sequence remain nilpotent. Indeed, a central map zero on both
ends of a triangle factors on the middle term through an end,
so its square vanishes there. Thus the object retracts from its
cut by suitable powers of all positive elementary symmetric dots.

These powers form a regular sequence in $R$ with finite-length
quotient. Filtering that quotient by shifts of the residue field
in perfect $R$-complexes puts the cut of $O$ in $\thick(K)$.
Since $O$ generates, this holds for every object.

On a braid the strand homotopies and unit bars across the seam
identify dots along each component. Hence the indicated cuts kill
all dots. In particular $TK\in\T_0$, so exactness gives
$T\T_0\subseteq\T_0$.
\end{proof}

\section{Koszul duality at the origin}\label{I-sec:trace-koszul}
A \emph{test} $F$ is a covariant dg functor on $\T_0$ to
complexes of graded vector spaces. We compute $\End(K)$ and
express $F(X)$ by the pairing \eqref{I-eq:pair}. Koszul duality
turns the contractions and dot bars into polynomial variables
for cuts and deformations, respectively. Section~\ref{I-sec:det-character}
then identifies the module for a power of the full twist.

Write $\omega=i+p/2$ in bidegree $(p,i)$. Set
\[
 S=\C W,\quad \Lambda=\bigwedge(\theta_j,\xi_j),\quad E=\Lambda\rtimes W,
 \qquad A=\C[\mathbf u,\mathbf y],\quad B=A\rtimes W .
\]
Here $W$ permutes indices. The degrees of $\theta,\xi,u,y$ are
$(2,-1),(-2,1),(2,0),(-2,2)$, so exterior letters have weight
$\omega=0$ and polynomial variables have weight one.

\paragraph{The endomorphisms of the cut.}
We need explicit generators in \cite[Theorem~7.13]{GHW22}.
On $K=O\otimes\bigwedge(\epsilon_j)$ the differential is
$\sum x_j\xi_j$ with $\xi_j$ contraction. Bars and contractions
act strictly by $\Lambda$. Filter $\End(K)$ by maps $F^a$
increasing Koszul degree by at least $a$. The first page is
\eqref{I-eq:unit} tensored with $\End(\bigwedge(\epsilon_j))$,
with differential given by commutation with $\sum x_j\xi_j$.
Pair each permutation with its action on the $\epsilon$'s.
This leaves a copy of the Koszul endomorphism complex tensored
with the bars at each permutation. Composing with the Koszul
augmentation leaves the contractions. Thus the second page is
$E$ graded by contraction count. It is concentrated in $\omega=0$,
so all further differentials vanish since they raise $\omega$ by one.

To lift the product, first work on the moving line
$\alpha=(x_j-x_{j+1})/2$ of a simple reflection.
Let $\rho$ negate the Koszul generator and $\xi$ contract it.
For $s=1-[B_j]$, the faces of $h=[\eta_j]\mathrm{mult}$ are
$2\alpha$ and $(\alpha^{\rm left}+\alpha^{\rm right})1_{B_j}$.
Thus
\[
 dh=\alpha s+s\alpha,\qquad
 [\alpha\xi,s\rho]=-(\alpha s+s\alpha)\xi .
\]
Hence $s\rho+h\xi$ is closed. Its class is invertible by its
leading term and conjugates both letters to their negatives.
Indeed, $\xi$ is already in the last filtration step, which is
spanned by $\xi,[\alpha]\xi$ times group elements. It has no
term of bidegree $(2,-1)$ to correct $[\alpha]$. Extend by
shuffle with fixed directions and parabolic inclusion.

Choose products $a_w$ of these classes lifting $w$. They permute
the letters exactly and multiply correctly modulo $F^1$.
Given multiplicativity modulo $F^r$, set
$b_u=\operatorname{avg}_{z\in W}a_{uz}a_z^{-1}$.
These lifts still permute the letters and are multiplicative
modulo $F^{2r}$ since
\[
 b_{uv}-b_ub_v=\operatorname{avg}_z
 (a_{uvz}a_{vz}^{-1}-b_u)(a_{vz}a_z^{-1}-b_v)\in F^{2r}.
\]
The filtration is finite, so iteration gives a splitting.
Two splittings are conjugate by $\operatorname{avg}_z b_z a_z^{-1}
\in1+F^1$, which centralizes the letters. Comparing associated
gradeds now gives $H\End(K)=E$. The subalgebra of negative weights
and weight-zero cycles maps quasi-isomorphically to both $\End(K)$
and $E$, preserving the exterior generators.

\paragraph{Evaluation at the cut.}
Put $U_X=\RHom(K,X)$ and $M_F=F(K)$. Evaluation
$U_X\LT_E M_F\to F(X)$ is an equivalence for $K$, hence for
all $X\in\thick(K)=\T_0$. Thus the left $E$-module $M_F$
determines the test. Throughout, extension and restriction
identify derived modules along dg quasi-equivalences, including
$p$ above. The adjunction maps are equivalences on representables
by quasi-full faithfulness and essential surjectivity, hence on
all modules by semifree resolutions
\cite[\S3.8, Lemma~3.10, \S4.6 and correction~2]{Kel06}.
Call $F$ finite if $\dim H(M_F)<\infty$. Equivalently,
$M_F\in\thick(S)$ for $S=E/(\theta,\xi)$ by truncation in $\omega$,
the exterior radical filtration and semisimplicity.

\paragraph{From exterior to polynomial variables.}
Resolve $S$ by the $(E,B)$-bimodule $P_E$, free on the left on
divided powers $z_\alpha$ indexed by multi-indices in the letters
$v_j$ of $\Lambda$. Extend the degrees
$|z_{e_j}|=|v_j|-(0,1)$ additively and set
\[
 dz_\alpha=\sum_{\alpha_j>0}\lambda_jv_jz_{\alpha-e_j},\qquad
 \lambda_\xi=1,\quad\lambda_\theta=-1,\qquad
 z_\alpha\sigma=\sigma z_{\sigma^{-1}\alpha}.
\]
On the right $u_j,y_j$ lower the indices of $\xi_j,\theta_j$,
respectively, giving zero at index zero. This is the induced tensor
product of the one-letter resolutions, semifree by total index.

The augmentation $P_E\to S$ is left $E$-linear and right
$W$-equivariant. For right $B$-modules we have the reverse
quasi-isomorphism $S\to P_E$, $1\mapsto z_0$, with variables
acting by zero on $S$. Composing the right action with the
augmentation pairs each lowering monomial with its own index.
Only finitely many indices occur in each weight, so
$B\simeq\RHom_E(S,S)^{\rm op}$. For finite tests we obtain
\begin{align}
 D_X&=U_X\LT_E P_E,\qquad N_F=\RHom_E(P_E,M_F),\notag\\
 F(X)&\simeq D_X\LT_B N_F .\label{I-eq:pair}
\end{align}
Here $D_X$ is a right $B$-module and $N_F$ a left one.
Indeed, evaluation $P_E\LT_B N_F\to M_F$ is an equivalence
for $M_F=S$, hence on $\thick(S)$. Tensoring with $U_X$ gives
the pairing. Since $S$ corresponds to the regular module, finite
tests and their derived maps identify with perfect left $B$-modules
and their maps.

\paragraph{Formality criterion.}
For dg $B$-modules $C,C'$ with $H(C)$ finitely generated we have
a convergent spectral sequence
\[
 E_2^{j,p,i}=\Ext^j_{B,{\rm ord}}(H(C),H(C'))_{p,i}
 \ \Longrightarrow\ H^{p,i+j}\RHom_B(C,C').
\]
Lift a graded projective surjection onto $H(C)$ to cycles and
iterate on the homotopy fibers, whose cohomologies are the syzygies.
Finite global dimension of the polynomial ring and averaging over
$W$ give a finite projective model, also for right modules and
products. Applying Hom into $C'$ gives on the first page the
ordinary Hom complex of the resolution into $H(C')$.

Apply this to $(M,C)$ with $M=H(C)$. If
$\Ext^r_{B,{\rm ord}}(M,M)_{0,1-r}=0$ for $r\ge2$, all targets
of higher differentials from the identity of $M$ vanish.
Thus the identity lifts to an equivalence $M\to C$.

\subsection{The determinant character}\label{I-sec:det-character}
For $m\ge0$ the tests $F_m=F_0T^m$ are finite since $F_0(K)$
resolves the residue field and $T^mK\in\T_0$. We identify
$H(N_{F_m})$ with $J_g^m\otimes\sgn^m$ up to shift.

\paragraph{The polynomial action.}
Omit permutations in the resolution to get $P_\Lambda$.
Since $P_E=E\otimes_\Lambda P_\Lambda$, we may compute $N_F$
over $A$ by $\Hom_\Lambda(P_\Lambda,M_F)$. Reading values on
$z_\alpha$ as coefficients gives
\[
 N_F\simeq\left(M_F[[\mathbf u,\mathbf y]],\
 d_{M_F}-\sum u_j\xi_j+\sum y_j[x_j]\right).
\]
The Hom sign cancels that of moving past an odd letter.

We can use the original complexes in this formula.
On a common pullback for successive insertions the endomorphism
algebra of the lifted $K$ maps quasi-isomorphically to $\End(K)$
by Section~\ref{I-sec:insertion-signs} and the finite filtration
by cut terms. Weight truncation preserves the lifted letters.
Thus the comparisons are $\Lambda$-linear, so Hom from the
semifree $P_\Lambda$ preserves them. On the concrete complexes
$\omega$ is bounded below, making graded series polynomial.

For $F_m$ the lifted bars add the crossing deformations on each
twist by Section~\ref{I-sec:insertion-signs}, and $F_0$ discards
the remaining bars. The contractions give $K(x_j-u_j)$, substituting
$u_j=x_j$ by monic division. Proposition~\ref{I-prop:twist-ring}
therefore gives $H(N_{F_m})=J_g^m$ over $A$ up to shift.

\paragraph{The permutation action.}
Let $G=F_m$, possibly precomposed with a positive cyclic insertion
closing to a torus link. We show that the returning permutations
fix the \emph{top
constant} $1$ in the all-identity resolution at
$\mathbf y=0$. For $J_{e,d;b}$ of Section~\ref{I-sec:fixed-braid}
the writhe after $m$ additional twists is
\[
 (H+m)n(n-1)+r\big((e-1)b^2+b(b-1)\big)=(d+me)b(n-1).
\]
Hence writhe minus width agrees with the torus presentation.
As in Proposition~\ref{I-prop:twist-ring}, torus-link parity
identifies $H(N_G)/(\mathbf y)$ with ordinary cohomology.
Its bidegree $(0,0)$ is the constant line.

Evaluation at $z_0$ kills all parameters and induces
$H(N_G)/(\mathbf y)\to H(G(K))$. It is $W$-equivariant on the
$E$-model since $z_0\sigma=\sigma z_0$, and natural under the
$\Lambda$-linear comparisons. After setting $\mathbf y=0$ as above,
$1$ is a cocycle in the degree-zero ends of $K(x_j-u_j)$,
independent of $\mathbf u$. Its value at $\mathbf u=0$ survives
since boundaries lie in the ideal of differences and cut dots.

Compute this action using $G$ on the full hull. For a split lift
$\widetilde s_j$ and the inclusion $\iota:O\to K$ of the degree-zero
ends we have $\widetilde s_j\iota=\iota(1-[B_j])$ in cohomology
since higher filtration kills the ends. The tube $[B_j]$ factors
through $\Tr(B_j)$ by the $B_j$-labeled map
$a\otimes b\mapsto a\otimes1\otimes b$ followed by multiplication.
But $H^{0,0}(G(\Tr(B_j)))=0$ since the centralizer of $B_j$
starts in degree two. Thus every $\widetilde s_j$ fixes the image
of $1$.

For $F_m$ this line is represented by
$\Delta(y)^m$, $\Delta(y)=\prod_{i<j}(y_i-y_j)$.
Its shifted bidegree is $(0,0)$ and setting $\mathbf u=0$
gives the principal ideal $(\Delta(y)^m)$, so it survives modulo
$(\mathbf y)J_g^m$. Any two semilinear actions differ by a character,
since an ideal automorphism is a rational multiplier invertible at
every height-one prime, hence scalar. Polynomial permutation acts on
the line by $\sgn^m$, so we must twist it by $\sgn^m$.

\section{Tests by determinant line bundles}\label{I-sec:det-tests}
Put $H=H_g$, $V_I=\C[x,y]/I$, $\LL=\det V$, $P=p_*\OO_{X_g}$
for the ordered cover $p:X_g\to H$. We show that testing by
$m$ full twists amounts to twisting by $\LL^m$.

\paragraph{The McKay correspondence.}
Over cycles with $l$ support points, Lemma~\ref{I-lem:fourchart}
bounds the dimension of the Hilbert--Chow fiber square by
$2l+2(g-l)=2g$, the ambient dimension. Permuting planes has
determinant one, and the relevant component of the group Hilbert
scheme with its universal family is $(H,X_g)$
by \cite[Theorem~5.1]{Hai01}. Thus \cite[Theorem~1.1]{BKR01} and
\cite[Corollary~5.2]{Hai02} give the left-module equivalence and,
by duality, the inverse right-module equivalence
\[
 \Phi(C)=R\Gamma(H,P\otimes C),\qquad
 \Psi_R(D)=D\LT_B P=(D\LT_A P)^W,\qquad \D U=\Psi_R(D_U).
\]
Indeed, $\Phi=\RHom_H(P^\vee,-)$ takes $P^\vee$ to the left
regular module. Dualizing perfect complexes gives $\Psi_R$ with
inverse $\RHom_H(P,-)$. Invariants use
$\sigma(d\otimes p')=d\sigma^{-1}\otimes\sigma p'$.
Kernels and adjunctions are equivariant, and forgetting equivariance
reflects isomorphisms. Thus $D$ pairs with $\Phi(C)$ by taking
derived sections of $\Psi_R(D)\otimes^L C$, first for free $D$,
then for all perfect $D$.

\paragraph{Folding and maps.}
To compare equivariant complexes with the bigraded dg modules
of Section~\ref{I-sec:trace-koszul}, set $X=Q$, $Y=Q^{-1}t^{-2}$.
We use even internal degrees as for all our tests and cuts.
\emph{Folding} adds ordinary complex degree to the second grading,
so plane weight $X^aY^b$ in degree $j$ contributes
\[
             (p,i)=(2a-2b,2b+j).
\]
The forgotten direction $(a,b,j)=(1,1,-2)$ preserves parity.
Equivalently, on sheaves adjoin a Laurent variable of character
$XY$ and complex degree $-2$. Choosing degrees $0,1$ leaves
two equivariant terms with successive differential weights
$1,XY$. We call their cohomologies the two parity sheaves.

For ordinary modules, totalizing a finite graded resolution gives
\[
 H^{p,i}\RHom_{\rm fold}(U,U')
 =\bigoplus_{j\ge0}\Ext^j_{B,{\rm ord}}(U,U')_{p,i-j}.
\]
The McKay equivalences and pairing persist after folding by checking
on shifted regular modules and taking cones and retracts. Line
twists preserve this hull by ordinary equivariant McKay and finite
resolutions applied to the twists of $P$.

\paragraph{Full twists become line bundles.}
For $c=\binom g2$ and $m\ge0$, Appendix~\ref{I-app:hai} gives
$\Phi(\LL^m)=J_g^m\otimes\sgn^m=Y^{mc}H(N_{F_m})$
multiplicatively in degree zero. For $d\ge0$ the higher ordinary
Ext from $\LL^m$ to $\LL^{m+d}$ vanish by taking invariants
in $H^{>0}(H,P\otimes\LL^d)$. For $d=0$ this makes $N_{F_m}$
formal. The splitting of Proposition~\ref{I-prop:twist-ring}
with the sign action just computed lifts uniquely in the derived
category by the spectral sequence of Section~\ref{I-sec:trace-koszul}.
Thus \eqref{I-eq:pair} gives
\begin{equation}\label{I-eq:tests}
 Y^{mc}N_{F_m}\simeq\Phi(\LL^m),\qquad
 Y^{mc}F_m(U)\simeq R\Gamma(H,\D U\otimes\LL^m).
\end{equation}
For all $d\ge0$ the same vanishing identifies homogeneous derived
maps of normalized tests from $m$ to $m+d$ with multiplication by
$\mathcal S_d=\Gamma(H,\LL^d)$, detected faithfully on $J_g^m$.

\paragraph{Sections in high twists.}
Use the finite affine cover by monomial-basis charts. For
$m\gg0$, relative Serre vanishing leaves only column zero of
the \v Cech spectral sequence. Thus \eqref{I-eq:tests} computes
the sections of the twisted parity sheaves, compatibly with
multiplication. Lemma~\ref{I-lem:vanish32} treats the smaller
twists in \eqref{I-eq:fixed-braid}.

\section{Cutting the braid along eight strands}\label{I-sec:fixed-braid}

The cut in \eqref{I-eq:fixed-braid} leaves an outer test and an
inner knot. We attach a sheaf $\mathcal R_{e,d;b}$ to the test.
Closing with the identity and adding full twists gives torus links
whose homologies form its section module in high degrees
(Lemmas~\ref{I-lem:puiseux-input} and~\ref{I-lem:allcutmaps}).
To identify the sheaf we will need the derivations constructed
in Section~\ref{I-sec:simultaneous-shears}.

Let $b$ count returning strands. Index \eqref{I-eq:pair} and
\eqref{I-eq:tests} by rank $s$, writing $A_s=\C[\mathbf u,\mathbf v]$
with $v_i=y_i$ and $B_s=A_s\rtimes W_s$, where $W_s=\mathfrak S_s$,
$M_s=\LL_s=\det V_s$ and $Z_s\subset H_s$ for the punctual fiber.

\subsection{The outer kernel}
For $d=eH+r$, $H\ge0$, $0<r<e$, $(e,r)=1$, $n=eb$, $b\ge1$, put
\[
 J=J_{e,d;b}=\FT_n^H S(e,b)^r(1\sqcup(\FT_b^r\,{-})),
 \qquad F_k=F_0T_n^k,\qquad B=\binom n2 .
\]
In \eqref{I-eq:insert} follow the block cycle of $S(e,b)^r$.
Closing $J$ with the identity gives $T(n,db)$. Indeed, rigid
rotation by $r/e$ of a turn gives $r$ internal turns on the
returning disk in constant frames. Moving the $b$ points in
the punctured quotient plane deforms the configuration to a
regular $n$-gon. The central power adds $H$ turns.
Our braid is $J_{4,7;8}(C_8^{59})$.

\begin{lemma}\label{I-lem:puiseux-input}
For $k\ge0$, $F_kJ$ is a finite test. Forgetting permutations,
$H(N_{F_kJ})$ is the component-deformed bottom row of
$T(n,(d+ke)b)$, even, finite over $A_b$ and free over $\C[\mathbf v]$.
\end{lemma}
\begin{proof}
Every component meets a cut, so $JK_b\in\thick(K_n)$ by
Lemma~\ref{I-lem:origin-q} and the test is finite.
As in Section~\ref{I-sec:det-character}, the contractions substitute
returning dots for $u_i$ and the lift of $[x_i]$ assigns $v_i$
to all $e$ passages of one component. This gives the deformed
torus-link row, even and free over $\C[\mathbf v]$ as in
Proposition~\ref{I-prop:twist-ring}. At $\mathbf v=0$ the strand
homotopies give finite generation over the returning dots.
Lifts of these generators suffice by the parameter filtration.
\end{proof}

\begin{lemma}\label{I-lem:puiseux-kernel}
There is a folded $W_b$-equivariant complex $\mathcal L_J$ on
$H_n\times\Spec A_b$ with coherent even cohomology $\mathcal R_J$
and zero odd cohomology. Compatibly with normalized test maps,
\[
 Y^{kB}N_{F_kJ}\simeq R\Gamma(\mathcal L_J\otimes M_n^k)
 \qquad(k\ge0).
\]
\end{lemma}
\begin{proof}
Apply \eqref{I-eq:pair} in ranks $n$ and $b$.
Since $JK_b\in\thick(K_n)$ and $D_{K_n}=P_{E_n}$ has
cohomology $\C W_n$, the right $B_n$-module $D_{JK_b}$ has
finite total cohomology. Functoriality in $K_b$ gives a left
$E_b$-action. Keep the right action by tensoring the change of
rings of Section~\ref{I-sec:trace-koszul} with $B_n^{\rm op}$.
Put
\[
 L_J=\RHom_{E_b}(P_{E_b},D_{JK_b}),\qquad
 \mathcal L_J=L_J\LT_{B_n}P_n .
\]
Then $L_J$ is perfect over $B_b$, hence its cohomology is finite
over $A_b\otimes A_n$. The finite projective model for both
actions makes $\mathcal L_J$ termwise locally free. In the
pairing \eqref{I-eq:pair} for $JK_b$, the perfect module $N_{F_k}$
passes through the Hom defining $L_J$, as is immediate for the
regular module and preserved by cones and retracts. Thus
$N_{F_kJ}\simeq L_J\LT_{B_n}N_{F_k}$. Now \eqref{I-eq:tests}
gives the formula with its test maps.

For $k\gg0$ the twisted odd cohomology sheaf is generated by
sections. These are the odd part of $H(N_{F_kJ})$ by
Section~\ref{I-sec:det-tests}, hence zero by Lemma~\ref{I-lem:puiseux-input}.
\end{proof}

\subsection{The action on sections}
At rank $n$ normalize by
\[
 \delta_0=\frac{edb^2-(e+d-1)b}{2},\qquad
 \mathcal R_{e,d;b}=Y^{\delta_0}\mathcal R_J,\qquad
 \mathsf H_k=Y^{\delta_0+kB}H(N_{F_kJ}).
\]
A section $a\in\mathcal S_l=\Gamma(H_n,M_n^l)$ gives a map of
tests by \eqref{I-eq:tests}. Its \emph{pure insertion} tensors
the map $\mathbf1\to\FT_n^l$ on the left and identifies parameters
along components.

\begin{lemma}\label{I-lem:allcutmaps}
Normalized test maps act on $\bigoplus_k\mathsf H_k$ by pure
insertion, compatibly at all endpoints. In high degrees this is
the section module of $\mathcal R_{e,d;b}$ with its $A_b$-action
and returning permutations.
\end{lemma}
\begin{proof}
We compute a derived map on the fully cut unit and use naturality.
This requires specializing parameters and accounting for the
missing cuts on $JK_b$.

\emph{Specializing the map.}
Suppress the normalizing shifts. Represent the map
$\alpha_a:F_0\to F_l$ of \eqref{I-eq:tests} by a strict roof
$F_0\xleftarrow{\sim}\mathcal Q\to F_l$ using a semifree resolution
on the common pullback of Section~\ref{I-sec:insertion-signs}.
At $K_n$ rename $u_j,y_j$ as $t_j,z_j$. Apply
$\Hom_\Lambda(P_\Lambda,-)$ to the roof. By
Section~\ref{I-sec:det-character} this adds
$\sum_j(z_j[x_j]-t_j\xi_j)$ to each differential. At the endpoints
the bars act through their lifts and the cuts become $K(x_j-t_j)$.
The induced map takes $1$ to $a\in J_n^l$ by \eqref{I-eq:tests}.
Represent $a$ by a deformed map $\mathbf1\to\FT_n^l$ at the
degree-zero ends of the cuts. Monic division recovers its class.

We can identify parameters without assuming flatness. For any
degree-one perturbation $b'$ in the parameter ideal satisfying
$db'+(b')^2=0$, give each functor $L$ in the roof the differential
$d+L(b')$ over graded formal series. By dg naturality the same
roof maps intertwine these differentials and remain natural for
closed arrows between perturbed objects, coefficient by coefficient.
The cone of the left arrow is acyclic modulo each power of the
ideal by finite filtration, hence in the limit by termwise
surjectivity. Choose a cycle in the perturbed middle term lifting $1$, with
boundaries identifying its images with $1,a$. Substitutions
with zero constant term preserve these equations, since each new
coefficient uses only finitely many old ones. At the endpoints
the series are polynomials by the weight bound.

\emph{Matching the cuts.}
For $T_n^kJK_b$ put $z_j=v_{C(j)}$ on component $C(j)$ and
$t_j=u_{C(j)}$ on its returning wire. Append cuts $K(x_j-t_j)$
with fresh $t_j$ on all other wires. If $d+\sum z_jh_j$ denotes
the deformed braid differential, the perturbation of this
fully cut object is
\[
 b'=\sum_j\big(z_j[x_j]+z_jh_j-t_j\xi_j\big).
\]
The boundary of the residual bar $[x_j]$ cancels the dot
difference from $h_j$ after summing along each component.
Use the lifts of Section~\ref{I-sec:insertion-signs} on the
common pullback.

Include the old complex, independent of the fresh variables,
at the degree-zero ends of the new cuts. This arrow is closed
since the new contractions kill the ends and the old bars commute
with the inclusion. At either endpoint it is a quasi-isomorphism
over the old parameters. Indeed, $x_j-t_j$ on $M[t_j]$ is injective
with cokernel $M$ by evaluation, split by constants. At zero
parameters all objects lie in $\T_0$ by Lemma~\ref{I-lem:origin-q}.

\emph{Naturality.}
An even deformed bottom cocycle $f$ before cutting gives an
arrow from the fully cut unit to the enlarged object. Use the
empty unit path and the identity on the cuts. In its differential
the cuts cancel and the residual bars commute by interchange,
leaving the cocycle equation for $f$. The lift through the $l$
twists is $1_{F(\FT_n^l)}\otimes f$. Hence
\[
 \alpha_a([f])=F_l(f)(\alpha_a(1))=F_l(f)(a),
\]
which is pure insertion.

To check every endpoint, first precompose $\alpha_a$ by $T_n^k$
alone. Parameters on all $n$ wires are then independent, and the same
calculation gives multiplication by $a$ on $J_n^k$ with target
$J_n^{k+l}$. Faithfulness in Section~\ref{I-sec:det-tests}
identifies the derived map of tests in rank $n$. Precomposing
this equality with $J$ retains the returning permutation action.
Lemma~\ref{I-lem:puiseux-kernel} gives the assertion in high degrees.
\end{proof}

\paragraph{Turns and translations.}
Increasing $d$ by $e$ adds $B$ to $\delta_0$ and replaces
$\mathsf H_k$ by $\mathsf H_{k+1}$, so the sheaf gains one
factor $M_n$.

For $b=1$ put $Z=\Tr(C_n^d K(\bar x))$. Again $\D Z$ has only
even cohomology. The high sections of
$Y^{\delta_0}\mathcal H^{\rm ev}(\D Z)$ are the ordinary mean-cut
rows with pure insertion at zero. Indeed, set $\mathbf z=0$ and
append all $n$ cuts, sending $f$ into the degree-zero end of
the mean cone. Freeness over $\C[\bar x]$ gives every reduced
class this way. In particular $59=3+7\cdot8$ gives seven twists
of the sheaf for exponent $3$.

Since the crossing maps use only differences, common translations
split off as a free factor. For a knot this is the polynomial ring
in the center $(u,v)$ since a returning dot acts as the mean.
On pure ideals the translation action differs from substitution
by a unit of the extended polynomial ring by normality in height
one. This unit is constant and equals $1$ at zero translation.

\subsection{Differentiating an insertion}\label{I-sec:simultaneous-shears}
We need the Leibniz rule for the operators of \cite[(19), \S\S4--5]{GHM24}
inside a knot. For a single full twist compare \cite[Theorem~3.2]{GM26}.

\begin{proposition}\label{I-prop:shear-slots}
In a positive knot word vary nonnegative powers of full twists
at fixed slots on consecutive blocks. On the sum of mean-cut
ordinary bottom rows with specialized pure insertions, operators
$\nabla_q$ for $q\ge1$ preserve power indices and satisfy
\[
 \nabla_q(av)=a\nabla_qv+\partial_q(a)v,\qquad
 \partial_q=\sum_{\text{slots}}\sum_{i\text{ in slot}}x_i^q\partial_{y_i}
\]
in separate section coordinates for each slot.
\end{proposition}
\begin{idea}
The operator $\nabla_q$ is assembled from the dot homotopies along the
knot. For a map into an inserted full twist we expand this operator in the
homotopies of the strands that cross the slot. The constant term is the
operator before insertion. The linear terms add up to the derivation
$\partial_q$, because the inserted map extends over the deformation.
\end{idea}
\begin{proof}
Put $k=q+1$ and $P(z)=z^k/k$. Use the coproduct and cycle
correction of \cite[Definition~3.7, (19), Lemma~4.1,
Proposition~5.13]{GHM24} in path notation. Follow each strand
from left to right, indexing its deformation parameter at the right
endpoint. On a path $a\to b$ let $h$ be the dot homotopy, $\partial h=a-b$ its map differential
and $U$ the contribution to $u_k/k$, zero on elementary strands.
To join at $b$, add homotopies and set
$U_{12}=U_1+U_2+P[a,b,c]h_1h_2$ using divided differences. Then
\begin{equation}\label{I-eq:shear-telescope}
 \partial U=P[a,z]h-\sum_j P[a_j,b_j]h_j
\end{equation}
for endpoint $z$ and elementary segments $a_j\to b_j$.
Indeed, the joining term adds $P[a,b,c]$ times $c-b,a-b$
to the coefficients of $h_1,h_2$. Reassociation changes $U$
by $\partial(P[a,b,c,d]h_1h_2h_3)$. The rule works for every
$q$, beyond the finite list of generators in the cited algebra.

\emph{The operators.}
Traverse the knot from a fixed dot $z_0$ outside the slots.
At each crossing the two homotopies are opposite and their
endpoint pairs are reversed on the identity source. Thus both
$\sum h_j$ and $\sum P[a_j,b_j]h_j$ vanish. By
\eqref{I-eq:shear-telescope}, $U$ is closed. It acts on $\HH^0$
and its mean cut as $\nabla_q$, of weight $X^qY^{-1}$.
These operators commute since the $h_j$ anticommute and commute
with dots.

\emph{A single full twist.}
For $L=\FT_r^l$ sum $U$ over its paths to get $U_L$.
On maps from the unit the endpoints agree. As a quadratic in
the elementary homotopies, $U_L$ commutes with all strand
homotopies $h_i$. Thus
\[
 [\Delta_L,U_L]=\sum_i x_i^q h_i,\qquad
 [\Delta_L,\partial_{y_i}]=-h_i
\]
by \eqref{I-eq:shear-telescope} and the deformation formula.
Hence $U_L+\sum_i x_i^q\partial_{y_i}$ is a chain map.
On $J_r^l$ it acts by the derivation alone. Indeed, the derivation
preserves alternants, so the difference is an $S_r$-linear
multiplier, polynomial by normality in height one and zero in
cochain degree $-2$.

\emph{The Leibniz rule.}
Group each passage through $L$ into one segment.
In $U_{\rm after}-U_L$ identify its endpoints, as permitted
on maps from the unit, and keep the $h_i$ of these segments
as formal exterior letters. The constant term is $U_{\rm before}$.
Write $C_i h_i$ for the term linear in $h_i$ alone.
Since $\partial h_i=0$ at equal endpoints, taking the coefficient
of $h_i$ on the right in \eqref{I-eq:shear-telescope} gives
\begin{equation}\label{I-eq:shear-coefficient}
                         \partial C_i=z_0^q-x_i^q .
\end{equation}
For an even deformed cocycle $f$ into $L$, put $f_0=f(0)$,
$f_i=(\partial_{y_i}f)(0)$. Differentiation gives
$\partial f_i=-h_i f_0$. Thus $h_jh_i f_0=\partial(h_j f_i)$
and $C_i h_i f_0\equiv-(\partial C_i)f_i$ modulo boundaries.
Substituting in the expansion yields
\[
 U_{\rm after}f_0-f_0U_{\rm before}
 \equiv U_L f_0+\sum_i(x_i^q-z_0^q)f_i .
\]
Since $\sum h_i=0$, $\sum f_i$ is closed and the mean cut kills
the $z_0^q$ term. The rest specializes the pure derivation.
Changing a lift by $(\mathbf y)J_r^l$ contributes only dot
multiples, also killed. Apply this in each slot.
\end{proof}

\section{Identifying the two torus inputs}\label{I-sec:twoinputs32}

We compare the ordered symbol $\mathcal G_{e,d;b}$ of
Appendix~\ref{I-sec:symbol32} with the braid sheaf $\mathcal R_{e,d;b}$.
Characters determine the sizes of the section spaces but leave the
maps between them undetermined. For one label we recover the maps by
differentiation (Proposition~\ref{I-prop:onecenter32}). For several
labels we sort the strands and extend the comparison across collisions
(Proposition~\ref{I-prop:ordered32}).

\subsection{One center}\label{I-subsec:onecenter32}
Remove the free plane of translations from $\mathcal G_{e,d;1}$
to obtain $C_{e,d}$. On the \emph{$x$-cyclic chart} of $H_r$,
$1,x,\ldots,x^{r-1}$ is a basis of $\C[x,y]/I$. On $Z_r$ this gives
\[
 x^r=0,\qquad y=\sum_{q=1}^{r-1}c_qx^q,\qquad
 s=c_1,\qquad t=c_2,
\]
where $c_q$ has weight $X^{-q}Y$ and $s,t$ are used for $r\ge3$.
The \emph{section polynomial} is the coefficient in the frame of
Lemma~\ref{I-lem:char32}, with the power basis for determinant twists.

\begin{lemma}\label{I-lem:single32}
For coprime $r,d>0$ and $h=(r-1)(d-1)/2$ we have
\begin{equation}\label{I-eq:single32}
 \operatorname{ch}H^0(C_{r,d})=(1-X)Y^h p_{d,r}(X,Y).
\end{equation}
The section polynomials for $C_{3,d}$ have basis $s^it^j$,
$i,j\ge0$, $i+3j\le d-1$. For $C_{n,3}$, $n=4,5,8$, the bound
is $i+3j\le n-1$.
\end{lemma}
\begin{proof}
The smooth cyclic chart is dense in the punctual fiber by
purity (Section~\ref{I-app:hai-codim}) and Lemma~\ref{I-lem:fourchart}.
Thus the fiber is integral, and restriction is injective by
Lemma~\ref{I-lem:symbol32}. Removing the free plane in
Lemma~\ref{I-lem:char32} gives \eqref{I-eq:single32}.

In rank three the two cyclic charts miss only $\m^2$, so by
$S_2$ we need only test regularity on the second chart.
Swapping axes gives $(s^{-1},-t/s^3)$. The second frame is
$s^{d-1}$ times the first up to scalar, by weights and the units
on the overlap. Thus $s^it^j$ has exponent $d-1-i-3j$ in the new
first coordinate, giving the stated bound.

For $n\ge3$ prime to three, torus knot symmetry gives $C_{n,3}$
the same section weights $X^{n-1-i-2j}Y^{i+j}$ as $C_{3,n}$,
each once. In the frame of weight $X^{n-1}$ a monomial
$\prod c_q^{a_q}$ of this weight satisfies
\[
       \sum a_q=i+j,\qquad \sum(q-1)a_q=j .
\]
Thus $a_1\ge i$, with equality only for $s^it^j$. Conversely,
the shear translating $s$ preserves sections with constant frame
change by Lemma~\ref{I-lem:symbol32}. Hence $\partial_s^{i+1}$
kills the section, since its target weight corresponds to the
absent index $(-1,j)$. This forces $a_1\le i$ throughout.
\end{proof}

\begin{proposition}\label{I-prop:onecenter32}
For $n=4,8$ and the mean-cut trace $Z$ of $C_n^3$,
\[
 Y^{n-1}\mathcal H^{\rm ev}(\D Z)\simeq C_{n,3},\qquad
 \mathcal R_{n,3;1}\simeq\mathcal G_{n,3;1}
\]
compatibly with the plane gradings and, in the second formula, with the
free center coordinates.
\end{proposition}
\begin{idea}
We identify insertion with multiplication by comparing their
kernels. A discrepancy would survive differentiation down to
$Y$-degree zero, where hard Lefschetz rules it out. We start in
rank three and transport the two derivatives by $T(3,n)=T(n,3)$.
\end{idea}
\begin{proof}
Let $B_{r,d}$ be the mean-cut row of $C_r^d$ shifted by $Y^h$,
$h=(r-1)(d-1)/2$. By \eqref{I-eq:single32} it has the character
of $H^0(C_{r,d})$. Every $c_q$ has $Y$-degree one, so the degrees
are nonnegative and degree zero allows only the constant of weight
$X^h$. This line occurs by axis exchange in Lemma~\ref{I-lem:symbol32},
since the top constant below has weight $Y^h$.

\paragraph{Changing the presentation.}
To compare $T(r,d)$ and $T(d,r)$ we need to transport only
$\nabla_1,\nabla_2$. Write $\beta$ for the one-cycle correction of
\cite[Definition~5.11,
Proposition~5.13]{GHM24}. For $k=q+1\in\{2,3\}$ and $r\ge3$,
$\nabla_q$ acts by the $\beta$-image of the cycle
$(u_k-kz_0^{k-1}u_1)/k$. Indeed, $du_k=kz_0^{k-1}\xi$ and
$u_1$ acts by zero \cite[Remark~4.4]{GHM24}. In the joining rule
$kP[a,b,c]$ is the complete homogeneous polynomial of degree $k-2$.
Joining from $z_0$ gives the correction since
$(\sum_{j<i}h_j)h_i=h_i\sum_{j>i}h_j$ on the knot.
The cited convention indexes homotopies by left endpoints.
Shifting crossings to our degrees conjugates the differential and
homotopies by $(-1)^{\sum_j(j-1)d_j}$ on local degrees $d_j$.

Stabilization fixes $u_1,u_2,u_3$ in these ranks. Thus both operators
transport together for $r,d\ge3$ by
\cite[Proposition~5.15, Theorem~5.17]{GHM24}, also modulo the free
mean, which equals $z_0$ on homology. For writhe $w=d(r-1)$ the
correction $(r-w-1)/2=-h$ takes index $h$ to $\HH^0$. The identity
resolution has quantum degree $-w+r-1=-2h$ \cite[\S4.2]{GHM24},
and the equal finite characters fix the relative shifts.

\paragraph{Transporting the extreme line through a twist.}
The top constant $\eta$ spans weight $Y^h$ by adjacent differences
and the mean cut. To prove $\nabla_1^h\eta\ne0$ we give the
one-component Lefschetz argument of
\cite[Theorems~1.11 and~7.7]{GHM24} on the reduced object.
In $\mathrm{CA}_{1,\infty}$ the closed even central element
$U=(u_2-2xu_1)/2$ acts by $\nabla_1$ and commutes with all maps
of distinguished triangles, including the connecting maps.

By \cite[Propositions~5.19, 5.20 and~5.25, (32)]{GHM24} finitely
many triangles build the knot object from homological shifts of
\[
 \C[x]\otimes\bigwedge(\eta_1,\ldots,\eta_{2g})(2g),
 \qquad U=\sum_{j=1}^g\eta_{2j-1}\eta_{2j}.
\]
Apply $\C\LT_{\C[x]}-$ to the triangles. This preserves the
action of $U$, including on connecting maps. On homology $x$
acts as the free mean, so the two-term resolution of $\C$ gives
the ordinary quotient by the mean.
The displayed terms are free over $\C[x]$. After reduction,
exterior degree $p$ has quantum degree $2(p-g)$. Multiplication
by the two-form and contraction by its dual give the standard
$\mathfrak{sl}_2$ action of weights $p-g$. Hence $U^a$ identifies
quantum degrees $-2a$ and $2a$ with its homological shift.
The five lemma propagates these isomorphisms through the triangles.
Take $a=h$.

For the power-basis determinants $\Delta_x,\Delta_y$, insertion of
$\Delta_y^l$ tensors identity resolutions, giving the new top
constant up to scalar by Section~\ref{I-sec:det-character}.
Put $b=\binom r2$. In Leibniz's rule nonnegative $Y$-degrees
force exactly $lb$ of $h+lb$ derivatives onto $\Delta_y^l$.
Since $\partial_1^{lb}\Delta_y^l=(lb)!\Delta_x^l$,
\begin{equation}\label{I-eq:persist32}
 0\ne\nabla_1^{h+lb}(\Delta_y^l\eta)
 =\frac{(h+lb)!}{h!}\Delta_x^l\nabla_1^h\eta .
\end{equation}

\paragraph{Insertion and multiplication have the same kernel.}
Suppose $B_{r,d}$ has been identified with the section polynomials
so that $\nabla_q=\partial_{c_q}$ for $1\le q<r$. The mean cut kills
all dots, so insertion $\mu$ into $B_{r,d+lr}$ and chart multiplication
$m$ have common source $\overline J_l\otimes B_{r,d}$, where
$\overline J_l=J_r^l/(\mathbf x,\mathbf y)J_r^l$.
Indeed, products of $l$ alternants span this quotient and
transform by $\sgn^l$, so they come from determinant sections.
For $F(x)=\sum c_qx^q$,
\begin{equation}\label{I-eq:diffinsert32}
 m(a\otimes v)=
 \left.\frac{a(\mathbf x,F(\mathbf x))}{\Delta_x^l}
 \right|_{\mathbf x=0}v .
\end{equation}
Indeed, after substitution each determinant is divisible by
$\Delta_x$, and evaluation of the quotient at zero retains exactly
the chart determinant in powers $0,\ldots,r-1$. This also shows
that $m$ descends to $\overline J_l$. We use $l\ge0$ in rank three
and $d=3$, $l\gg0$ in ranks four and eight. In these ranges
$m$ surjects onto the section polynomials of $C_{r,d}M_r^l=C_{r,d+lr}$
by Lemma~\ref{I-lem:finite}.

Since $\partial_q$ preserves $J_r^l$ and $(\mathbf x,\mathbf y)J_r^l$,
$D_q=\partial_q\otimes1+1\otimes\nabla_q$ acts on the source.
By the chain rule and Proposition~\ref{I-prop:shear-slots},
\[
              mD_q=\partial_{c_q}m,\qquad
              \mu D_q=\nabla_q\mu .
\]
Thus $m(\ker\mu)$ is graded and stable under every chart
derivative. If nonzero it contains a nonzero constant, by differentiating
a homogeneous polynomial according to any of its monomials.
Taking the degree-zero part of a preimage, we find that
$\ker\mu$ contains the line of $Y$-degree zero, spanned by
$\Delta_x^l\otimes\nabla_1^h\eta$ since every $x$-only alternant
is divisible by $\Delta_x$. This contradicts \eqref{I-eq:persist32}.
Hence $\ker\mu\subseteq\ker m$. Since $m$ is onto and the targets
have equal dimension, the kernels agree and $\mu$ is onto.
The induced identifications $\phi_l\mu_l=m_l$ respect further
insertions, since for a section $c$ of degree $j$,
\[
 \phi_{l+j}(c\mu_l(a,v))=m_{l+j}(ca,v)=c\phi_l\mu_l(a,v).
\]

\paragraph{Starting in rank three.}
For $(3,1),(3,2)$ use $\langle1\rangle,\langle1,s\rangle$
respectively, by weights and Lefschetz, scaling so that $\nabla_1s=1$.
The kernel argument with $l=1,2$ gives $(3,4),(3,8)$ respectively.
Transport $\nabla_1,\nabla_2$ to $(n,3)$, whose section polynomials
are the same by Lemma~\ref{I-lem:single32}. For $3\le q<n$ the image
of $\nabla_q$ is stable under $\partial_s,\partial_t$ by commutativity.
If nonzero it would again contain a constant, requiring a source
of weight $X^{h-q}Y$. No such weight occurs. Thus $\nabla_q=0$
for $q\ge3$ in the required range, as is $\partial_{c_q}$.
The kernel argument now identifies the high section modules over the
determinant ring. Sheafify by Lemma~\ref{I-lem:allcutmaps} and
restore translations.
\end{proof}

\subsection{Separating colors}
Color strands by components, allowing several components per color.

\begin{lemma}\label{I-lem:sorting-three}
Invert all inter-color differences in second coordinates. Between
stable sorting shuffles a braid becomes the external product of its
color restrictions up to shifts. Each pure full-twist slot acts on
relative Proj by the diagonal section action for the colors.
For positive words and any number of colors the sorting map is
an equivalence wherever different colors have disjoint supports,
both on closed rows and on maps from the unit into a pure braid.
\end{lemma}
\begin{proof}
\emph{Sorting.}
For each color word take the positive permutation braid from
grouped colors preserving order within colors. Insert these
shuffles and their inverses between crossings. Equal colors pass
through the shuffle by uniqueness of reduced positive permutation
lifts and inversion. For different colors one crossing sign cancels
the change of shuffle. We can switch to this sign after inverting
the parameter difference \cite[(4.1)--(4.3), Proposition~4.3]{GH22}.

\emph{The disjoint open.}
For positive words all changes go from positive to negative,
giving a single polynomial map. Each change acts by $1$ on $B_i'$
and by $y_{i+1}-y_i$ on $R$, of weight $Y$. Cancelling $B_i'$ in
the cone leaves the arrows $x_i-x_{i+1}$ and $y_{i+1}-y_i$ up to
sign. The off-diagonal matrix units contract multiplication by both
differences. Slide dots along the two arcs to the returning wires,
using centrality at the seam. For disjoint colors at least one
difference is locally a unit, so the cone vanishes.

\emph{The map for a pure slot.}
Keep the slot parameters independent and write $r_i$ for the
number of strands of color $i$ in the slot. Conjugate by the full
shuffle, including spectators, inserting an inverse pair at the unit.
These pairs cancel between slots, preserving products. Each restricted
block remains consecutive. Sorting on maps from the unit gives
\begin{equation}\label{I-eq:triple-ideal}
              J_r^l\longrightarrow\prod_i J_{r_i}^l .
\end{equation}
After reordering, dot slides give polynomial linearity. At every
height-one prime both ideals are the unit ideal and sorting is
invertible, since mixed diagonals have codimension two. The map
is therefore multiplication by a nonzero constant. Normalize it
in power one and take tensor powers with the same inverse shuffle
contractions at every interface. This gives the usual inclusion,
also after identifying parameters within components since the
homotopies of representatives specialize.

Expansion by row blocks realizes this inclusion as the section
map for disjoint union with Segre polarization. The maps agree on
distinct ordered points, hence on the reduced ordered covers over
the disjoint open by density. Now descend within colors.
\end{proof}

\subsection{Extension from two labels}
\begin{proposition}\label{I-prop:ordered32}
For $1\le b\le8$ one has
$\mathcal R_{4,3;b}\simeq\mathcal G_{4,3;b}$
up to a plane character, with permutations fixing the cyclic
chart generator. In particular the normalized even sheaf for
the outer insertion in \eqref{I-eq:fixed-braid} is
$\mathcal G_{4,3;8}M_{32}$ up to a plane character.
\end{proposition}
\begin{idea}
Factorization reduces the comparison in codimension one to two
labels. In that case a discrepancy at the unique collision divisor
would change the Hilbert polynomial. Depth then gives the result
across all collisions.
\end{idea}
\begin{proof}
First forget permutations. Write
$\delta_k(b)=\delta_0+k\binom{4b}2$ for $e=4,d=3$.

\paragraph{Factorization.}
Group the labels by color with sizes $b_i$. Where the colors are
disjoint, the universal quotient algebra on $\mathcal W_{4;b}$
splits by color, even in families. Indeed, the ideals
$\prod_{j\text{ of color }c}(x-u_j,y-v_j)^{4b}$ are pairwise
comaximal for different $c$. Their product kills every fiber,
hence the algebra by local freeness over the reduced base. Apply
the Chinese remainder theorem. We show that the sheaves factor
there \emph{without a grading shift}, assuming for the braid that
the comparison holds for each group.

\emph{The braid.}
Apply Lemma~\ref{I-lem:sorting-three} to the high sections in
Lemma~\ref{I-lem:allcutmaps}. Deleting colors preserves the
number of turns. Shuffle length increases and decreases equally
often, so half the mixed crossings change sign. Their weight $Y^L$
accounts for the normalization since
\[
 L=4(3+4k)\sum_{i<j}b_i b_j
   =\delta_k(b)-\sum_i\delta_k(b_i).
\]
Cover this locus by principal opens inverting one coordinate
difference for each mixed pair. Disjoint union on the known
smaller supports is finite over its image, by properness over the
label base, separatedness of the target and uniqueness of primary
decomposition. It pulls the determinant back to the external product.
Localization of finite \v Cech complexes and K\"unneth therefore
identify the diagonal products with the high sections of the finite
pushforward, with section action by \eqref{I-eq:triple-ideal}.
Relative $\Proj$ recovers the sheaf, and the same sorting map
works on all opens. For singleton groups this uses only
Proposition~\ref{I-prop:onecenter32}.

Localization at all $v$-differences is injective on high
sections by freeness over $\C[\mathbf v]$, hence on the sheaf.
There the singleton factorization applies. Thus the reduced ideal
of $\mathcal W_{4;b}$ annihilates $\mathcal R_{4,3;b}$, which
is torsion free of rank one on $\mathcal W_{4;b}$.

\emph{The symbol.}
Let $D_x,D_y$ denote the opens where the first and second
coordinates, respectively, separate the colors. By Lemma~\ref{I-lem:symbol32}
the factorization maps there have pure $X$- and $Y$-shifts.
On the overlap their ratio and its inverse are rational
multipliers integral over the support, since the endomorphism
algebra is finite. Thus the ratio is a unit on the normalization.
The projection to the normal label base is proper with geometrically integral generic fiber,
so every such unit comes from the base.

These units are constants times Laurent monomials in the inverted
differences. Absorb first differences into the map on $D_x$ and
second differences into the map on $D_y$, adjusting one scalar.
The maps now agree, and the common shift is both pure $X$ and
pure $Y$, hence trivial.

Among disjoint colors, the complement of $D_x\cup D_y$ imposes
one equality in each coordinate. With $l$ distinct points its
dimension is at most $(2l-2)+(4b-l)\le5b-2$ by
Lemma~\ref{I-lem:fourchart}. Both symbols are maximal
Cohen--Macaulay, so the factorization extends by depth.

\paragraph{Two labels.}
Remove common translations. The centered braid and symbol sheaves
$R,G$ agree off the collision. Take $L=R\cap G$ inside their
common rational sections. Both quotients $R/L,G/L$ have proper
support on the punctual fiber.

For $m=2(3+4k)$ and $k\gg0$ the uncentered braid character
in twist $k$ is
\[
            Y^{\delta_k(2)}p_{m,8}(X,Y)/(1-Y)^2
\]
by Lemmas~\ref{I-lem:puiseux-input} and~\ref{I-lem:allcutmaps}.
At $Y=X^{-1}$ it agrees with the symbol character by
Lemma~\ref{I-lem:char32}. Centering multiplies both by $(1-X)(1-Y)$.
Subtract the Euler character of $L M_8^k$ in $\Q(X)$. Proper support
makes the two quotient characters Laurent polynomials, so we can
now set $X=1$ and obtain equal Hilbert polynomials.

There is a unique collision divisor. On the centered cyclic chart
it has parameter $u_1-u_2$ by Lemma~\ref{I-lem:symbol32}, and
the rest of the punctual fiber has dimension at most six by
Lemma~\ref{I-lem:fourchart}. At its generic point the two rank-one
lattices over the discrete valuation ring are comparable. If
unequal, just one quotient would have dimension seven, hence
Hilbert polynomial of degree seven by ampleness of $M_8$.
Thus $R,G$ agree in codimension one. Depth of $G$ and torsion
freeness of $R$ give $R\hookrightarrow G$. Its cokernel has proper
support and zero Hilbert polynomial, so vanishes.

\paragraph{More labels.}
Group one pair and keep the other labels separate.
Factorization and the two-label result give a comparison wherever
only that pair may coincide. On distinct configurations the ratios
are constants by the units argument, since base diagonals have
codimension two. Rescale and glue by density.

The remaining configurations map into codimension at least two
in the $v$-base. For the braid, regular sequences there stay
regular on free high sections, hence on homogeneous localizations
and their degree-zero parts. For the symbol, the punctual bound
gives $v$-fibers of dimension at most $l+(4b-l)=4b$.
Thus both sheaves have depth at least two along the omitted locus,
and the comparison extends.

\paragraph{Permutations.}
The units argument gives uniqueness up to scalar, so the actions
differ at most by a character. For large $k$, average a homogeneous
lift of the fixed top constant modulo $(\mathbf v)$ in $\mathsf H_k$
to obtain a fixed section of weight $Y^{\delta_k(b)}$
(Section~\ref{I-sec:det-character}). Its image on the dense
$y$-cyclic chart is nonzero. By axis exchange the fixed symbol
frame has the same weight. The coefficient therefore has trivial
weight and is constant, since the coefficients of $x=F(y)$ have
$X$-degree one and the $v_i$ have weight $Y$. Hence the character
is trivial.

Adding one full turn gives the statement about the outer sheaf.
\end{proof}

\section{Odd homology at the specified twists}\label{I-sec:fixed-proof}

We compute $D_1$ by duality on $H_{32}\times H_8$.
The dimension bound in Appendix~\ref{I-app:geometry32} leaves
only the two adjacent columns $-1,0$ in the spectral sequence.
The component constructed in Appendix~\ref{I-sec:collision32}
contributes to column $-1$.

\subsection{From ordered centers to a pair of schemes}
On $P=H_{32}\times H_8$ write $(U,T)$ for the two schemes and
$M_U,M_T$ for their determinant lines. To match the labels of $U$
with the points of $T$ and forget their order, put
\[
 \mathcal B_d=\left(\mathcal G_{4,d;8}\LT_{A_8}P_8^\vee\right)^{W_8}
 \qquad(d=1,3).
\]
We suppress plane characters, which preserve parity.
Let $W(4,8)$ be the reduced closure of the pairs consisting of
eight length-four jets at distinct points and their centers,
and $Z(32,8)$ its reduced punctual fiber. For a Cohen--Macaulay
sheaf $E$ of pure dimension $a$ on a smooth $N$-fold $L$ put
$E^!=R\mathcal{H}om_L(E,\omega_L[N])[-a]$, a sheaf in degree zero.

\begin{lemma}\label{I-lem:join32}
The $\mathcal B_d$ are rank-one Cohen--Macaulay sheaves on
$W(4,8)$ of dimension $40$, and
\[
 \mathcal B_3^!\simeq\mathcal B_1 M_U^{-2} M_T,\qquad
 \mathcal A:=\mathcal B_1 M_T^{-4}
 \quad\text{is a finite birational }\OO_{W(4,8)}\text{-algebra}.
\]
\end{lemma}
\begin{idea}
Matching the labels drops dimension by the number of equations,
so duality applies factor by factor. For $d=1$ the natural frames
over distinct points and over the cyclic chart differ by the
transition function of $M_T^4$.
\end{idea}
\begin{proof}
\emph{Dimension and duality.}
By Appendix~\ref{I-app:hai-dual},
$P_8^\vee=P_8 M_T^{-1}\otimes\sgn_8$.
Thus $P_8^\vee$ is the pushforward of a line bundle on the
ordered cover. Its external product there with the symbol is
Cohen--Macaulay of dimension $40+16$ by Lemma~\ref{I-lem:symbol32} and flatness of the cover.
A matched cluster of $k$ labels contributes at most
$2+(4k-1)+(k-1)=5k$ by Lemma~\ref{I-lem:fourchart}.
Thus the sixteen matching equations are regular on the product
and its dual. Finite pushforward preserves maximal depth by pulling
back parameters, as does passage to the invariant summand.

The averaging projector is self-dual and the matching equations
have determinant character $\sgn_8^2=1$. Finite duality replaces
$P_8^\vee$ by $P_8=P_8^\vee M_T\otimes\sgn_8$, canceling the
sign in \eqref{I-eq:symboldual32} and giving the asserted duality.

\emph{Rank and support.}
Every component before averaging meets the simultaneous $x$-cyclic
chart. Indeed, the dimension bound drops if distinct centers have
equal first coordinates or $x$ is nonregular on a primary summand.
On this chart
\[
 I_U=(Q^4,y-F),\quad I_T=(Q,y-G),\qquad
 Q=\prod_i(x-u_i),\quad \deg F<32,\quad\deg G<8 .
\]
Before matching, the two ordered charts have free coordinates
$(u_i,F)$ and $(u_i,G)$ separately, by density of distinct roots.
After matching first coordinates, the remaining equations are
$F(u_i)=G(u_i)$. Equivalently the Vandermonde matrix kills the
coefficient vector of $(F-G)\bmod Q$, so its determinant
$\Delta=\prod_{i<j}(u_i-u_j)$ kills each coefficient.
The fixed symbol generator and the sign in $P_8^\vee$ select
the alternants. They lift by averaging and are divisible by $\Delta$.
Thus multiplication by $\Delta$ maps the polynomial ring in the
coefficients of $Q,F$ onto the alternants. It is injective after
inverting $\Delta^2$, hence everywhere. This gives a line on the
graph $G=F\bmod Q$ even at collisions. By purity the reduced ideal
of $W(4,8)$ annihilates $\mathcal B_d$ globally, proving the
support and rank assertions.

\emph{The algebra structure.}
For $d=1$ the singleton symbols are structure sheaves by
Lemma~\ref{I-lem:finite}. The symbol factorization in
Section~\ref{I-sec:twoinputs32} uses only Lemmas~\ref{I-lem:symbol32}
and~\ref{I-lem:fourchart}, so it gives a frame of weight zero
over distinct ordered points. Permutations act by constants,
since units descend to the configuration space and are constant.

On the simultaneous $x$-cyclic chart with distinct $u_i$ the
coefficients of $F$ are free.
Thus the ratio of the fixed cyclic generator to this frame is a
Laurent monomial in first differences up to scalar. Permutation
symmetry makes the exponents equal, and the weight
$X^{112}=X^{4\binom82}$ from Lemma~\ref{I-lem:symbol32} makes
the ratio proportional to $\Delta^4$. Hence the frame is invariant.

If $d$ is the wedge of the ordered idempotents, then
$m=1\wedge x\wedge\cdots\wedge x^7=\pm\Delta d$.
The factor $\Delta m^{-1}\otimes\sgn_8$ from $P_8^\vee$
is therefore $\pm d^{-1}\otimes\sgn_8$ on the overlap.
Only the transition from $d^4$ to $m^4$ remains. Thus
$\mathcal A$ is trivial on the union of these opens, which
covers in codimension one by Lemma~\ref{I-lem:div32}. Depth
identifies $\mathcal A$ with the direct image of the structure
sheaf of this union, a birational algebra finite by coherence.
\end{proof}

\subsection{The two surviving degrees}
For $J_{4,7;8}$ and $C_8^{59}$ the exponents are $7=3+4$ and
$59=3+7\cdot8$. By the twist rule of Section~\ref{I-sec:fixed-braid}
we need one twist by $M_U$ and seven by $M_T$, giving
\begin{equation}\label{I-eq:ordinary32}
 \mathcal K=(\mathcal B_3 M_U)\LT_{\OO_P}(C_{8,3} M_T^7),
\end{equation}
where the second factor is pulled back from $H_8$. The support
of $\mathcal K$ lies in the projective punctual fiber $Z(32,8)$.

\begin{lemma}\label{I-lem:survive32}
A bounded spectral sequence for the reduced bottom row of
\eqref{I-eq:fixed-braid} degenerates at $E_2$ with
$\mathbb H^p(P,\mathcal K)$ in filtration $p$ up to an even plane shift.
Only $p=-1,0$ can occur. For $h^p=\dim\mathbb H^p(P,\mathcal K)$,
\begin{equation}\label{I-eq:threecolumns}
                  D_0=h^0,\qquad D_1=h^{-1} .
\end{equation}
\end{lemma}
\begin{proof}
\emph{The spectral sequence.}
The mean-cut inner knot belongs to $\T_0$ by
Lemma~\ref{I-lem:origin-q}, and its cut slides to the overall mean.
In \eqref{I-eq:pair} take the test $F_0J$. By
Lemma~\ref{I-lem:puiseux-kernel} and the inverse right McKay
equivalence of Section~\ref{I-sec:det-tests}, we obtain
the left module by taking derived sections of the outer kernel
and the right by doing the same for the inner folded sheaf tensored
with $P_8^\vee$.
Their cohomologies are even and equal up to plane characters to
\[
 M=\Gamma(\mathcal G_{4,7;8}),\qquad
 N=\Gamma(P_8^\vee\otimes C_{8,3}M_T^7).
\]
Indeed, only column zero survives on the second page of the bounded
\v Cech spectral sequences by Propositions~\ref{I-prop:onecenter32}
and~\ref{I-prop:ordered32} and Lemma~\ref{I-lem:vanish32}.

Resolve the $A_8$ diagonal by the sixteen coordinate differences,
with generators of matching weights in Koszul degree $-1$ before
folding. Taking simultaneous $W_8$-invariants computes the tensor
over $B_8$ by exact averaging, with
$\sigma(n\otimes m)=n\sigma^{-1}\otimes\sigma m$ on $N\otimes M$.
Over $A_8$ we may interchange the factors.
Filtering by Koszul degree $p$ takes cohomology first in the two
modules, giving
\[
 E_2^p=\Tor_{-p}^{A_8}(M,N)^{W_8}=\mathbb H^p(P,\mathcal K).
\]
For the second equality use the same resolution on the external
product of the ordinary sheaves. Its terms are acyclic by
K\"unneth and the same vanishing, and associativity gives
\eqref{I-eq:ordinary32}. Thus $p\le0$ without assuming formality
of the folded inputs.

\emph{The bound from below.}
Shift duality by the expected dimension $80-40-9=31$, putting
$\mathcal K^!=R\mathcal{H}om_P(\mathcal K,\omega_P[80])[-31]$.
The factors in \eqref{I-eq:ordinary32} are Cohen--Macaulay of
codimensions $40,9$ and the ambient canonical lines are trivial. Thus $\mathcal K^!$ is
the derived tensor of the two dual sheaves, in nonpositive degrees.
Its support has dimension at most $32$ by Lemma~\ref{I-lem:dim32}.
Both complexes extend by zero to the product of Hilbert schemes
of the projective plane since their support is proper.
By proper duality \cite[Tag~0FVV(5),(7)]{Stacks}
and truncation,
\begin{equation}\label{I-eq:edge32}
 \mathbb H^p(P,\mathcal K)^\vee=\mathbb H^{31-p}(P,\mathcal K^!),\qquad
 \mathbb H^{-1}(P,\mathcal K)^\vee=H^{32}(P,\mathcal H^0 \mathcal K^!).
\end{equation}
Indeed, $\mathcal K^!$ and $\tau_{\le-1}\mathcal K^!$ have
hypercohomology only through degrees $32$ and $31$, respectively.
This gives the second equality and excludes $p<-1$. No $d_r$
with $r\ge2$ can connect the remaining columns $-1,0$.
Since $M,N$ are even, column $p$ has cochain parity $p\bmod2$,
giving \eqref{I-eq:threecolumns}.
\end{proof}

\subsection{Classes on the component of dimension 32}
\begin{proof}[Proof of Proposition~\ref{I-prop:odd32}]
By \eqref{I-eq:threecolumns} and \eqref{I-eq:edge32},
$D_1=\dim H^{32}(P,\mathcal H^0\mathcal K^!)$.

\emph{A quotient on the component.}
Let $i:X=\overline Y_{4,8}\times G\hookrightarrow P$ be the component
of Proposition~\ref{I-prop:X32}. Removing translations in
\eqref{I-eq:symboldual32} gives $C_{8,3}^!=C_{8,5}M_T^{-2}$,
and Lemma~\ref{I-lem:join32} gives
$\mathcal B_3^!=\mathcal B_1 M_U^{-2}M_T$.
Dualize the twists, restrict to $X$, and use
$\mathcal B_1=\mathcal A M_T^4$ and the rank-six trivial quotient
of $C_{8,5}|_G$ from Lemma~\ref{I-lem:quotient32}. This gives
\[
 \mathcal H^0 \mathcal K^!
 =(\mathcal B_1 M_U^{-3} M_T)\otimes(C_{8,5}M_T^{-9})
 \twoheadrightarrow i_*\big((\mathcal A|_X)M_U^{-3} M_T^{-4}\big)^{\oplus6}.
\]
Let $\nu:X^\nu=\widetilde Y\times G\to X$ be the normalization.
The generic fiber of $\mathcal A|_X$ is a nonzero finite algebra
by lying over. Its normalized trace of multiplication takes $1$ to
$1$ and local sections to integral elements, since each eigenvalue
is integral over $\OO_X$. This gives a generically surjective map
$\mathcal A|_X\to\nu_*\OO_{X^\nu}$.

\emph{Passage to top cohomology.}
After twisting, both maps surject on $H^{32}$, since the kernels
have dimension at most $32$ and the cokernels at most $31$.
Thus \eqref{I-eq:edge32} and top-degree
duality on $X^\nu$ with
$\omega_{X^\nu}=\mathcal H^{-32}(\omega^\bullet_{X^\nu})$
as in \cite[Tag~0FVV(2),(6)]{Stacks} give
\[
 H^0(X^\nu,\omega_{X^\nu}\nu^*(M_U^3 M_T^4))^{\oplus6}
   \lhook\joinrel\longrightarrow\mathbb H^{-1}(P,\mathcal K).
\]
No Cohen--Macaulay hypothesis on the normalization is needed.
By Proposition~\ref{I-prop:normal32} and \eqref{I-eq:threecolumns}
this gives $D_1\ge 6\dim\operatorname{Sym}^{16}(\C^5)
=6\binom{20}{4}=29\,070$.
\end{proof}

\appendix
\part*{Appendices}

\section{Colliding eight jets of length four}\label{I-sec:collision32}

\begin{proposition}\label{I-prop:collision32}
The punctual fiber $Z(32,8)$ has dimension at least $32$.
More precisely, it contains a $32$-dimensional family in which
$U$ has coprime initial equations of degrees four and eight and
$T$ is defined by two independent cubics and all quartics.
\end{proposition}
\begin{idea}
We put the jets on a rational nodal quartic. On its normalization
choose a polynomial $q$ cutting out the centers such that $q^4$
descends to the quartic but $q$ does not. This lets us vary the cubic
pencil through the centers independently of the initial equations of
$U$. Dilation then brings all eight jets to the origin.
\end{idea}
\begin{proof}
Let $X,Y$ vary among polynomials in $z$ of degree $<32$ and $q$
among monic squarefree octics. Substitute $x=X(z),y=Y(z)$ modulo
$q$ and $q^4$. On the open set where the following lists are bases,
the two kernels define the centers $T$ and the eight jets $U$,
respectively.
\[
 B_1=(1,y,x,y^2,xy,x^2,y^3,xy^2),\qquad
 B_4=(x^iy^l)_{0\le i<4,\ 0\le l<8}.
\]
Expand $x^2y,x^3$ in $B_1$ and $x^4,y^8$ in $B_4$. Retain the
coefficients of terms of at least the degree of the monomial expanded.
For $x^2y,x^3$ together, $x^4$ and $y^8$ the respective counts are
$4,22,6$. We seek a point where all $21$ strictly higher coefficients
vanish and the $32$ retained coefficients have independent differentials.

\paragraph{The quartic.}\label{I-app:check32}
Let $s_+=m+a$, $s_-=m-a$, $s_0=-2m$ be the roots of
$s^3-\ell s=c$. With $k=K-\ell$ put
\[
 X=z^3+kz,\qquad Y=z^4+(k+K)z^2+cz+\beta X.
\]
For each $s$ the two roots $u,v$ of $z^2-sz+s^2+k=0$ map to
$X=-Ks-c$, $Y=-K(s^2+k)+\beta X$. Near $(K,a,m,\beta)=(5,2,0,0)$
the six preimages are distinct, as are the three images.
The parametrization is birational since its degree divides both 3 and 4.
The three double fibers account for the arithmetic genus of the quartic.

For $d\ge2$ the polynomials of degree at most $4d$ agreeing on each
pair have basis $X^iY^l$ with $i<4$, $i+l\le d$. Indeed, interpolation
gives three independent conditions, leaving $4d-2$ dimensions, and
the displayed monomials have distinct degrees $3i+4l$. For $d=3$ this expresses
$X^4$ in the basis, giving a relation $F(X,Y)=0$ with leading form $x^4$.

Impose $q(u)=\lambda^{-1}q(v)$ with $\lambda=\ii,\ii,-1$ on the
three pairs in order. These conditions are independent on $1,X,Y$
by the formulas for the images, so the three coefficients below the
leading term of $q$ are free. A general $q$ avoids the pairs and any
prescribed finite set and is squarefree. Indeed, polynomials of degree
at most seven interpolate the six values and a first jet elsewhere,
so a double root there imposes two conditions before the point varies.

\paragraph{The long relations.}
The basis for $d=8$ gives $q^4=G(X,Y)$ with $\deg G=8$,
$\deg_x G<4$ and $G_8(0,1)=1$. A dependence in $B_4$ would give a
nonzero multiple $q^4 L$ of degree at most $37$. Since $L$ agrees on
each pair and has degree at most five, the basis for $d=2$ gives
$L\in\langle1,X,Y\rangle$. None of $32,35,36$ occurs in $B_4$.

First vary $Y$ by arbitrary polynomials of degree $<32$. The variation
of the $x^4$ expansion is $F_y(X,Y)\dot Y\bmod q^4$, giving rank $22$
on the retained coefficients. Indeed, $F$ contains $y^3$ by degree
in $z$, so $F_y(X,Y)$ is nonzero and is a unit modulo a general $q$.
The $22$ coefficients remain zero in our quartic family.

Next fix the quartic and vary $q$ freely, defining $G$ by subtracting
the $B_4$ expansion from $y^8$. If the three higher coefficients for
$y^8$ have zero derivative, differentiation gives $\dot G(X,Y)=4q^3\dot q\bmod q^4$, since the
quotient $G(X,Y)/q^4$ is initially one.
Both sides have degree $<32$, so they agree identically.
Evaluation on each pair forces $\dot q(u)=\lambda^{-1}\dot q(v)$,
giving rank three. Reimpose the three conditions on $q$.
At infinity $w=X/Y$ is a parameter and $1/Y$ has order four, so
\[
 G_8(w,1)=H^4\bmod w^4,\qquad H=q/Y^2=1+O(w).
\]
The coefficients of $w,w^2,w^3$ in $H$ depend triangularly with
nonzero diagonal on those of $z^7,z^6,z^5$ in $q$. This gives the
three equal-degree coefficients for $y^8$ and lets us fix $H\bmod w^4$
while varying the quartic.

\paragraph{The cubic pencil.}
Cubics through the centers pull back to $qp$ with $\deg p\le4$
and $p(u)=\lambda p(v)$. Their leading forms at $(w,1)$ are
$H(p/Y)\bmod w^4$. Write
\[
 p=d+eX+fY+g(z^2-\beta z)+hz,\qquad
 p/Y=f+ew+gw^2+hw^3\bmod w^4 .
\]
In $(p(u)-\lambda p(v))/(1-\lambda)$ the terms $z,z^2$ become
\[
 Z=s/2+R,\qquad W=-s^2/2-k+sR,\qquad
 R=\frac{u-\lambda v}{1-\lambda}-s/2.
\]
Here $R_0=0$ and $R_\pm^2=k+3s_\pm^2/4=K-(a\mp3m)^2/4$.
Thus $d,e,f$ are found by interpolating the following identity on the three roots.
\[
 K(e+\beta f)s+Kfs^2=\text{constant}+gW+(h-\beta g)Z.
\]
Write $(e,f)^t=M(g,h)^t$. Choose the ordering with
$R_\pm=\pm2$ at $(K,a,m,\beta)=(5,2,0,0)$. On $m=0$ we have
$R=rs$ on all three roots, where $r^2=K/a^2-1/4$. Hence
\[
 KM=\begin{pmatrix}-2\beta r&r+1/2\\r-1/2&0\end{pmatrix}.
\]
The difference $M_{12}-M_{21}=1/K$ recovers $K$, the sum
recovers $r$ once $K$ is known, and $M_{11}$ then recovers $\beta$.
These three entries have independent differentials since $\partial_a r\ne0$. For the fourth, differentiate the
interpolant of $R-s$ in $m$ at our point. The interpolant vanishes identically
there, so motion of the nodes contributes nothing. Differentiating
$R_\pm^2$ and using $R_0=0$ gives the values $-1/4,-1/4,2$
at $2,-2,0$. The derivative is therefore $2-9s^2/16$.
Its quadratic coefficient is $\partial_m(KM_{22})=-9/16$.

Thus the pencil varies in four independent directions. Multiplication
by fixed $H$ is invertible modulo $w^4$. For $H=1$ the coefficients
of $w^2,w^3$ are $g,h$, so projection onto these two coefficients
is still invertible for general $H$. The two relations therefore
eliminate $x^2y,x^3$, giving $B_1$.

\paragraph{Dilation.}
The differential is block triangular with ranks $22,3,3,4$.
Thus the coefficient map is smooth at our point. Its image contains
a neighborhood of the given eleven equal-degree entries with all
higher entries zero. Lift each higher entry, from degree
$l$ to degree $i>l$, to $\tau^{i-l}b$ with arbitrary $b$ by formal
smoothness. Dilation by $\tau$ multiplies this entry by $\tau^{l-i}$
and kills the lower entries in the limit.

The cycles tend to zero, so Hilbert--Chow properness gives a limit
over $\C[[\tau]]$. For $U$ the two initial forms remain coprime with
rectangular basis by openness. Their homogeneous quotient surjects
onto the associated graded and has the same length. For $T$ every
quartic vanishes since its expansion used degrees at most three.
The two cubics leave precisely $B_1$ by length. Both charts thus
recover all $32$ prescribed coefficients.
\end{proof}

\section{The ordered cover and the vanishing theorem}\label{I-app:hai}

For Section~\ref{I-sec:det-tests} and Appendix~\ref{I-sec:vanish32}
we recall Haiman's description of sections, the dual of the
Procesi bundle and the vanishing on $H$ and its punctual fiber.

\subsection{Alternation}\label{I-app:hai-free}
In Section~\ref{I-sec:det-tests} take $g=r$, $W=\mathfrak S_r$ and
$H\xleftarrow{p}X\xrightarrow{q}\Spec A$ the ordered cover.
Let $Z$ be the Hilbert--Chow scheme fiber over $r[0]$.
By \cite[Theorems~3.1, 5.1, Propositions~3.4.1--3.4.3]{Hai01}
the fibers of $P=p_*\OO_X$ carry the regular representation,
$P^W=\OO_H$ and $P^{\sgn}=\LL=\det V$ by alternation.
Evaluation at the remaining point identifies
$V=P^{\mathfrak S_{r-1}}$. Indeed, power sums in the other points
are total traces minus that evaluation, giving surjectivity, and
ranks agree.

Write $R(r,l)$ for the coordinate ring of the reduced union of
graphs $(a_i,b_i)=(x_{f(i)},y_{f(i)})$, $f:[l]\to[r]$.
For $l=rd$ alternate in $d$ blocks of $r$ extra pairs.
Repetitions give zero, so restriction to the graph ordered
identically in every block is injective on this part.
Alternating monomials gives $J_r^d\otimes\sgn^d$ multiplicatively,
the sign coming from permuting the base points.
By \cite[Corollary~3.8.3 and Proposition~3.8.4]{Hai01} the ideal
is integrally closed. Indeed, order in each pair of independent
linear differences is a valuation since the associated graded
ring is a domain.

\subsection{Duality}\label{I-app:hai-dual}
The product volume of character $(XY)^r$ extends to $H$
\cite[Propositions~3.6.3 and~3.7.4, (44)--(45)]{Hai01}.
Hence \cite[Propositions~5.4--5.5]{Hai02} give
\[
 \omega_{X/H}=\omega_X\otimes p^*\omega_H^{-1}
 \simeq p^*\LL^{-1}\otimes\sgn,\qquad
 P^\vee\simeq P\otimes\LL^{-1}\otimes\sgn .
\]
Indeed, $p^*\omega_H$ and $q^*\omega_{\Spec A}$ have the same
character. Over distinct points the ordered idempotent determinant
contributes just the sign, since units are constant by codimension
two. Equivariance follows by density. By finite flat and proper
duality the inverse of $\Phi=Rq_*p^*$ is
$(p_*(\omega_{X/H}\otimes Lq^*(-)))^W$. Thus $P^\vee$ represents
forgetting the action and corresponds to the left regular module.

\subsection{Vanishing and the punctual fiber}\label{I-app:hai-codim}
By \cite[Theorems~2.1--2.2]{Hai02} we have in degree zero
\[
 R\Gamma(H,P\otimes V^{\otimes l})=R(r,l),\qquad
 R\Gamma(Z,P\otimes V^{\otimes l})=R(r,l)/A^W_+R(r,l).
\]
For $H$ we give a finite-rank version of the argument in the
erratum to \cite[proof of Theorem~2.1]{Hai02}. Apply $\Phi^{-1}$ to the
evaluation map $R(r,l)\to\Phi(V^{\otimes l})$.
Freeness in the $y$'s \cite[Theorems~4.1--4.2]{Hai01}
and $x$-translation give resolution length $\le r-1$
\cite[Corollary~5.8]{Hai02}. In \cite[(137)--(138)]{Hai02}
take $A_0$ free on the monomials in the extra pairs with each
exponent $<r$. By the characteristic equations they generate
both $R(r,l)$ over $A$ and $V^{\otimes l}$ over $\OO_H$.
For $r>1$ the kernel of $A_0\to R(r,l)$ has projective dimension
$\le r-2$ by dimension shifting. Use its minimal graded free
resolution, choosing equivariant generators at each step by
averaging lifts modulo $A_+$. For $r=1$ the kernel is zero.

Since $\Phi^{-1}(A)=\OO_H$, the cone in (138) ends in a surjection
onto $V^{\otimes l}$. Truncating at its locally free kernel leaves
width $\le r-1$. Over disjoint clusters, assigning each extra point
to a cluster splits the map into external products of smaller maps.
Thus the cone is exact off the one-point locus by induction from $r=1$.

On the $x$-cyclic chart
let $F$ express $y$ in powers of $x$ below $r$.
The Koszul resolution for $y_i=F(x_i)$ stays exact by polygraph
freeness after changing $y\mapsto y-F(x)$ on all pairs, including
the extra ones. In the alternating part the Vandermonde kills
$b_j-F(a_j)$ by interpolation. This gives the chart isomorphism
of \cite[(139)--(147), Lemma~5.13]{Hai02}. The remaining locus
has codimension $\ge r$ by Lemma~\ref{I-lem:fourchart}, so exactness
follows as in \cite[Theorem~5.11]{Hai02}. Indeed, at a generic point
of the union of the homology supports all homology has finite
length. Derived local cohomology therefore preserves the complex.
But its free terms in degrees $1-r,\ldots,0$ over this regular
local ring have local cohomology only in degrees $\ge r$,
forcing total cohomology into positive degrees, a contradiction.

For $Z$ use \cite[Propositions~2.3--2.4]{Hai02}. In the
Cohen--Macaulay universal family the two marked coordinates and
the trace-free part $V'$ of $V$ cut out $Z$. Indeed, killing
$V'$ equates each marked monomial with its normalized trace.
Setting the marked point to zero then kills all positive power
sums. Conversely, modulo these sums normalized trace is evaluation
at zero. The punctual dimension bound makes the $r+1$ equations
regular, so $Z$ is Cohen--Macaulay.

Pushed down to $H$, the Koszul resolution has terms
$V\otimes\bigwedge^i(V'\oplus\C^2)$, summands of sums of tensor
powers of $V$ up to characters. These are acyclic after tensoring
by $P\otimes V^{\otimes l}$. On sections the last cokernel is
$R(r,l+1)$ modulo the last pair and the positive invariants.
This is the asserted quotient of $R(r,l)$. Indeed, averaging over
the $r$ choices for the last pair supplies the inverse, since
positive monomials in that pair average to normalized power sums.
Taking invariants at $l=0$ gives $\Gamma(Z,\OO_Z)=\C$, and
alternation gives the assertions for determinant powers.

\section{Ordered symbols on the Hilbert scheme}\label{I-sec:symbol32}

For coprime $e>0,d\ge0$ put $n=eb$, $b\ge1$, $M_n=\det V_n$.
Let $\mathcal W_{e;b}\subset H_n\times(\A^2)^b$ be the reduced
closure of unions of length-$e$ curvilinear schemes at distinct
ordered labels $(u_i,v_i)$. It is projective over the labels,
being closed in the base change of Hilbert--Chow along
$e\sum_i[(u_i,v_i)]$.

Section~\ref{I-sec:twoinputs32} needs the labels even at collisions.
We retain the $u_i$ as scalar coordinates in parabolic induction.
Their cotangent variables give the $v_i$ in the \emph{symbol},
the associated graded for the Hodge filtration. We use left
$D$-modules, the trace pairing on matrices and function weights $X,Y$.

\begin{lemma}\label{I-lem:symbol32}
There is a graded rank-one maximal Cohen--Macaulay sheaf
$\mathcal G=\mathcal G_{e,d;b}=X^{b-n}Y^{-b}\mathcal G_0$
on the integral $(n+b)$-fold $\mathcal W_{e;b}$. It carries
simultaneous linear shears and label permutations, the latter
fixing the $x$-cyclic generator of weight $X^{(bd(n-1)-n+b)/2}$.
\begin{enumerate}
\item Before cyclic descent the matrix symbol has commuting support,
is Cohen--Macaulay of dimension $n^2+b$ and has frame scalar
exponent $bd$. Slope zero gives the ordered structure sheaf
after descent up to grading, hence $P$ on forgetting labels.
\item Over disjoint first spectra $\mathcal G$ factors up to
an $X$-power, forgetting permutations, and similarly for second
spectra with $Y$. Common translations split off a free plane.
For $b=1$ this leaves
$C_{e,d}=X^{1-e}F_{d/e}=F^0_{d/e}$ of Ma if $e>1$, a line otherwise.
\item For $d>0$ filtered projection off the ordered scalars
and removal of the first mean take $\mathcal G_0$ to the centered
sheaf of \cite[Definition~8.4]{BAHM26}, with character multiplier
at the identity
\begin{equation}\label{I-eq:symbolcut32}
                  (1-X)Y^{-b}(1-Y)^b .
\end{equation}
\item Adding $e$ to $d$ tensors by $M_n$. For $0<d<e$,
up to plane character,
\begin{equation}\label{I-eq:symboldual32}
 \mathcal G_{e,d;b}^{!}\simeq
 \mathcal G_{e,e-d;b}\otimes M_n^{-2}\otimes\sgn_b ,
\end{equation}
where $!$ is duality into the dualizing complex shifted back by
the support dimension.
\end{enumerate}
\end{lemma}
\begin{idea}
We induce a product of cuspidal $D$-modules, retaining the block
scalars. The dimension bound of Lemma~\ref{I-lem:fourchart} forces
the direct image to be an intermediate extension in degree zero,
with Cohen--Macaulay symbol. We compute its cyclic chart grading,
compare with the centered sheaf of \cite[Definition~8.4]{BAHM26}
and use $\mathfrak{sl}_2$ to exchange the axes. Filtered duality
then identifies the complementary slope.
\end{idea}

\begin{proof}
\emph{Ordered induction.}
For $d>0$, $n\ge2$ we use
\cite[\S6.3.2, Definition~6.3]{BAHM26} with $(M,N)=(bd,n)$
and block size $e$, restoring the common scalar on $\mathfrak{gl}_n$.
For all slopes and ranks take matrices $x$ preserving a flag of
dimensions $e,2e,\ldots,n$. Write $x_{ii}$ for the endomorphism
of its $i$th successive quotient and use the projective map
\[
 (x,\text{flag})\longmapsto(x,u_1,\ldots,u_b),\qquad
                   u_i=\tr(x_{ii})/e .
\]
On the traceless blocks $x_{ii}-u_iI$ take the external product
of cuspidal intermediate extensions of the rank-one systems on
the regular nilpotent orbits with monodromy $\exp(2\pi\ii d/e)$
\cite[\S2.5.2, Definition~2.2]{Ma26}. The generator is conjugation
along a path in $\SL_e$ from $I$ to $\exp(2\pi\ii/e)I$.
Use complex character summands of finite covers of Hodge type
$(0,0)$, with constant systems in scalar directions and no
nilpotent factor for $e=1$. Pull back by the block projection,
descend from adapted frames and take the indicated direct image.

\emph{Support and concentration.}
Projective strictness \cite[Théorème~5.3.1, (5.3.1.1)]{Sai88}
lets us take associated graded before cohomology. For covectors
$y,\eta_i=-ev_i$, the cotangent formula
\cite[Lemma~2.3, Theorem~3.4, Proposition~3.5]{Ma26}
places every cohomology symbol over
\[
 [x,y]=0,\qquad x,y\text{ preserving the flag},\qquad
 x_{ii}-u_iI,\ y_{ii}-v_iI\text{ nilpotent}.
\]
Indeed, conjugation gives the commutator, free off-block variation
forces $y$ to preserve the flag, and scalar variation gives
$\tr(y_{ii})=-\eta_i$. The block symbols give nilpotence.
Thus the joint cycle is $e\sum_i[(u_i,v_i)]$, so the labels
are finite over the matrices.

For $l$ distinct labels, let $r_j$ be the primary sizes and $h_j$
the numbers of Jordan blocks of the first matrix.
Lemma~\ref{I-lem:fourchart} bounds the dimension by
\[
 n^2-\sum r_j^2+2l+\sum(r_j^2-h_j)\le n^2+l .
\]
A nonzero holonomic module requires dimension $n^2+b$, forcing
$l=b$ and every $h_j=1$. Equal first coordinates cost another
dimension. On the resulting open set primary decomposition
determines the flag in order. The cotangent locus is irreducible
since the centralizer of each regular block consists of polynomials
in it. The direct image there is the closed pushforward of a line
connection in degree zero. The dimension bound excludes any
cohomology or subquotient supported on the boundary. Hence the
direct image is the intermediate extension in degree zero.

\emph{The symbol and its descent.}
The Hodge symbol is Cohen--Macaulay by
\cite[Lemme~5.1.13]{Sai88} and generically a line on the conormal
variety. The reduced ideal of the support kills it by purity.
Adjoin a vector $\xi$, restrict to $\C[x,y]\xi=\C^n$ and descend
along the frame torsor. This preserves maximal depth and leaves
dimension $n^2+b+n-n^2=n+b$. The support is $\mathcal W_{e;b}$
by density of the curvilinear locus.

\emph{Slope zero.}
Here $e=1$, giving the complete flag resolution with ordered
eigenvalues. Its matrix symbol is the normalization sheaf by
\cite[Lemma~2.4.3, Theorems~4.1.1,
1.3.3]{Gin12}. The cyclic open is already normal by
\cite[Theorem~3.1]{Hai01} and \cite[Proposition~8.2.4,
Corollary~8.2.5]{Gin12}, giving the ordered structure sheaf in (1).

\emph{Permutations and determinant twists.}
The $\GL_e$ lifts of scalar exponent $d$ agree with the primitive
character on $\mu_e$, and their correction $(d/e)\sum_i\tr_i$
vanishes on the determinant-one Levi. Permuting frames and factors
gives the action on the open system as in \cite[\S6.3.2]{BAHM26},
hence on the intermediate extension. Increasing $d$ by $e$
raises the scalar exponent $bd$ by $n$, adding one frame
determinant \cite[Remark~6.8]{BAHM26}.

\paragraph{Grading on the cyclic chart.}
For Hodge index $p$ and Euler eigenvalue $\theta$ on $(x,\mathbf u)$
give $\mathcal G_0$ weight $X^{\theta+p+(n^2-b)/2}Y^{p-n+b}$.
The Euler action is semisimple and preserves the filtration
as in \cite[\S4.1]{Ma26}. Indeed, after a finite power cover of the
dilation torus the open line has trivial orbit monodromy. Its action
and projection pullbacks then agree. Normalization at the identity
gives the cocycle law, and equivariance extends from the line of
type $(0,0)$ by intermediate extension.

For regular $x$ the $n$ coefficient equations of
$\det(T-x)=\prod_i(T-u_i)^e$ cut out a smooth base by submersivity
of the characteristic map. Even at collisions the cyclic presentation
gives $\dim\ker\prod_{i\le j}(x-u_i)^e=je$. These kernels form the
unique flag with cyclic quotients, so induction here is the closed
pushforward of a line. The left delta generator has $p=n$ by
codimension and $\theta=-\binom{n+1}2$ by the equation degrees.

For the line itself an $x$-cyclic vector $\xi$ identifies the
framed base with $\GL_n\times\A^b$ via
$A=[\xi,x\xi,\ldots,x^{n-1}\xi]$ and $\mathbf u$.
Divide a generating loop of frames by an $n$th root of its determinant.
This preserves conjugation on $x$ and gives a path in $\SL_n$
ending in $\mu_n$. The character of exponent $bd$ on $\mu_n$ has order
dividing $e$, so the $e$th tensor power of the connection is
constant. Its frame character is $\det^d$, hence a horizontal
frame times $(\det A)^d$ descends. Dividing its degree by $e$
and including the delta and grading shifts gives the generator
of $\mathcal G$ weight
\[
 X^{(d/e)\binom n2-\binom{n+1}2+(n^2+b)/2}
 =X^{(bd(n-1)-n+b)/2}.
\]
The chart has coordinates $u_i$ and the coefficients of $F$ in
$(\prod_i(x-u_i)^e,y-F(x))$, with $\deg F<n$, $v_i=F(u_i)$.
Weights are integral here, hence everywhere by purity. Chart
units are constant, so we can normalize permutations to fix the
generator, compatibly with the power basis and the ordinary
permutations at slope zero.

\paragraph{Projection off the labels.}
For $d>0$, $n\ge2$, forgetting $\mathbf u$ recovers the induction
of \cite[Definition~6.3]{BAHM26} with a free common scalar.
The projection is finite on the support, so we may compactify and
apply projective strictness as in \cite[\S3.5.2]{Ma26}.
The graded relative de Rham complex is Koszul on $\eta_i=-ev_i$.
Its $j$-forms shift $(\theta,p)$ by $(j,-j)$, contributing
$(-1)^{b-j}\binom bjY^{-j}$. Removing the first mean adds $1-X$.
These $b+1$ cuts are regular. Indeed, with $l$ distinct labels,
$v_i=0$, $\sum u_i=0$ leave $l-1$ label parameters. The dimension
bound becomes $n^2-\sum h_j+l-1\le n^2-1$, so maximal depth applies.
In the top term $(\theta',p')=(\theta+b,p-b)$. The geometric
degrees $i=\theta+p+(n^2-b)/2,\ j=p-n$ agree with
\cite[\S8.1, (33)]{BAHM26}, since $j=p'-(n-b)$ and
\[
 i-j-(n-b)+(b-1)/2=\theta'+(n^2-1)/2 .
\]
This proves \eqref{I-eq:symbolcut32}, also after cyclic descent
by finiteness on symbols.

\paragraph{Common translations and factorization.}
Separate the means $\bar u,\bar v$ of the labels and the
traceless part of $x$. The scalar factors before taking symbols
are the constant system in $\bar u$ and the delta module at
$\tr(x)/n-\bar u=0$. Their symbol is free on $(\bar u,\bar v)$,
the delta shifting $(\theta,p)$ by $(-1,1)$. Translations preserve
cyclicity and the determinant. For $b=1$, $e>1$ this leaves
$X^{1-e}F_{d/e}$ \cite[\S\S5.4,6.7]{Ma26}. For $n=1$ only the
delta on $x=u_1$ with free center plane remains, and the same
cut formula gives a line at the centered point.

For disjoint first spectra, smooth pullback in adapted frames
gives the external product of intermediate extensions times the
space of primary decompositions. The covector along this space
vanishes and cyclicity is tested blockwise. Only an $X$-shift
remains, since the $Y$-exponent $p-n$ is additive.

\paragraph{Exchange of axes.}
On the filtered module consider
\[
 -\tfrac12(\tr(x^2)-e\sum u_i^2),\qquad
 \tfrac12(\tr(\partial_x^2)-e^{-1}\sum\partial_{u_i}^2).
\]
Their symbols in degrees $0,2$ vanish on the reduced support by
the joint cycle formula. Thus their filtration degrees drop to at
most $-1,1$. Their commutators with coordinates and derivatives
give, after exponentiation, the shears
\[
 (y,\mathbf v)\longmapsto(y,\mathbf v)+t(x,\mathbf u),\qquad
 (x,\mathbf u)\longmapsto(x,\mathbf u)+t(y,\mathbf v),
\]
respectively. Their bracket is Euler plus $(n^2+b)/2$, the difference
of the two degrees on $\mathcal G$. This $\mathfrak{sl}_2$ action
preserves total weight. Each total weight space is finite-dimensional
since the matrix symbol is finite over coordinates of total degree
one. Hence the action integrates to $\SL_2$, commuting with frames
and permutations and preserving cyclicity. The Weyl element exchanges
axes up to sign, giving the second cyclic chart and factorization
over disjoint second spectra.

\paragraph{Duality.}
Filtered duality inverts the open system up to Tate twist on
complex character summands of finite covers. By
\cite[\S\S2.1--2.2, Proposition~2.3]{SS14} the coherent dual
on special linear frames is therefore the complementary symbol
up to grading. The $Y$-action of $-1$ removes the cotangent sign.
Conjugation and the frame torsor have trivial determinant.
The scalar difference $-bd-b(e-d)=-n$ costs one inverse determinant
and the volume of the adjoined vector costs another.

Write $B=\binom n2$. The chart coordinates $u_i,[x^j]F$,
$0\le j<n$, give canonical frame weight $\sgn_b X^{b-B}Y^n$.
The invariant symbol generators have $X$-exponents summing to
$B-n+b$ and the power basis of $M_n$ weighs $X^B$. Thus the
remaining character in \eqref{I-eq:symboldual32} is $\sgn_b$
with suppressed plane factor $(XY)^n$.
\end{proof}

\begin{lemma}\label{I-lem:char32}
Take $d>0$ and either $b=1$ or $(e,b)=(4,2)$. For $k\ge0$ put
\[
 a=d+ke,\quad m=ba,\quad
 \delta_k=(m(n-1)-n+b)/2=\delta_0+k\tbinom n2,\qquad
 g_k=\operatorname{ch}R\Gamma(\mathcal G M_n^k)
\]
at the identity. Let $p_{m,n}$ be the ordinary unreduced bottom
character of $T(m,n)$ with unshifted top identity in weights
$X=Q$, $Y=Q^{-1}t^{-2}$. For $b=1$,
\begin{equation}\label{I-eq:char32}
 g_k=Y^{\delta_k}p_{m,n}(X,Y)/(1-Y),
\end{equation}
with no higher cohomology. For $b=2$, $k\gg0$,
$g_k(X,X^{-1})=X^{-\delta_k}p_{m,n}(X,X^{-1})/(1-X^{-1})^2$.
In both cases the untwisted cyclic chart generators have weights
$X^{\delta_0}$ and $Y^{\delta_0}$.
\end{lemma}
\begin{proof}
Lemma~\ref{I-lem:symbol32} gives the chart weights. Projectivity
over the labels makes cohomology finite over their polynomial
ring, so $g_k$ is rational with denominator dividing
$(1-X)^b(1-Y)^b$. We specialize $Y=X^{-1}$ in this sense.

\emph{From ordered labels to matrix invariants.}
For $e=b=1$ the claim is immediate on the free plane. Otherwise
let $V=\C^n$ and $S_{m,n}=\operatorname{gr}^0N_{m,n}$ in the
geometric grading of \cite[\S8.1]{BAHM26}. We claim in the indicated ranges of $k$
\begin{equation}\label{I-eq:matrices32}
 (1-X)(1-Y)^b g_k=X^{b-n}\operatorname{ch}
 (S_{m,n}\otimes\operatorname{Sym}^m V^*)^{\GL_n}.
\end{equation}
Twisting replaces $d$ by $a$. Passing to $\mathcal G_0$ multiplies
by $X^{n-b}Y^b$, canceling the $Y^{-b}$ in \eqref{I-eq:symbolcut32}.
The restriction argument in Appendix~\ref{I-sec:vanish32} starts
from the centered flag model, independently of this character
calculation. It identifies the centered sections with affine
invariants and gives vanishing of higher cohomology, also after
undoing the regular cuts.
The scalar weight $m$ of the matrix symbol selects vector degree
$m$, proving \eqref{I-eq:matrices32}.

Apply the Calaque, Enriquez and Etingof construction
\cite[\S8.3, Proposition~8.7 and \S9.6]{CEE09} in the dual
vector convention of \cite[\S7.6, Proposition~7.5]{EGL15}.
For $(M,N)=(m,n)$, symmetrizing $(V^*)^{\otimes m}$ selects
the trivial $\mathfrak S_m$ part of $\gr^0 L_{n,m}$
\cite[Theorem~6.9, (24), \S8.1 and (33)]{BAHM26}.
The central scalar already acts trivially. Substituting
$(q,h)=(X,XY)$ in the Euler and filtration grading multiplies
the geometric character by $X^{b-n+(b-1)/2}$ by the degree
conversion above. Thus the trivial part has character
\begin{equation}\label{I-eq:eulerpart}
             X^{(b-1)/2}(1-X)(1-Y)^b g_k .
\end{equation}

\paragraph{One label.}
For $b=1$ put $D=(1-X)(1-Y)$ and $Q_{e,a}=p_1[-D\mathbb X^{e,a}]$
as in \cite[\S4.4]{Ma26}. In the character formula of
\cite[Lemma~4.1 and Theorem~4.6]{Ma26} in matrix rank $n$, pair
with $h_m$ and move the involution to the second factor to obtain
\begin{equation}\label{I-eq:oriented32}
 (1-X)(1-Y)g_k=\langle Q_{e,a}1,e_m\rangle .
\end{equation}
This includes $m=1$. Axis exchange in Lemma~\ref{I-lem:symbol32}
makes the left side symmetric in $X,Y$.

In \cite[\S1.1 and Corollary~3.4]{Mel22} dots have weight $t$
and $[1]$ has weight $-(qt)^{-1/2}$ with final identity unshifted,
so $(q,t)=(Y,X)$. In $\HH^0$ tensoring the polynomial rings over
the ground field or over the symmetric polynomials gives the same
centralizer, since symmetric polynomials act equally on both sides.
Use $n$ turns on $m$ strands, preserving writhe minus width
$mn-m-n$. At exterior degree zero (hook $e_m$), the reduced
Mellit formula \cite[Theorem~4.7]{Ma26} gives
\[
 (q/t)^{\delta_k/2}(1-t)p_{m,n}
   =(qt)^{-\delta_k/2}\langle Q_{e,a}1,e_m\rangle .
\]
The factor $1-t$ cancels Mellit's free dot $1/(1-t)$ in
Corollary~3.4. Thus \eqref{I-eq:oriented32} gives \eqref{I-eq:char32}.

\paragraph{Two labels.}
Set $X=s^2$, $Y=X^{-1}$, $w=n(m-1)$ and
\[
 S=\sum_{\lambda\vdash m}\chi^\lambda(a^b)
 X^{-(e/a)c_\lambda}s_\lambda[1/(1-X)],\qquad
 c_\lambda=\sum_{(i,j)\in\lambda}(j-i).
\]
At $Y=X^{-1}$ the filtration variable is one, leaving the Euler
grading with finite-dimensional pieces. By
\cite[Theorem~6.9, (24)]{BAHM26} the rank-$m$ module at parameter
$e/a$ has irreducible summands of lowest types $a\tau$,
$\tau\vdash b$, with multiplicities $\dim V_\tau$.
In the character formula \cite[Theorem~1.4 and \S4.1, case $r=0$]{EGL15}
the plethysms sum to
\[
 \sum_{\tau\vdash b}(\dim V_\tau)s_\tau[p_a]
      =p_a^b=\sum_{\lambda\vdash m}\chi^\lambda(a^b)s_\lambda .
\]
Replacing the reflection representation by the permutation
representation in the denominator multiplies the numerator by $1-X$.
By the Frobenius formula the average of
$\chi^\lambda(\sigma)/\det_{\C^m}(1-X\sigma)$ over $\mathfrak S_m$
is $s_\lambda[1/(1-X)]$. Thus the spherical character is
$(1-X)X^{(m-1)/2}S$, and \eqref{I-eq:eulerpart} gives
\[
 (1-X^{-1})^b g_k(X,X^{-1})=s^{m-b} S .
\]
It remains to show $p_{m,n}(X,X^{-1})=s^w S$ since
$w-2\delta_k=m-b$.

By evenness $p_{m,n}(X,X^{-1})$ is the bottom Euler specialization.
In \cite[\S\S3.2--3.4, Lemma~3.1, Proposition~3.3]{Mau16},
$\tau^{e/a}p_a^b$ has Schur coefficients
$\chi^\lambda(a^b)v^{-n}X^{(e/a)c_\lambda}$ by the power-sum
expansion and the full-twist eigenvalue $v^{-m}s^{2c_\lambda}$
on $Q_\lambda$. In the torus-surface framing
\cite[\S4.1, remark after (9)]{Mau16} each self-linking and pairwise
linking is $ae$, giving total exponent $ae(b+2\binom b2)=mn$.
Conversion to the ambient polynomial therefore contributes
$(-1)^b v^{mn}$. The hook formula gives
\[
 [v^{-m}]\langle Q_{\lambda^t}\rangle
 =\prod_{\square\in\lambda^t}
 \frac{s^{c(\square)}}{s^{h(\square)}-s^{-h(\square)}}
 =(-s)^m s_\lambda[1/(1-X)] .
\]
Transposition negates content and introduces the sign
$(-1)^{m-b}$ of cycle type $a^b$, so the three signs cancel.
As $mn-n-m=w-m$, we get $[v^{w-m}]P=s^m S$. By \eqref{I-eq:pi}
the same coefficient is $s^{m-w}p_{m,n}(X,X^{-1})$, as required.
\end{proof}

\section{Cohomology bounds for the two torus inputs}\label{I-sec:vanish32}

High twists determine the sheaves, but \eqref{I-eq:fixed-braid}
requires vanishing at specific low twists.

\begin{lemma}\label{I-lem:vanish32}
With $V$ tautological on $H=H_8$, $L=\det V$ and $P$ the Procesi bundle,
\[
 H^{>0}(\mathcal G_{4,7;8})=0,\qquad
 H^{>0}(H,P^\vee\otimes C_{8,3}\otimes L^7)=0 .
\]
\end{lemma}
\begin{idea}
For triples $(x,y,v)$ we show that local cohomology on the
noncyclic locus contributes no derived invariants. A weight
estimate then reduces the first vanishing to an affine calculation.
The full Procesi bundle falls outside this estimate. We resolve
the diagonal of $H\times H$ and show that a very negative weight
$-t$ on the second factor bounds the cohomological degree on
the first by $9-t$.
\end{idea}

\begin{proof}
The first step also computes sections as invariants for
Lemma~\ref{I-lem:char32}. For the hook summands of $P^\vee$ see
\cite[Theorem~6.4]{Ma26} in the coprime case and the statement
of \cite[Theorem~8.6]{BAHM26} in general. The second vanishing
here requires all summands.

\paragraph{Restriction to cyclic triples.}
Let $s=eb\ge2$ and $\sigma=d/e>0$. Adjoin a vector to the
centered matrix symbol of Lemma~\ref{I-lem:symbol32} and tensor
by a finite-dimensional $\GL_s$-representation with all weight
entries $\ge-1$. We claim that restriction to cyclic triples
preserves derived $\GL_s$-invariants of sections. By affineness
before restriction and reductivity, the descended sheaf then has
no higher cohomology and its sections are the unrestricted invariants.

\emph{The flag model.}
Use \cite[(27), Theorem~7.1(1)]{BAHM26} with $(M,N)=(bd,s)$.
Refining each quotient of the partial flag to a full flag gives,
in adapted frames, a product of Springer maps with free scalar
and off-block directions. The clean block extensions are those of
\cite[\S\S3.3--3.8, (26)--(35)]{Ma26}. The equations
$x_{i,i+1}y_{i+1,i}=0$ for $e\nmid i$ are a regular sequence in
disjoint variables. Their consecutive differences in each block
give the traceless diagonal of the commutator. For its strictly
upper entries we retain the full Koszul complex.

Put $f=\binom{s}{2}$ and let $2\rho$ be the sum of the positive roots of
$\GL_s$. For a fixed flag the first matrix ranges over traceless
block scalars and all strictly upper entries. Its normal space
in $\mathfrak{sl}_s$ has all negative roots and $s-b$ zero weights.
Thus the closed embedding and full flag projection contribute
respectively $(-2\rho,f+s-b)$ and $(2\rho,-f)$ in character
and filtration degree
\cite[(14)--(15), Lemma~3.2, Theorem~3.4, Corollary~3.7 and (32)--(35)]{Ma26}.
Only the shift $s-b$ remains. On the $i$th simple entry of a block,
a positive loop lifts to conjugation ending at $\exp(-2\pi\ii i/e)I$.
Hence the Deligne lattice has residue $r_i=i\sigma-\lceil i\sigma\rceil$.
With $r_0=r_e=0$, the scalar correction gives weight
$\sigma+r_{i-1}-r_i$ in position $i$.

Proper pushforward commutes with restriction, so compute local
cohomology on the noncyclic locus in the flag model. Fix the flag,
replacing $\GL_s$ by the upper triangular group. Work termwise
on the smooth ambient space before imposing the commutator.
Both matrices have all strictly upper entries free and the second
also has entries $(i+1,i)$ for $e\nmid i$. The Koszul terms are
exterior powers of the dual commutator target (strictly upper
entries and block-traceless diagonal), twisted by the character
obtained by concatenating the block weights. Since $e\sigma=d$
is integral, these are
\[
             w_i=\lceil i\sigma\rceil-\lceil(i-1)\sigma\rceil .
\]

\emph{The normal directions.}
Stratify by increasing dimension $s-k$ of the subspace $U$
generated by the vector under both matrices, then by Schubert
cells in closure order. Here $k>0$. Words of length at most $s-1$
suffice since successive spans grow strictly until stable.
At a coordinate representative let $J$ index the complement $U^c$.
Among positions from $U$ to $U^c$, let $A$ count strictly upper
positions and $D$ the extra ones in the second matrix.

For fixed $U$ there are $2A+D+k$ linear equations and the open
condition of generation in $U$. Spanning words recover $U$
regularly wherever their minor is nonzero. Since the cell has
dimension $A$, the stratum is smooth of codimension $c=A+D+k$.
Its normal bundle is the space of forbidden entries modulo the
cell tangent space, embedded by
\[
       h\longmapsto(hx_U-x_{U^c}h,hy_U-y_{U^c}h,hv).
\]
Indeed, a kernel element kills every word applied to $v$, hence
all of $U$. The map depends only on diagonal blocks and the vector,
so scaling $U^c$ gives the normal quotient weight one.

\emph{The weight estimate.}
Each stratum is closed in the remaining open. For a vector bundle,
the local cohomology sheaf along the stratum occurs in degree $c$.
Filtering fractions
by pole order in local normal coordinates gives as successive
pieces the restriction tensored with $\det N\otimes\operatorname{Sym}^j N$,
$j\ge0$, for the normal bundle $N$. Thus the normal contribution
is at least $c$, the exterior contribution at least $-A$ and the
frame contribution at least $-k$. Including the character gives
\[
        c-A-k+\sum_{i\in J}w_i
        =D+\sum_{i\in J}w_i\ge\lceil k\sigma\rceil>0 .
\]
Indeed, a run of $l$ indices of $J$ within a block weighs at least
$\lfloor l\sigma\rfloor$ by telescoping. At the start of the block
it weighs $\lceil l\sigma\rceil$, and every other run adds one to $D$.

Pass to the stabilizer of $U$ on the fiber over the coordinate
point. First compute ordinary sheaf cohomology there on the finite
affine cover by spanning-word minors of weight zero. Coordinate
functions of free entries from $U^c$ to $U$ have weight one,
all others weight zero. Thus cohomology still has strictly positive
weights. Apply derived stabilizer invariants on the second page of
the spectral sequence, so the covering opens need not themselves
be stabilizer invariant. In the unipotent radical the block from
$U$ to $U^c$ vanishes, giving its coordinate ring nonnegative
conjugation weights. Hence the bar complex preserves strict
positivity and diagonal torus invariants kill every term.
These calculations commute with the filtered union in pole order.
Successive localization proves the claim.

\emph{The first vanishing.}
Take the trivial frame representation and undo the regular cuts
in \eqref{I-eq:symbolcut32} one at a time. Each cut coordinate
acts surjectively on higher cohomology of the preceding sheaf by
the exact sequence. These modules are bounded below in total weight
by properness over the labels, so surjectivity in positive degree
forces them to vanish.

\paragraph{The diagonal.}
By Section~\ref{I-app:hai-dual} it remains to prove
$H^{>0}(H,P\otimes F)=0$ for $F=C_{8,3}L^6$. By restriction to
cyclic triples, $F$ is acyclic against frame bundles with weight
entries $\ge-7$, since $L^6$ adds six to each entry. For lower
weights we need a bound on cohomological degree.

On $H\times H$ use the tautological triples $(x_i,y_i,v_i)$.
For $A=\Hom(V_1,V_2)$ form the complex $T$ in degrees $-1,0,1$
\[
 A\longrightarrow A^2\oplus V_2\oplus V_1^\vee\longrightarrow A,
 \quad
 \begin{aligned}
 f&\mapsto(x_2f-fx_1,y_2f-fy_1,fv_1,0),\\
 (a,b,u,w)&\mapsto ay_1-y_2a+x_2b-bx_1+v_2w .
 \end{aligned}
\]
The first map is injective since an intertwiner killing $v_1$
vanishes by cyclicity. Dually, cyclicity of $v_2$ gives surjectivity
of the last map. In the rank-$16$ middle cohomology $E$ the section
$[(0,0,v_2,0)]$ cuts out the diagonal even in families. Indeed, its
vanishing means there is an intertwiner carrying $v_1$ to $v_2$,
necessarily an isomorphism. The section is regular by codimension.
Flatness of the diagonal over the second factor preserves Koszul
exactness with coefficients $P_1\otimes F_2$. The $r$th exterior
power occurs in degree $-r$, so it suffices to show
\[
 H^{>r}(H\times H,P_1\otimes\bigwedge^r E^\vee\otimes F_2)=0 .
\]

\emph{Degeneration.}
Scale $(x_2,y_2,v_2)$ by $\tau$ in $T$ and take the alternating
summand of $(T_\tau^\vee)^{\otimes r}$ with cochain signs.
At $\tau=1$ it represents $\bigwedge^r E^\vee$. Give $\tau$
and the first plane weight one, fixing the second plane.
Then $T_\tau^\vee$ has generator weights $2,(1,1,0,1),0$.

With coefficients $P_1\otimes F_2$ the family is termwise flat
over $\A^1_\tau$. Since $F$ is punctual, the support is proper
over the first cycle space times $\A^1_\tau$, so hypercohomology
is bounded below in weight. Vanishing above $r$ at zero makes
$\tau$ surjective in those degrees, forcing vanishing on the
family. The exact sequence for $\tau-1$ gives the bound at one.

\emph{The first factor at zero.}
At $\tau=0$ the differential is independent of the second triple.
Before tensoring by $F_2$, decompose by irreducible second frame
representations as $\bigoplus_\rho K_\rho\boxtimes\rho(V_2)$,
including $P_1$ in $K_\rho$. Each $K_\rho$ has hypercohomology in
degrees $q\le r$. Indeed, the tensor complex ends in degree $r$,
and its terms on the first factor are summands of sums of $P_1$
times tensor powers of $V_1$, acyclic by Section~\ref{I-app:hai-codim}.

If a weight of $\rho$ has an entry $-t$, trivializing $V_2$
exhibits $K_\rho$ as a summand of the corresponding coordinate
weight space. We claim that its nonzero hypercohomology satisfies
\begin{equation}\label{I-eq:vertexbound}
                         q\le9-t .
\end{equation}
Indeed, at $\tau=0$ on the first copy of $H$ we have
\[
 T_0^\vee\simeq V_1\oplus [V_1\longrightarrow
 \ker(V_1^2\oplus\OO\xrightarrow{(-x_1,-y_1,v_1)} V_1)]
          \otimes V_2^\vee ,
\]
with bracket in degrees $-1,0$ and arrow $w\mapsto(y_1w,-x_1w,0)$.
The chosen coordinate selects the $t$th graded exterior power
of the bracket. At a point put $e=\dim(\ker x_1\cap\ker y_1)$.
The arrow has kernel of dimension $e$ and cokernel of dimension
$e+1$ by ranks. Thus at most $e+1$ of the $t$ factors can contribute
in degree zero, the rest in degree $-1$. Other coordinates contribute
only in nonpositive degrees. Fiber cohomology therefore lies in
degrees $j\le e+1-t$, and so does stalk cohomology by cancelling
unit entries over the local ring.

Thus $e\ge j+t-1$ on the support of $\mathcal H^j(K_\rho)$.
Only the cluster at the origin contributes to $e$, and there $x_1$
has at least $e$ Jordan blocks. Summing Lemma~\ref{I-lem:fourchart}
over clusters bounds the fiber dimension over each cycle by
$8-e\le9-j-t$ on each such stratum. The latter bound holds on the
whole support over that cycle, including infinitesimal fibers.
For Hilbert--Chow $\pi$, the theorem on formal functions
\cite[Tag~02OC]{Stacks} thus gives
$R^i\pi_*\mathcal H^j(K_\rho)=0$ for $i>9-j-t$.
Affineness of the cycle space proves \eqref{I-eq:vertexbound}.

\emph{Conclusion.}
Apply K\"unneth to each $K_\rho\boxtimes(\rho(V_2)\otimes F_2)$.
If all weight entries are $\ge-7$, the second factor contributes
only in degree zero and $q\le r$. Otherwise some entry is $-t$
with $8\le t\le r$, since each tensor factor contributes at worst
$-1$. The second factor is supported on $Z_8$ of dimension seven.
Thus the total degree is at most
\[
                         q+7\le16-t\le r .
\]
\end{proof}

\section{The punctual pair and its canonical sections}\label{I-app:geometry32}

On $W(4,8)$ the ideals $I=I_U,J=I_T$ satisfy
$J^4\subseteq I\subseteq J$ and $[U]=4[T]$ by closure from
distinct centers. This controls the algebra of Lemma~\ref{I-lem:join32}
in codimension one and bounds the punctual support in
\eqref{I-eq:edge32}. We then construct the canonical sections
and the quotient used in that formula.

\subsection{The collision divisor}
\begin{lemma}\label{I-lem:div32}
$W(4,8)$ is integral of dimension $40$. The nonreduced $T$ give
just one prime divisor, generically a double collision in the
simultaneous $x$-cyclic chart
\[
 I=(P^4,y-F),\qquad J=(P,y-F),\qquad
 P\in\C[x]\text{ monic of degree eight},\quad \deg F<32 .
\]
\end{lemma}
\begin{proof}
When $x$ generates both algebras the cycles give $P,P^4$,
and $I\subseteq J$ gives the same $F$ modulo $P$. Conversely
squarefree $P$ are dense in this affine space. The chart is dense
in $W(4,8)$ since the two curvilinear charts at each distinct
center are affine three-spaces with dense overlap. This proves
integrality and gives $8+32=40$ parameters.

The determinant of the trace pairing on $\OO_T$ vanishes
precisely for nonreduced $T$. Thus each component of this locus
is a divisor. On the chart it is the irreducible discriminant of
$P$, so it suffices to show that each component meets the chart.

Count a cluster of $k\ge2$ centers including its motion. If $T$
is noncurvilinear, both algebras have at least two blocks for $x$,
giving at most $2+(k-2)+(4k-2)=5k-2$ parameters by
Lemma~\ref{I-lem:fourchart}. Otherwise straighten $J=(x^k,y)$.
Since $y^4\in I$, the length-$4k$ algebra has at least $k$
blocks for $y$, giving at most $2+(k-1)+3k=5k-(k-1)$
parameters. Losses add, so a divisor requires one double cluster
with two $y$-blocks of size four and no other collisions.

For this $y$ the commuting nilpotents are two-by-two matrices
over $\C[y]/(y^4)$ with nilpotent constant term. This irreducible
family contains regular $x$ (take $y=x^2\bmod x^8$), so nonregularity
costs a dimension even with a cyclic vector. Thus generically
both algebras are curvilinear. A general linear coordinate generates
both and separates clusters. Since $\GL_2$ is connected, it
preserves each component, so each meets the chart for $x$.
\end{proof}

\subsection{Punctual incidence}
In $R=\C[[x,y]]$, $\m=(x,y)$, let $I_i^*\subset E_i=\C[x,y]_i$
be the space of degree-$i$ initial forms of $I$. For $V=R/I$ of
length $n$ put $V_i=\m^iV/\m^{i+1}V$, $h_i=\dim V_i$ and
$a=\operatorname{ord} I$. The drops $e_i=h_{i-1}-h_i$ for $i\ge a$
are nonnegative since multiplication by $E_1$ increases the dimension
of any nonzero space of binary forms. The stratum $Y_h$ is smooth
and irreducible. For smoothness and dimension see
\cite[Théorème~III.3.1, p.~69]{Bri77}. We compute the canonical
line at the same time. For plane characters $(Q,Q^{-1})$, extending
$h$ by zero,
\begin{equation}\label{I-eq:dim32stratum}
 \dim Y_h=n-\sum_{i\ge a}\binom{e_i+1}{2},\qquad
 \omega_{Y_h}=(\det V)^{-1}\prod_i(\det V_i)^{h_{i+1}-h_{i-1}} .
\end{equation}

Fix a filtration of type $h$ and write $D_j$ for endomorphisms
raising it by at least $j$. The filtered frame bundle consists of
$(x,y,v)\in D_1^2\times V$ with $[x,y]=0$ in $D_2$ and $\bar v$
cyclic on $\gr V$, forcing the $\m$-adic filtration. The commutator
differential surjects onto $D_2$ degree by degree. Indeed, varying
degree $l-1$ entries for $l\ge2$, a trace annihilator of degree
$-l$ commutes with both leading actions and kills $\bar v$,
hence vanishes.

After quotienting by $D_0^\times$, the tangent class for dimensions
and determinants is
\[
 V+2D_1-D_0-D_2
 =V+\sum_i\bigl(\Hom(V_i,V_{i+1})-\End(V_i)\bigr),
\]
since the matrix weights cancel and
$D_j/D_{j+1}=\bigoplus_i\Hom(V_i,V_{i+j})$.
Taking inverse determinants gives the canonical line. The dimension is
$n-\sum h_i^2+\sum h_i h_{i+1}=n-(a+\sum e_i^2)/2$,
as required since $\sum e_i=a$.

For irreducibility we degenerate every ideal to the same monomial
ideal. Move a general point of $\PP^1$ to $[0:1]$ so that all
nonzero spaces of initial forms have nonvanishing Wronskian there.
Row reduction fills the highest $y$-powers first in each degree.
Thus the lowest weights $(n+1)(p+j)-j$ on $x^py^j$ modulo $\m^n$
give a limit determined by $h$ and still in $Y_h$. Connectedness
of $\GL_2$ and of the degeneration keeps each ideal in the same
component as this limit. Smoothness now gives irreducibility.

\begin{lemma}\label{I-lem:dim32}
The variety of pairs of ideals $I,J\subset R$ of colengths
$32,8$ satisfying $J^4\subseteq I\subseteq J$ has dimension at most $32$.
\end{lemma}
\begin{proof}
We use separate bounds for $I,J$ and a sharper one for fixed $J$.

\emph{General bounds.}
Put $a=\operatorname{ord}I\ge b=\operatorname{ord}J$ and
$s=\min\{i:\m^i\subseteq J\}$. By \eqref{I-eq:dim32stratum} the
separate bounds are $32-a,8-b$. For fixed $J$ the choices of $I$
have dimension at most $32-s$. Indeed, specialize $J$ to the
monomial limit above. Fiber dimension can only increase since
the full incidence, with no order condition on $I$, is projective
over the space of $J$'s. By the pivot order $1,x,\ldots,x^{s-1}$
survive modulo $(J,y)$ in the limit. Thus $I\subseteq J$ forces
at least $s$ blocks for $y$ on $R/I$. Apply Lemma~\ref{I-lem:fourchart}.

\emph{The case $b=1$, and the case $b=2$ with $s\ge6$.}
The bound $(8-b)+(32-s)$ suffices in both cases since $b=1$
forces $s=8$.

\emph{The case $b=3$.}
The two Hilbert functions $(1,2,3,2)$ and $(1,2,3,1,1)$ each
give four parameters. This suffices if $a\ge4$. For $a=3$
fix $I$ first. Containing a prescribed nonzero cubic of $I_3^*$
is a proper closed condition on $J_3^*$ in each irreducible
stratum, since the translates of any nonzero cubic span $E_3$.
This gives $29+3$. Larger $b$ is impossible.

\emph{The case $(b,s)=(2,5)$.}
For $b=2$ the Hilbert function forces $s\ge5$, with
$(1,2,2,2,1)$ at equality. Write
$J=(Q,H)+\m^5$ with $Q=q+u+v$ in degrees $2,3,4$ and $H\in E_4$.
The lines of $q$ and $H\bmod qE_2$, then $u\bmod qE_1$ and
$v\bmod(qE_2+\C H)$ cost $2+1+2+1$ parameters using fixed lifts.
For fixed $q$ a common root leaves finitely many lines for $H$.
The fixed-$J$ bound then gives $(32-5)+5$. Otherwise $qE_3+HE_1=E_5$, so $J=(Q,H)$ by Nakayama.

If $F\in I\setminus\m J$, complete it to generators $F,L$ of
$J$. Regularity gives $(F)+J^4=(F,L^4)$ colength $4\cdot8=32$,
so this ideal equals $I$. For fixed $J$, each fiber of
$F\mapsto(F)+J^4$ on $(J\setminus\m J)\bmod\m^{32}$ is therefore
open in $I/\m^{32}$. This leaves at most $\dim J/I=24$
parameters besides the six for $J$.

Now suppose $I\subseteq\m J$. Fix $I$ and $F\in I$ of order $a$.
In $F=M Q+N H$ both coefficients lie in $\m$. Thus for $a=3,4$
we have $q\mid F_a$, leaving finitely many quadratic lines.
For $a=3$ also $F_4-(F_3/q)u\in qE_2$, a genuine constraint
since $(F_3/q)E_3\not\subset qE_2$. This gives $29+3$ or $28+4$.
For $a=5$ the degrees through seven contribute at most
$15+3\cdot5=30$, so $q^4\in I_8^*\subsetneq E_8$. Fourth powers
of quadratics span $E_8$ since they include all eighth powers
of linear forms. Thus $q$ loses at least one parameter, giving
$27+5$. For $a\ge6$ use $26+6$.
\end{proof}

\begin{proposition}\label{I-prop:X32}
Let $Y_{4,8}$ be the punctual stratum of Hilbert function $(1,2,3,4,4,4,4,4,3,2,1)$ and
$G=\Gr(2,E_3)$ parametrize $J=(P)+\m^4$ for cubic pencils $P$.
Then $Y_{4,8}$ is smooth irreducible of dimension $28$, and
$X=\overline Y_{4,8}\times G$ is a component of $Z(32,8)$ of
maximal dimension $32$.
\end{proposition}
\begin{proof}
By \eqref{I-eq:dim32stratum} the smooth irreducible stratum
$Y_{4,8}$ has dimension $28$. In Proposition~\ref{I-prop:collision32}
the complete intersection of degrees four and eight gives the
stated Hilbert function of $\gr\OO_U$, and $I_T=(P)+\m^4$.
The quartics are needed since $\dim E_1P\le4<\dim E_4$.
Thus the family is dense in $Y_{4,8}\times G$ by dimension
($28+4=32$), and Lemma~\ref{I-lem:dim32} proves maximality.
\end{proof}

\subsection{Canonical sections on the normalization}
\begin{proposition}\label{I-prop:normal32}
For the normalization $\widetilde Y$ of $\overline Y_{4,8}$ and
any finite dominant $f:X'\to X$ with $X'$ normal integral,
there are injections
\[
 \operatorname{Sym}^{16}E_4^\vee
 \hookrightarrow H^0(\widetilde Y,\omega_{\widetilde Y}M_U^3)
 \hookrightarrow H^0(X',\omega_{X'} f^*(M_U^3 M_T^4)),
\]
the first equivariant for $(Q,Q^{-1})$ and the second if $f$ is.
\end{proposition}
\begin{idea}
The canonical bundle on the open stratum gives a section for
each degree-sixteen polynomial in the initial quartic. Only two
Hilbert functions can occur generically along boundary divisors.
Both admit complete intersections, so we use generators of the
ideal as coordinates. The order of vanishing of the polynomial
then offsets the poles of the volume form and the determinant frame.
\end{idea}
\begin{proof}
On $Y=Y_{4,8}$ let $\mathcal F\subset E_4$ be the quartic line.
For $4\le i\le7$ we have $I_i^*=\mathcal F E_{i-4}$ by dimension,
so $\det V_i=\mathcal F^{3-i}$. The earlier determinants are
trivial. By \eqref{I-eq:dim32stratum},
\begin{equation}\label{I-eq:normal32-open}
 \omega_Y=M_U^{-3}\left(\prod_{i=4}^6\det V_i\right)^2\det V_7
          =M_U^{-3}\mathcal F^{-16}.
\end{equation}
Degree-sixteen polynomials on $E_4$ therefore give independent
sections of $\omega_YM_U^3$, since coprime complete intersections
realize every quartic line. We check extension to $\widetilde Y$
in codimension one.

\paragraph{Boundary divisors.}
By finiteness a boundary divisor maps to a locus of dimension $27$.
In a limit $\m^{11}V=0$ and each partial sum $\dim V/\m^iV$ can
only increase. Thus $a\ge4$, while \eqref{I-eq:dim32stratum} gives
$27\le32-a$. List the drops at $d_1\le\cdots\le d_a$ with
multiplicities. Length gives $\sum d_j=32+\binom a2$.

For $a=4$ the function through degree seven is forced, so
$d_j\in[8,11]$. The dimension bound allows at most one
repetition. Replacing any of $8,9,10,11$ by another changes
the sum $38$, so we are still in $Y$. For $a=5$ we need five
distinct degrees in $[5,11]$ summing to $42$. The only choices
are $(5,7,9,10,11)$ and $(6,7,8,10,11)$.

Both strata have dimension $27$, so any boundary image meeting
one generically is dense there. We show that each is generically
a complete intersection. Take distinct $p_j$, set
$\ell_j=x-p_jy$, $F=\prod_j\ell_j$, and interpolate
$G(p_jy,y)=y^{m_j}$ degreewise with $m_j=d_j-j+1$.
These exponents are nondecreasing and at least five. Modulo
$F$, evaluation at $(p_j,1)$ identifies each degree $\ge4$
with $\C^5$. Hence $G\prod_{i<j}\ell_i$ starts in degree $d_j$
with first nonzero entry $j$. These forms and their $y$-multiples
give all the required drops since the intersection length is
$\sum m_j=32$.
Now use openness and irreducibility.

\paragraph{Generators and volume.}
Over complete intersections take ordered generators $F,G\bmod\m^{11}$.
Indeed $\m^{11}\subseteq\m I$, since a minimal generator of order
$\ge11$ would leave at most $28$ multiples of the other modulo
$\m^{11}$, giving length $\ge66-28>32$. By Nakayama this cover is
open in two copies of the rank-$34$ universal ideal modulo $\m^{11}$,
of determinant $M_U^{-1}$ by the quotient sequence. The relative
canonical line is $M_U^2$. Thus $\omega_Y M_U^3$ pulls back to the
canonical line upstairs twisted by $M_U$. We can test regularity
there since normalization commutes with this open vector bundle
construction.

For $F$ of order four, division through degree seven gives a
unique $G=F\Lambda+H$ with $\deg\Lambda\le3$, $H\in\m^8$.
On the dense open where $F_4,H_8$ are coprime, the coefficients
of $F\in\m^4,\Lambda,G_{\ge8}$ are free subject only to
$\operatorname{Res}(F_4,H_8)\ne0$. Let $\Omega$ be their volume
and $D=\bigwedge(F E_{\le6},G E_{\le2})$ in monomial bases.
Replacing $G$ by $H$ preserves this wedge and exhibits an ideal
basis, so $D$ frames $M_U^{-1}$. Up to scalar a polynomial $p$
of degree sixteen lifts to
\begin{equation}\label{I-eq:normal32-vol}
                   p(F_4)\,\Omega\otimes D^{-1}.
\end{equation}
Indeed, frame $\mathcal F$ by $F_4$ and compare the two frames
after removing $p(F_4)$. Their ratio is a unit, hence a constant
times a power of the irreducible resultant, since replacing
$G_{\ge8}$ by $H_{\ge8}$ is triangular. Scaling $G$ scales the
ten coefficients of $\Lambda$ and the thirty of $G_{\ge8}$.
Thus $\Omega\otimes D^{-1}$ has weight $40-6=34$, exactly the
relative volume weight. The resultant has weight four, so its
power is zero.

At a boundary divisor write $F_4=th$ over the valuation ring,
with $s=v(t)>0$ and $h$ integral monic in $x$ after a linear
change. The coefficients of the generic generators in a local
ideal basis are independent residue parameters. Thus $F_4$ has
the minimum valuation of the quartic coefficient map, so
$\alpha=\Lambda_0$ in $G_4=\alpha F_4$ is integral.
Put $P=F_5$, $R=F_6$, $J_i=G_i-\alpha F_i$. Then
\begin{equation}\label{I-eq:normal32-div}
 J_5=th\Lambda_1,\qquad J_6=P\Lambda_1+th\Lambda_2,\qquad
 J_7=R\Lambda_1+P\Lambda_2+th\Lambda_3 .
\end{equation}
Let $d$ be the pole order of $\Lambda_1$, zero if regular.
Monic division gives $d\le s$ and bounds the pole order of
$t\Lambda_2$ by $d$. Since $v(p(F_4))\ge16s$,
\eqref{I-eq:normal32-vol} will be regular if
\[
                v(D)\le11s+6d,\qquad v(\Omega)\ge-5s+6d .
\]

\emph{The ideal basis.}
Adjoin $(G-\alpha F)E_j$, $3\le j\le6$, to the columns of $D$.
Together they generate the ideal lattice, so the minimum valuation
of their maximal minors in an integral basis is zero. In the
basis of $D$ it is $-v(D)$. Since the original columns now form
the identity, $v(D)$ is the largest pole order among minors of
the added columns.

These columns act by $\Lambda-\alpha$ in the $F$ rows and vanish
elsewhere since $HE_j=0\bmod\m^{11}$. Multiply the four columns
of degree three and the seven rows of degree six by $t$, at a cost
of at most $11s$ per minor. On inputs $u,v,w$ of degrees $3,4,5$
the nonzero rows are
\[
 r_4=t\Lambda_1u,\quad r_5=t\Lambda_2u+\Lambda_1v,\quad
 r_6=t^2\Lambda_3u+t\Lambda_2v+t\Lambda_1w .
\]
Both $r_4$ and $hr_6+Pr_5=t(J_7-R\Lambda_1)u+J_6v+J_5w$
are integral. If $\pi$ denotes quotient in monic division by $h$,
the integral row operation $r_6\mapsto r_6+\pi(Pr_5)$ thus makes
$r_6$ integral. Only the six rows of $r_5$ can have poles, each of order
at most $d$. This gives $v(D)\le11s+6d$.

\emph{The volume.}
The substitution $F_4=th$ contributes $t^4$ to $\Omega$.
Replace $\Lambda_1,\Lambda_2,\Lambda_3$ by $2,3,4$ coefficients
of $J_5,J_6,J_7$, respectively. If $d>0$, also replace three
coefficients each of $P,R$ by three more of $J_6,J_7$, respectively.
Order the input blocks as $\Lambda_1$, then $\Lambda_2$ with the
selected coefficients of $P$, then $\Lambda_3$ with those of $R$.
By \eqref{I-eq:normal32-div} the Jacobian is block triangular
with diagonal blocks given by multiplication by $th$, augmented
for $d>0$ in the last two blocks by multiplication by $\Lambda_1$. After clearing
its pole, the latter has rank at least three modulo $h$ on both
$E_5,E_6$ over the residue field, since a nonzero linear form
shares at most one factor with a quartic. We can thus select
minors of valuations $2s,3s-3d,4s-3d$.

The new coordinates are regular along the divisor, so their
differential wedge is regular. Dividing by the Jacobian gives
$v(\Omega)\ge4s-(9s-6d)=-5s+6d$. Hence
\eqref{I-eq:normal32-vol} has order at least
\[
                  16s+(-5s+6d)-(11s+6d)=0 .
\]
The canonical module satisfies $S_2$
\cite[Tag~0AWK]{Stacks}, so the sections extend.

\emph{The product.} On $G$ the tautological plane $\mathcal P$ gives
$M_T=(\det\mathcal P)^{-1}$ and $\omega_G=M_T^{-4}$, yielding
twisted top forms on $X^\nu=\widetilde Y\times G$. The map $f$
factors through $X^\nu$. Pullback to $X'$ is injective by separability
and regular in codimension one since finite dominant maps preserve
codimension. Apply $S_2$ again.
\end{proof}

\subsection{A quotient on the cubic pencils}\label{I-subsec:quotient32}
\begin{lemma}\label{I-lem:quotient32}
The degree-nine sections of $C_{8,5}$ give a split trivial
quotient of $C_{8,5}|_G$ of rank six, with character
$Q^3+2Q+2Q^{-1}+Q^{-3}$ for $(Q,Q^{-1})$.
\end{lemma}
\begin{idea}
Specialize relations among sections along jets tending to a
general pencil. Only degree nine survives after rescaling.
The Wronskian of the pencil forces the surviving relation to vanish.
\end{idea}
\begin{proof}
Let $S=H^0(C_{8,5})$, graded by total plane degree, and write
$y=sx+tx^2+ux^3+vx^4+\cdots$ on the cyclic chart.
By Lemma~\ref{I-lem:finite}, $S\otimes\OO_G\to C_{8,5}|_G$
is surjective. We show that $S_9$ has dimension six and projection
onto it kills all relations. Inclusion then splits the quotient.

\emph{The lowest degree.}
By \eqref{I-eq:single32} and torus knot symmetry, $S$ has the
character of $H^0(C_{5,8})$, with $C_{5,8}=C_{5,3}M_5$ by
Lemma~\ref{I-lem:symbol32}(4). In frame $X^4$,
Lemma~\ref{I-lem:single32} gives the basis $s^it^j$, $i+3j\le4$,
for $C_{5,3}$. The lowest sections $t,st$ have total degree
three and $Y$-degrees $1,2$. The least determinants use $1,x,y$
and two quadratics, giving total degree six and $Y$-degrees
$2,3,4$. At $s=0,t=1$ they give $v-u^2,-u,1$ up to signs.
The six products are independent (set $s=0$, then divide by $s$)
and span the lowest degree by Lemma~\ref{I-lem:finite} for twist
one. This gives degree nine and the stated character.

Back in rank eight, write $c_i=[x^i]y$. For a degree-nine
section in frame $X^{14}$ each monomial $\prod c_i^{a_i}$ has
$\sum(i-1)a_i=5$. Each coefficient of $s^k$ is, up to scalar,
the restriction to $s=0$ of another section in $S_9$, by
differentiating translations in $s$ (the frame change is constant).
Its $Y$-degrees are at least three. The only possibilities are
$t^2v,tu^2,t^3u,t^5$. Since the full $Y$-degrees are at most six,
at $t=1$ our section has the form
\[
 A(s)v+B(s)u^2+C(s)u+D(s),\qquad \deg B\le3 .
\]

\emph{Jets giving a general pencil.}
Write the cubics as $x^3 f(y/x),x^3 g(y/x)$, put $z=y/x-s$
for general $s$, and row reduce $f(s+z),g(s+z)$ to
$U=1+Lz^2+Mz^3$, $V=z+Nz^2+Pz^3$. The Wronskian
$W=fg'-f'g$ then satisfies $2N=W'(s)/W(s)$.
We may assume $W$ is a squarefree quartic and $N^2-P+L\ne0$.
Indeed, $f=1+z^2$, $g=z+2z^3$ give $W=1+5z^2+2z^4$ and
$N^2-P+L=-1$ at $s=0$.

We realize both roots of $u^2-2Nu+P-L=0$ with $v$ general.
For either root and general $a$, put $\varepsilon=u-N$,
$\rho=(a-P)/\varepsilon-u$, $b=M+uP+\rho(a-P)$, so
$\varepsilon b\ne0$. Set $x=z/h$ with
\[
 h=1+uz+az^2+bz^3+\rho bz^4+b(b/\varepsilon-a-u\rho)z^5 .
\]
Then $z=x+ux^2+vx^3+\cdots$, $v=u^2+a$.
Modulo $x^8$ remove $1,x,x^2$ and divide by $x^3$.
The cubics span $1,z,z^2,z^3$ modulo $z^5$. For $Y=y-sx$
the columns $xY,Y^2,Y-x^2$ give $h,zh,h(h-1)/z$.
Putting $T=zh-V$, substitution gives modulo $z^5$
\[
 h=U+uV+\rho T,\qquad h(h-1)/z=(u+az)h+(b/\varepsilon)T .
\]
These three columns thus span $\langle U,V,T\rangle$ with
change-of-basis determinant $b/\varepsilon$. Since $[z^4]T=b$,
their intersection with the cubics is precisely $\langle U,V\rangle$.
Hence the terms through degree three span $6+4-2=8$ dimensions.
Every quartic reduces to lower degree. Dilation by $\tau\to0$
kills the lower terms in the quartic and the two cubic relations,
so by length the limit is the given pencil.

\emph{Specializing relations.}
By right exactness, relations on $G$ are generated by restrictions
of local relations on $Z_8$ among homogeneous global sections.
Evaluate such a relation on the dilated jets. Its coefficients
are regular at the limit. Since $c_i$ scales by $\tau^{1-i}$, a
section of total degree $j$ in frame $X^{14}$ scales by
$\tau^{j-14}$. Multiply by $\tau^5$ and set $\tau=0$. Only degree
nine survives. Its coefficients are evaluated at the same pencil
for every choice of $s,u,v$ above.

\emph{Conclusion.}
The projected relation therefore gives a polynomial
$Av+Bu^2+Cu+D$ vanishing for general $s$, both roots $u$ and
general $v$. Varying $v$ forces $A=0$. Comparing the remaining
quadratic with $u^2-2Nu+P-L$ gives $D=(P-L)B$ and
$C=-2NB$, hence $WC=-W'B$. Squarefreeness gives $W\mid B$,
so $\deg B\le3$ forces $B=C=D=0$. Dilation restores every $t\ne0$,
and restriction to the cyclic chart is injective. Thus projection
kills the relations at general pencils and hence on reduced $G$
by density. It descends and splits as claimed.
\end{proof}

\section{Generation in the ranks used in the proof}\label{I-app:finite}

For filtered shift bimodules see \cite[Lemma~7.3 and Corollary~7.4]{Ma26}
and for the comparison of filtrations see \cite[Theorem~4.2]{Ma26f}.
We prove the generation results directly.

\begin{lemma}\label{I-lem:finite}
The sheaves $C_{4,1},C_{4,3},C_{8,3},C_{8,5}$ are globally
generated, and $C_{4,1}=\OO_{Z_4}$. Products of untwisted sections
with $k$ Pl\"ucker determinants span $H^0(C_{n,d}M_n^k)$ for
\[
 \begin{array}{lll}
 n=3,&d>0,\ (3,d)=1,&k\ge0,\\
 n=5,&d=3,&k=1,\\
 n=4,8,&d=3,&k\gg0 .
 \end{array}
\]
\end{lemma}
\begin{idea}
It suffices to test generation at finitely many monomial ideals.
On a finite cut at each such ideal we pair the two sheaves.
One matrix tests both, since its row and column ranks agree.
We compute the rank modulo $1009$ and lift the bound to
characteristic zero.
\end{idea}
\begin{proof}
\emph{Dimensions and rank three.}
We use the one-label character formula \eqref{I-eq:char32}
and the chart calculation in Lemma~\ref{I-lem:single32}, neither
of which requires generation. For coprime $n,d>0$ we have
\[
 \dim H^0(C_{n,d})=\frac1n\binom{n+d-1}{n-1}.
\]
For $n=1$ or $d=1$ use the unknot. Otherwise set $b=1$, $m=d$
in \eqref{I-eq:eulerpart} and put the gradings equal to one after
removing translations. The trace of a permutation
with $j$ cycles on the underlying
$\mathfrak S_d$-module is $n^{j-1}$ by
\cite[Theorems~1.2 and~1.6, Corollary~1.9]{BEG03}.
Average using $\sum_{\sigma\in\mathfrak S_d}z^{\#\mathrm{cycles}(\sigma)}
=z(z+1)\cdots(z+d-1)$, by inserting the last letter.

Let $\Pi_l$ be the span of the Pl\"ucker determinants on the cyclic
chart of $Z_l$. Their columns are
\[
 \left([x^i]x^a\Big(\sum_{q=1}^{l-1}c_qx^q\Big)^b\right)_{0\le i<l},
 \qquad a,b\ge0,\quad a+b<l .
\]
Thus $\Pi_3=\langle1,s,s^2,s^3,t\rangle$. Multiplication by $\Pi_3$
takes the span of $s^it^j$ with $i+3j\le d-1$ onto the span for
$i+3j\le d+2$. Factor off $t$ if $j>0$ and otherwise at most three
powers of $s$. Iteration proves the rank-three assertion.
For $n=4,5,8$ put
$W_n=\langle s^it^j:i,j\ge0,\ i+3j<n\rangle$.
For $n=5$ the product $W_5\Pi_5$ has rank $99$ modulo $1009$
by the calculation below. This is already the dimension of
$H^0(C_{5,8})$ in characteristic zero.

\paragraph{A pairing by minors.}
Take $n=4,8$, $Z=Z_n$, $L=M_n$, and put
$E=C_{n,3}$, $E'=C_{n,n-3}$.
By \eqref{I-eq:symboldual32} they pair into $D=\omega_Z L^2$,
ignoring plane characters. On the cyclic chart this is
multiplication up to a nonzero constant, since the chart is an
affine space and all three frames are nowhere zero there.

We claim that the section polynomials of $D$ are $\Pi_{n-1}$.
Dualize the pushed-down resolution of $Z$ in
Appendix~\ref{I-app:hai-codim} and tensor by $L^2$.
Complementary exterior powers identify the reversed terms with
\[
 (\textstyle\bigwedge^{n-1} V)\otimes
 \textstyle\bigwedge^i(V'\oplus\C^2),\qquad 0\le i\le n+1,
\]
up to characters. These are acyclic for global sections by
Appendix~\ref{I-app:hai-codim}. Thus sections of
$\bigwedge^{n-1}V$ surject onto those of $D$. They are spanned
over the symmetric functions by wedges of monomials, by the
polygraph description and averaging in the base points. On $Z$
the symmetric functions are constant. In the determinant frame
the last quotient is $V^\vee/(x,y)V^\vee$ on $Z$, since the
coordinates of the marked point act by transpose multiplication.
On $Z$ the normalized trace is evaluation at the origin. Thus
every trace-free multiplier belongs to $(x,y)V$, and the image
of its transpose already lies in $xV^\vee+yV^\vee$. On the cyclic chart
the quotient retains the coefficient of the dual of $x^{n-1}$,
giving precisely the indicated minors. Restriction is injective
by purity.

Since $1\in W_n$, the section polynomials of $E'$ lie in
\[
 U_n=\{f\in\Pi_{n-1}:W_nf\subset\Pi_{n-1}\}.
\]
Over $\mathbf F_{1009}$ we obtain
\begin{equation}\label{I-eq:ranksglobal}
\begin{array}{c|rrr}
 n&\dim \Pi_{n-1}&\dim W_n&\dim U_n\\ \hline
 4&5&5&1\\
 8&429&15&99
\end{array}
\end{equation}
Form the determinants by adjoining columns successively, discarding
zero exterior products. Row reduction in the monomials in $c_q$
selects a basis of minors $B_j$. For $W_5\Pi_5$ reduce the products
of the $42$ basis minors of $\Pi_5$ with the seven monomials of $W_5$.
For $U_n$ reduce $wB_j$ modulo the span of the $B_j$ for each basis
monomial $w$ of $W_n$. The common kernel of the remainder matrices
gives $U_n$. For each basis element $u$ of this kernel record the
expansion of every $wu$ in the $B_j$.

These computations identify $U_n$ with $H^0(E')$ in characteristic
zero. Indeed, $\Pi_l\subset H^0(Z_l,M_l)$, the alternating diagonal
coinvariants by Appendix~\ref{I-app:hai-codim}, of dimension
$\binom{2l}l/(l+1)$ by \cite[Corollary~3.14 and (100)]{Hai02}.
The minors attain this bound modulo $1009$, so the chosen bases lift
over $\Z_{(1009)}$. The last column of \eqref{I-eq:ranksglobal} now
bounds $\dim U_n$ from above in characteristic zero and equals
$\dim H^0(E')$. Thus the remainder matrices taken together have the
same rank in both characteristics. A maximal unit minor splits off
their image, so the kernel basis and the recorded expansions lift too.

\paragraph{Where to test generation.}
The support of either evaluation cokernel is closed and stable
under the torus and $x\mapsto x+\tau y$. If nonempty it contains
a common fixed point. Indeed, an additive orbit has a limit at
infinity by projectivity, and this limit is fixed by translation.
The additive fixed locus is torus stable, so take successive
limits under the two coordinate tori. The ideal is monomial, with
basis of standard monomials
\[
 \mathcal B=\{x^a y^b:0\le b<\ell(\lambda),\ 0\le a<\lambda_{b+1}\}
\]
for a strict partition $\lambda$ of $n$. Apply $y\partial_x$ to the
first missing monomial in each row to see strictness.
For $(n)$ it suffices that $1\in W_n\cap U_n$. Indeed,
$W_n\subset\Pi_{n-1}$ directly. For $s^it^j\in W_n$ take
the column pairs $x^a,x^{a-1}y$ for $a=1,3,\ldots,2j-1$.
Each contributes $t$ in rows $a,a+1$. For the remaining rows
$r$ take $x^{r-b_r}y^{b_r}$ with $0\le b_r\le r$ and
$\sum b_r=i$. This is possible since
$\sum_{r=2j+1}^{n-2}r\ge n-1-3j$ in both ranks. The block
triangular determinant gives the required monomial.

\paragraph{The local calculation.}
Order $\mathcal B$ by $(b,a)$ and its border
$(x\mathcal B\cup y\mathcal B)\setminus\mathcal B$ by $(a,b)$,
both increasingly in lexicographic order. Give each border
monomial a column of $n$ coefficients in $\mathcal B$, denoted
collectively by $z_1,\ldots,z_N$ in column order. Let $P,Q$
be multiplication by $x,y$ using these columns. The equations
$[P,Q]=0$ give the Hilbert chart, since $1$ is cyclic.
For $Z$ set the first entry of each border column to zero and
impose $\tr b(P,Q)=0$ for $b\in\mathcal B\setminus\{1\}$.
Indeed, the first conditions put the marked point at zero and
the traces then impose the remaining equations in
Appendix~\ref{I-app:hai-codim}. Cut further by
\[
       \sum_{j=1}^N z_j/(100a+j)=0,\qquad 1\le a<n .
\]
Let $A$ be this quotient at the origin over $\mathbf F_{1009}$.
Use the basis $\mathcal B$ to trivialize $L$. The restriction of
$D$ is represented by
$D_A=A^n/(P^t A^n+Q^t A^n)$. For each minor $B_j$ evaluate its
$n-1$ monomials on $1$ by $P,Q$, obtaining columns $v_1,\ldots,v_{n-1}$.
Its image in $D_A$ is the class of
\[
  \big(\det(v_1,\ldots,v_{n-1},e_i)\big)_{1\le i\le n}.
\]
The recorded expansions now give a matrix $T=(wu)$ with entries
in $D_A$. Write $\kappa=\mathbf F_{1009}$. The $A$-spans of the rows
and columns have the same $\kappa$-dimension. Indeed, $D_A\simeq
\Hom_\kappa(A,\kappa)$ as $A$-modules by the duality calculation below.
For a $\kappa$-basis $(a_\alpha)$ of $A$, evaluate the
$a_\alpha$-multiples of each row on all $a_\beta$. Since
$(a_\alpha T_{wu})(a_\beta)=T_{wu}(a_\alpha a_\beta)$,
the two dimensions are the row and column ranks of the same matrix
\[
 \big(T_{wu}(a_\alpha a_\beta)\big)_{(w,\alpha),(u,\beta)} .
\]
We obtain
\begin{equation}\label{I-eq:rankslocal}
\begin{array}{c|l|r|r}
 \lambda & (\dim \m_A^j/\m_A^{j+1})_{j\ge0} & \dim A &
 \text{rank}\\\hline
 (3,1)&1,2&3&3\\
 (7,1)&1,2&3&3\\
 (6,2)&1,4,5,3,1&14&14\\
 (5,3)&1,5,9,7,2&24&24\\
 (5,2,1)&1,5,12,16,11,3&48&48\\
 (4,3,1)&1,6,17,28,27,14,3&96&96
\end{array}
\end{equation}

For each row compute one degree beyond the displayed list, through
the first zero layer in degree $h$. Choose a maximal nonsingular
minor of the Jacobian at the origin, including the cuts.
Solve the corresponding equations for the pivot variables degree
by degree. In the remaining variables form all monomial multiples
of the residual equations modulo terms of degree $>h$. Row reduce
in increasing order of degree. The nonpivot monomials in each degree
give a basis of the corresponding graded piece. In the last row $h=7$ and six variables
remain. Of the $\binom{13}{6}=1716$ columns, $1620$ are pivots,
including all of degree seven. Since $\m_A^h=\m_A^{h+1}$,
Nakayama's lemma gives $\m_A^h=0$.

Equivalently, pass from $A/\m_A^j$ to $A/\m_A^{j+1}$ one layer at
a time. Keep a monomial basis with a chosen factorization of each
nonconstant member into a variable times an earlier member. Add a
correction vector to every variable product with the basis except
the chosen factorizations. Require the variables to kill these vectors,
impose commutation on the old basis and apply the equations to $1$.
The resulting linear relations present the next layer. Indeed, the
operators give a cyclic module killed by $\m_A^{j+1}$, and the actual
corrections in that quotient satisfy the same relations. For a basis
of corrections retain the corresponding products as new monomials.

To compute the rank without choosing a duality isomorphism, reduce
the columns of $P^t,Q^t$ and their basis multiples in $A^n$. Reduce
the entries of $T$ modulo this span and take the rank of all
$a_\alpha$ times its rows.

\paragraph{Lifting the test.}
Only the Hilbert chart, its cut and the minors need to be defined
over $\Z_p$ for $p=1009$. Work at the monomial point. The chart is
regular of dimension $2n+1$ there. Indeed, adjoining a frame gives
a commuting pair and a cyclic vector. The trace annihilator of the
linearized commutator is the common centralizer, of dimension $n$
by cyclicity. Removing the frame gives relative tangent dimension
$2n$. Conversely, a prime chain of length $2n$ at the lifted monomial
point in the smooth generic fiber extends by specialization to a
chain of length $2n+1$.

The universal family is finite flat over the chart, hence
Cohen--Macaulay. The two marked coordinates, $n-1$ trace-free
equations, $n-1$ cuts and $p$ form a system of parameters by
\eqref{I-eq:rankslocal}, so they are regular in any order.
Let $R$ be the local ring of the cut before imposing $p$.
Since $R/pR=A$ is Artinian, the maximal ideal and $p$ give
equivalent adic topologies. Lifts in $R$ of a basis of $A$
span $\widehat R$ over
$\Z_p$ by successive approximation, so $R\to\widehat R$ is
surjective. Faithful flatness makes it an isomorphism. Since
$p$ is regular, $R$ is free of rank $\dim_\kappa A$ over $\Z_p$.

By finite duality its canonical module is $\Hom_{\Z_p}(R,\Z_p)$.
Reduction along the regular sequence in the dual Koszul calculation
above identifies this module, up to a line, with the transpose
quotient over $R$. Reducing modulo $p$ gives
$D_A\simeq\Hom_\kappa(A,\kappa)$. In a lifted basis of $R$ the
scalar pairing matrix is defined over $\Z_p$, so its rank can only
increase on the generic fiber.

Extend $\Q_p$ and $\C$ to a common algebraically closed field.
The generic fiber consists of whole local factors of the algebraic
cut, since $R$ itself is its local ring at the special point.
It includes the monomial point by the section $z=0$. At each
retained point the cuts are parameters on $Z$. The restrictions
of $E,E'$ both have length equal to the local length of the cut.
Indeed, after completion these rank-one Cohen--Macaulay modules
and the local ring are free over the power series ring in the
parameters. Their ranks agree since a generically nonzero section
embeds the local ring in either module before completion, with
cokernel of smaller dimension and hence torsion after completion
over the parameter ring.

The row map factors through the restriction of $E$ by pairing with
the sections of $E'$, and the column map similarly through $E'$.
Thus the sum of the local lengths, $\dim_\kappa A$, also bounds the
rank from above. Equality forces generation of both restrictions,
hence generation at the monomial point by Nakayama's lemma.

The unique section up to scalar of $C_{4,1}$ now trivializes it,
since $Z_4$ is integral. For $k\gg0$ twist the evaluation sequences
by $L^k$ and apply Serre vanishing to the kernels. Products of
determinants span $H^0(Z,L^k)$ by Appendix~\ref{I-app:hai-codim}.
Indeed, alternate in $k$ blocks and average over the base points,
since symmetric functions act by constants on $Z$.
\end{proof}

\bookmarksetup{startatroot}

\section*{Acknowledgments \& AI disclosure}

I thank Changjian Su for inviting me to give the talk
\emph{Generalized affine Springer fibers from planar curve singularities}
at the GRT Seminar at YMSC on November~6, 2026.
I also thank Taiwang Deng for a helpful communication.

I am especially grateful to Haoran Zhu. After learning that I had
mentioned the ORS conjecture in that talk, he sent me two families
of candidate counterexamples, first for seven branches
(November~30) and then for one (December~12). 
His studies in birational geometry leave him little time to work through the proofs, so he has chosen to
forgo coauthorship.

Zhu found both families using artificial intelligence (AI).
With AI assistance, I simplified his one-branch construction
and obtained the explicit counterexample in Theorem~\ref{I-th:fixed32}.
I also used AI extensively to develop and check parts of the proofs,
draft and revise the manuscript, and check the references.

\bookmarksetup{startatroot}

\end{document}